\documentclass[final,1p,times,fleqn]{elsarticle}

\usepackage[utf8]{inputenc}
\usepackage{amsmath,amssymb,amsfonts,mathtools,bm}
\usepackage{amsthm}
\usepackage{mathrsfs}
\usepackage{booktabs}
\usepackage{multirow}
\usepackage{float}
\usepackage{graphicx}
\usepackage{subcaption}
\usepackage{enumitem}
\usepackage{comment}
\usepackage{setspace}
\usepackage[colorlinks=true,linkcolor=black,citecolor=blue,urlcolor=blue]{hyperref}
\usepackage{microtype}
\usepackage{tikz}
\usetikzlibrary{arrows.meta,calc,patterns,positioning}

\hypersetup{
  pdftitle={A structure-preserving diffuse-interface discontinuous Galerkin method for two-way coupled rigid bodies in compressible inviscid flow},
  pdfauthor={Jielin Yang}
}
\journal{Journal of Computational Physics}
\biboptions{numbers,sort&compress}
\newtheorem{theorem}{Theorem}[section]

\newtheorem{lemma}[theorem]{Lemma}

\theoremstyle{definition}

\newtheoremstyle{boldremark}
  {6pt}{6pt}{\normalfont}{}{\bfseries}{.}{0.5em}
  {\thmname{#1}\thmnumber{ #2}\thmnote{ \textbf{(#3)}}}
\theoremstyle{boldremark}
\newtheorem{remark}{Remark}[section]

\newcommand{\bx}{\mathbf{x}}
\newcommand{\by}{\mathbf{y}}
\newcommand{\bn}{\mathbf{n}}
\newcommand{\bu}{\mathbf{u}}
\newcommand{\bv}{\mathbf{v}}
\newcommand{\bV}{\mathbf{V}}
\newcommand{\bX}{\mathbf{X}}
\newcommand{\bR}{\mathbf{R}}
\newcommand{\bId}{\mathbf{I}_d}
\newcommand{\bF}{\mathbf{F}}
\newcommand{\bT}{\mathbf{T}}
\newcommand{\bS}{\mathbf{S}}
\newcommand{\bU}{\mathbf{U}}
\newcommand{\bW}{\mathbf{W}}
\newcommand{\bZ}{\mathbf{Z}}
\newcommand{\bw}{\mathbf{w}}

\newcommand{\br}{\mathbf{r}}
\newcommand{\bg}{\mathbf{g}}
\newcommand{\be}{\mathbf{e}}

\newcommand{\bc}{\mathbf{c}}

\newcommand{\bz}{\mathbf{z}}

\newcommand{\bJ}{\mathbf{J}}

\newcommand{\bG}{\mathbf{G}}
\newcommand{\bmm}{\mathbf{m}}

\newcommand{\bomega}{\boldsymbol{\omega}}
\newcommand{\vs}{\mathbf{v}_s}
\newcommand{\Real}{\mathbb{R}}
\allowdisplaybreaks
\newcommand{\dd}{\,\mathrm{d}}
\newcommand{\avg}[1]{\left\langle #1 \right\rangle}
\newcommand{\Feul}{\bF_{\mathrm{E}}}

\newcommand{\minorheading}[1]{\paragraph{\underline{#1}}}

\DeclareMathOperator{\SO}{SO}

\begin{document}
\begin{frontmatter}

\title{A structure-preserving diffuse-interface discontinuous Galerkin method
for two-way coupled rigid bodies in compressible inviscid flow}

\author[nd]{Jielin Yang\corref{cor1}\fnref{fn1}}
\ead{jyang38@nd.edu}

\author[nd]{Guosheng Fu\fnref{fn1}}
\ead{gfu@nd.edu}

\affiliation[nd]{
  organization={Department of Applied and Computational Mathematics and
    Statistics, University of Notre Dame},
  city={Notre Dame},
  postcode={46556},
  state={Indiana},
  country={USA}
}

\cortext[cor1]{Corresponding author.}
\fntext[fn1]{This work is supported in part by NSF DMS-2410741.}

\begin{abstract}
We propose a new diffuse-interface model and a high-order numerical method for
two-way coupling between compressible inviscid flow and moving rigid bodies.
The model is posed on a fixed Cartesian mesh and uses one hyperbolic fluid
system over the entire computational domain, coupled to finite-dimensional
rigid-body equations.  The volume fraction is reconstructed analytically from
the instantaneous rigid configuration, so that the rigid geometry and
interface thickness are preserved exactly without a transport solve.  The
weighted system is discretized by a high-order nodal discontinuous Galerkin
spectral element method.  The geometric pressure source and Euler pressure
term are discretized with the same summation-by-parts (SBP) volume--surface
operator, and the corresponding pressure functional defines the rigid
loading.  The resulting method is positivity preserving, exactly well balanced
for a uniform stationary state, satisfies semi-discrete conservation of
weighted fluid mass and coupled momentum and energy, and provides a
quantitative characterization of the free-stream error.  Compatible
$\alpha$-weighted oscillation-eliminating and Zhang--Shu limiters suppress
numerical oscillations while preserving the evolved weighted cell moments.
Numerical experiments examine diffuse-interface resolution and model
convergence, and demonstrate high-order accuracy, well-balancedness, controlled
free-stream errors, and robustness for complex shock--rigid-body interactions.
\end{abstract}


\end{frontmatter}

% =====================================================================
\section{Introduction}
\label{sec:intro}

Shock--rigid-body interaction is an important class of compressible
fluid--structure interaction (FSI) arising in particle-laden high-speed flows,
propulsion systems, and blast and impact dynamics.  In the inviscid regime
considered here, an incident shock is reflected and diffracted by the body,
while the resulting unsteady pressure load drives rigid translation and
rotation and thereby modifies the subsequent wave field.  Its numerical
simulation therefore requires a method that remains robust for discontinuous
compressible flow while transferring force, momentum, and energy consistently
across a moving fluid--solid boundary
\cite{HenshawSchwendeman2006,Luo2017,Monasse2012,Schneiders2016}.
We focus on compressible-flow FSI with rigid solids.

Numerical methods for compressible rigid-body FSI differ first in how the
moving fluid--solid boundary is represented.  Body-fitted Lagrangian,
arbitrary Lagrangian--Eulerian (ALE), and moving overlapping-grid methods
resolve the solid surface sharply and permit the appropriate inviscid or
viscous wall conditions to be imposed directly
\cite{HenshawSchwendeman2006,Farhat2001,Dervieux2010}.  They are accurate near
the body, but large motion or changing topology may require mesh deformation,
remeshing, and conservative solution transfer.  Fixed-grid compressible-flow
methods instead decouple the fluid mesh from the body motion.  However, they
usually require an additional numerical treatment to represent the moving
interface and impose the fluid--solid boundary conditions.  For example,
ghost-fluid or ghost-cell and immersed-boundary treatments reconstruct or
impose moving-wall states on an unfitted mesh
\cite{Fedkiw1999,Mittal2005,Luo2017,Wang2020,Carmouze2018}, while the inverse
Lax--Wendroff procedure constructs boundary values from the wall condition and
the governing equations~\cite{TanShu2011}.  Tracked-interface, cut-cell, and
embedded-boundary methods explicitly represent the moving surface and
integrate the equations over the physical fluid portion of intersected cells
\cite{Shyue2008,Monasse2012,PuscasMonasse2015,Pasquariello2016,
Schneiders2016,Natarajan2022,Balaji2018}.  The latter support sharp geometry
and conservative coupling, but must address small cut cells, changing cut
topology, and newly uncovered fluid regions.  Diffuse-interface and
volume-penalization formulations avoid these geometric operations by
regularizing the boundary over a finite layer, at the cost of modelling and
resolution errors associated with that layer
\cite{Mittal2005,LiuVasilyev2007,Kemm2020,Reiss2021,Ebrahimi2021,
ShallcrossCapecelatro2022}.

Most compressible rigid-body FSI studies use a sharp-interface model: the
Euler or Navier--Stokes equations are posed in the
time-dependent exterior fluid domain, impermeability or the appropriate
viscous wall condition is imposed on the moving surface, and the surface
traction supplies the force and torque in the Newton--Euler equations.  At the
continuum level the wall has zero thickness, and no fluid state is introduced
inside the solid
\cite{HenshawSchwendeman2006,Monasse2012,Wang2020}.

Fully Eulerian models couple compressible flow to deformable solids by evolving
the solid deformation and constitutive variables together with the fluid state
\cite{Barton2019,Favrie2009,Favrie2012}.  Diffuse-interface formulations for
rigid bodies are less common.  Kemm et al.~\cite{Kemm2020} and Wallis et
al.~\cite{Wallis2022} considered multidimensional rigid bodies with prescribed
motion.  Reiss~\cite{Reiss2021} derived closely related weighted equations from
volume penalization, including their extension to a time-dependent solid mask,
but focused the computations on stationary obstacles.  Menshov~\cite{Menshov2024}
obtained the weighted balance laws by spatial filtering, reconstructed the
geometry in cut cells to avoid boundary diffusion, and demonstrated
pressure-driven free motion in one dimension.  Diffuse-interface ideas also
appear outside two-way FSI.  For example, Boyd et al.~\cite{Boyd2026}
represented boundary fluxes for viscous compressible flow in implicitly
defined domains and analysed their formal sharp-interface limit without
coupling the boundary to structural dynamics.

Among these studies, the work of Kemm et al.~\cite{Kemm2020} is particularly
instructive.  Starting from the Baer--Nunziato multiphase system
\cite{BaerNunziato1986}, they set the interface velocity and pressure to the
prescribed rigid velocity $\vs$ and fluid pressure $p$, respectively, and
obtained
\begin{equation}
\label{eq:kemm-intro}
\begin{aligned}
 \partial_t\alpha+\vs\cdot\nabla\alpha&=0,\\
 \partial_t(\alpha\rho)+\nabla\cdot(\alpha\rho\bu)&=0,\\
 \partial_t(\alpha\bmm)
 +\nabla\cdot\!\left(\alpha\bmm\otimes\bu+\alpha p\bId\right)
 -p\nabla\alpha&=\mathbf 0,\\
 \partial_t(\alpha\mathcal E)
 +\nabla\cdot\!\left(\alpha(\mathcal E+p)\bu\right)
 -p\vs\cdot\nabla\alpha&=0.
\end{aligned}
\end{equation}
Here $\rho$, $\bu$, $\bmm=\rho\bu$, $p$, and
$\mathcal E=\rho e+\rho|\bu|^2/2$ are the fluid density, velocity, momentum,
pressure, and total-energy density, $e$ is the specific internal energy,
$\bId$ is the identity tensor, and $\alpha$ is the fluid volume fraction.
The first equation transports the solid geometry, the remaining equations
evolve the volume-weighted Euler state, and the terms containing
$\nabla\alpha$ represent the pressure force and power concentrated in the
diffuse layer.  Kemm et al. also showed that a jump of $\alpha$ enforces the
impermeability condition $(\bu-\vs)\cdot\bn=0$.  This formulation has two
important practical advantages: the computation remains on a fixed Cartesian grid without mesh
motion or cut-cell reconstruction, and the fluid state, rigid geometry, and
their interaction are represented by one hyperbolic system on the complete
computational domain.

However, Kemm et al.'s formulation still has four limitations for moving-body
FSI.  First, it is one-way coupled because the prescribed $\vs$ is not updated
by the fluid loading.  Second, $\alpha$ is advanced by the same shock-capturing
discretization as the fluid state and is therefore subject to numerical
diffusion.  Kemm et al. report an interface width of one to two DG elements for
a stationary blunt body, which grows to three to four elements for their
rotating moving cylinders.  Third, when $\alpha$ is discontinuous, the
products containing $\nabla\alpha$ are nonconservative and require a path
definition in the sense of Dal Maso--LeFloch--Murat
\cite{DalMaso1995,Menshov2024}.  Fourth, no discrete well-balanced or moving
free-stream-preservation property, nor a coupled fluid--solid conservation
analysis, was established for the numerical method.

Among these limitations, the numerical diffusion of $\alpha$ is a general
interface-capturing problem: a transported level-set or volume-fraction field
can broaden and become geometrically distorted
\cite{OlssonKreiss2005,Huang2023}.  Representative remedies include
conservative level-set reinitialization~\cite{OlssonKreiss2005},
compression--diffusion phase-field mechanisms~\cite{White2025}, explicit
interface compression or sharpening for diffuse models
\cite{Chiapolino2017,Panchal2023},
and specialized Tangent of Hyperbola for Interface Capturing (THINC)
reconstructions for compressible multiphase flow
\cite{Shyue2014,LiLvFu2024,ZhangFleischmannAdamiAdams2024}.

Motivated by Kemm et al., we propose a new diffuse-interface model for
compressible-flow FSI.  Rather than supplementing the transport equation for
$\alpha$ with an interface-maintenance mechanism, we eliminate its numerical
transport altogether.  The key observation is that \textbf{for a rigid body,
the volume fraction need not be evolved: it is determined completely by the
finite-dimensional rigid configuration.}  We therefore evaluate it directly
at every time step from the reference signed distance $d_0$ as
\begin{equation}
 \alpha(\bx,t)
 =\alpha_{\min}+(1-\alpha_{\min})
 \mathcal H_\varepsilon\!\left(
 d_0\!\left(\bR(t)^\top(\bx-\bX(t))\right)
 \right),
 \label{eq:analytic-alpha-intro}
\end{equation}
where $\bX(t)$ and $\bR(t)$ are the rigid translation and rotation,
$\mathcal H_\varepsilon$ is a regularized Heaviside profile, and
$\alpha_{\min}>0$ is the residual fluid fraction in the nominal solid.  The
reconstructed $\alpha$ is a geometric coefficient rather than an evolved
state, cannot accumulate numerical diffusion, and requires no numerical
interface-maintenance step.  At finite $\varepsilon$, it is a known smooth
coefficient, so the geometric coupling terms are classical source terms and
require no path-conservative interpretation.  The model couples this geometry
to the weighted Euler equations for $\bU=(\rho,\bmm,\mathcal E)^\top$, while
the corresponding pressure loading drives the Newton--Euler equations.  It
retains both advantages of Kemm et al. described above, closes the two-way
coupling, and preserves the
chosen interface profile, thickness, and rigid shape exactly under arbitrary
rigid translation and rotation.

Besides these modelling issues, the spatial discretizations used for
compressible moving-body problems vary widely.  Common choices for the
interior flow include WENO finite differences~\cite{TanShu2011,Luo2017},
finite-volume schemes
\cite{Shyue2008,Monasse2012,PuscasMonasse2015,Schneiders2016}, and DG methods
\cite{Kemm2020,Ebrahimi2021}.  In sharp-interface formulations they are
combined with the boundary treatments reviewed above.  The present model
instead incorporates the fluid--solid boundary into the governing equations
and requires no separate numerical boundary treatment, so we use a high-order
nodal DG spectral element method (DGSEM) on a fixed Cartesian mesh.
Higher-order GLL quadrature is used throughout for the weighted moments,
whereas residual overintegration is localized to interface elements and their
adjacent faces to resolve the analytic, non-polynomial profile of $\alpha$.

Structure preservation is another central consideration in the design of
algorithms for compressible moving-body FSI.  Blast or shock loading and the
wake behind a moving solid can generate low-density and low-pressure regions
in which high-order oscillations may violate physical admissibility
\cite{Patkar2016}.  Positivity preservation is therefore a direct requirement;
we enforce it, under the CFL condition of Theorem~\ref{thm:pp}, with a
compatible Zhang--Shu limiter
\cite{ZhangShu2010,ZhangShu2011}.  Since the present equations resemble the
Euler equations with external forcing, well-balancedness is also natural: a
discrete imbalance between flux and source can initiate nonphysical flow even
from a stationary equilibrium.  This issue has been studied extensively for
the Euler equations with gravity
\cite{ChandrashekarZenk2017,WuXing2021,LiuGuoJiangZhang2025}.  These methods
share a principle central to the present work: a source term should be
discretized consistently with the flux that it balances.  Here the Euler
pressure term and geometric pressure source use the same summation-by-parts (SBP)
volume--surface operator, while the corresponding pressure functional defines
the rigid force and torque.  This matching yields exact uniform-state
well-balancedness, discrete fluid--rigid power duality, and coupled
conservation.  In moving-grid and FSI methods, preservation of a uniform state
under compatible geometry motion is usually discussed as free-stream
preservation
\cite{Guillard2000,Farhat2001,MinoliKopriva2011}.  Moving free-stream
preservation, by contrast, is not algebraically exact at finite
geometry-quadrature order, but the resulting error can be estimated and
controlled.

Shock capturing supplies the remaining ingredient.  WENO reconstruction is
widely used in high-order finite-difference moving-boundary solvers
\cite{TanShu2011,Luo2017,Cheng2021}, while DG methods require an element-local
mechanism that suppresses oscillations without erasing smooth high-order
content.  The recent oscillation-eliminating DG (OEDG) procedure achieves this
through a scale- and evolution-invariant damping equation
\cite{PengSunWu2025,YangFu2027}.  We develop an $\alpha$-weighted OE limiter
for the present system, acting on the intrinsic state while preserving the
evolved $\alpha$-weighted moment.

The principal contributions of this work are as follows:
\begin{enumerate}
  \item A new diffuse-interface model is proposed for compressible flow
  interacting with rigid bodies.  It uses a single hyperbolic fluid system on
  a fixed Cartesian mesh, coupled to the finite-dimensional rigid equations,
  and evaluates the indicator $\alpha$ exactly from the analytic rigid
  geometry without a transport solve or numerical reconstruction.  The roles
  of $\varepsilon$ and $\alpha_{\min}$ in the formal sharp-interface behavior
  are also analysed.

  \item A high-order nodal DG method is developed in which the Euler pressure
  term and geometric source share a matched SBP volume--surface operator and
  the same pressure functional defines the rigid loading.  The scheme is
  positivity preserving and exactly well balanced, conserves the coupled
  mass, momentum, and energy, and admits quantitative control of the
  free-stream error.

  \item Compatible $\alpha$-weighted OE and Zhang--Shu limiters are
  constructed to act on the intrinsic state while preserving the evolved
  $\alpha$-weighted cell moment.

  \item Numerical studies distinguish interface-resolution, fictitious-fluid,
  diffuse-thickness, and DG discretization effects, and shock-driven
  free-motion benchmarks are compared with published sharp-interface data.
\end{enumerate}

Section~\ref{sec:formulation} presents the coupled model, analytic rigid
geometry, and formal sharp-interface behavior.  Section~\ref{sec:scheme}
develops the DG discretization, and Section~\ref{sec:postprocess} describes the
OE and positivity limiters.  The main structural properties are established in
Section~\ref{sec:properties}.  Section~\ref{sec:examples} reports the numerical
experiments, followed by conclusions in the final section.  The appendices,
\ref{app:signed-distance-evaluation}--\ref{app:theta-selection}, record
supporting technical details.

% =====================================================================
% =====================================================================
\section{Governing equations}
\label{sec:formulation}

\subsection{Geometric setting and notation}
\label{sec:geometric-setting}

Let $\Omega\subset\Real^d$, $d\in\{2,3\}$, be the computational domain.
A rigid body occupies $B(t)\subset
\Omega$, with sharp surface $\Gamma(t):=\partial B(t)$ and exterior fluid
domain $\Omega_f(t):=\Omega\setminus\overline{B(t)}$.  The body has centre
of mass $\bX(t)$, translational velocity $\bV(t)$, orientation
$\bR(t)\in\SO(d)$, and angular velocity $\bomega(t)$.  Its velocity field is
defined on all of $\Real^d$ by
\begin{equation}
\label{eq:vs}
\vs(\bx,t)=\bV(t)+\bomega(t)\times\big(\bx-\bX(t)\big).
\end{equation}
In two dimensions $\bomega=\omega\,\be_3$ and $\bomega\times\mathbf{r}=\omega\,\mathbf{r}^\perp$ with $\mathbf{r}^\perp=(-r_2,r_1)^\top$.
The continuous formulation is stated for both $d=2$ and $d=3$; the
discretization and numerical experiments in this work are presented in two
space dimensions.

Let $B_0$ denote the reference body in centre-of-mass coordinates and let $d_0(\by)$ be the signed
distance to $\partial B_0$, negative inside the body and positive in the
fluid.  Given the material density $\rho_b(\by)$ in the reference body, its
inertial parameters are
\begin{equation}
\begin{aligned}
 m_b&=\int_{B_0}\rho_b(\by)\dd\by,\\
 \bJ_0&=\int_{B_0}\rho_b(\by)
 \bigl(|\by|^2\bId-\by\otimes\by\bigr)\dd\by
 &&(d=3),\\
 J_b&=\int_{B_0}\rho_b(\by)|\by|^2\dd\by
 &&(d=2,\ \text{per unit span}).
\end{aligned}
 \label{eq:body-mass-inertia}
\end{equation}
Here $m_b$ is the total body mass, $\bJ_0$ is the body-frame inertia tensor
about the centre of mass in three dimensions, and $J_b$ is the scalar moment
of inertia about the out-of-plane centre-of-mass axis in two dimensions.

We define the fluid volume fraction by a regularized Heaviside
function of the current signed distance,
\begin{equation}
\label{eq:alpha-def}
d(\bx,t)=d_0\!\big(\bR(t)^{\top}(\bx-\bX(t))\big),\qquad
\alpha(\bx,t)\equiv\alpha_{\varepsilon,\alpha_{\min}}(\bx,t)
:=\alpha_{\min}+(1-\alpha_{\min})
\mathcal H_\varepsilon\big(d(\bx,t)\big),
\end{equation}
where $\varepsilon>0$ is the diffuse length scale and
$0<\alpha_{\min}<1$ is the residual fluid fraction in the nominal solid.
The signed-distance
functions used for the geometries in this work are detailed in
\ref{app:signed-distance-evaluation}.  We use the smooth
double-exponential (DE) regularization
\begin{equation}
\label{eq:de-profile}
 \mathcal H_\varepsilon(d)
 :=\dfrac12\left[1+\tanh\!\left(\dfrac{\pi}{2}
       \sinh\!\left(c_{\rm DE}\dfrac{d}{L_\alpha}\right)\right)\right],
 \qquad d\in\mathbb R .
\end{equation}
The double-exponential map originates from the quadrature construction of
Takahasi and Mori~\cite{TakahasiMori1974}.  We use
\begin{equation}
 c_{\rm DE}:=3.4,\qquad L_\alpha:=3.35\,\varepsilon,
 \label{eq:interface-half-width}
\end{equation}
where $L_\alpha$ is the numerical cutoff distance.
For the dimensionless profile
\begin{equation}
 \mathcal H_1(s):=\frac12\left[1+\tanh\!\left(\frac{\pi}{2}\sinh s\right)\right],
 \label{eq:unit-de-profile}
\end{equation}
the gradient is
\begin{equation}
\label{eq:grad-alpha}
\nabla\alpha=(1-\alpha_{\min})\mathcal H_\varepsilon'(d)\,\nabla d,
\qquad \nabla d=\bR\,\nabla d_0,\qquad
\mathcal H_\varepsilon'(d)
=\frac{c_{\rm DE}}{L_\alpha}\,
 \mathcal H_1'\!\left(c_{\rm DE}\frac{d}{L_\alpha}\right)
\;\rightharpoonup\;\delta(d)
\qquad (\varepsilon\to0),
\end{equation}
where the convergence is in the sense of distributions.  Thus
$\nabla\alpha$ points along the outward normal $\bn$ of the body (into the
fluid) and concentrates about the sharp surface as $\varepsilon\to0$.

\begin{remark}[Machine-equivalent truncation of the DE profile]
\label{rem:de-machine-truncation}
With the parameters in~\eqref{eq:interface-half-width}, the DE tail is below
IEEE double-precision machine epsilon when
$|d|\gtrsim0.923L_\alpha$ and is approximately
$3.8\times10^{-21}$ at $|d|=L_\alpha$.  The floating-point implementation
therefore assigns
$\mathcal H_\varepsilon=0$ for $d\le-L_\alpha$ and
$\mathcal H_\varepsilon=1$ for $d\ge L_\alpha$.  This is indistinguishable
from~\eqref{eq:de-profile} at machine precision, but yields a compact active
layer and an exact algebraic separation between interface and bulk elements.
All continuous arguments use the globally smooth profile
\eqref{eq:de-profile}; only its floating-point realization is clipped.  This
combination of continuous smoothness and machine-equivalent compactness is a
principal practical advantage of the DE profile over conventional tanh and
error-function profiles.
\end{remark}

The positive lower bound $\alpha_{\min}$ in~\eqref{eq:alpha-def} is required
by the weighted formulation.  If $\alpha_{\min}=0$, the weighted state
$\bW=\alpha\bU$ no longer determines the intrinsic state $\bU$ in the
deep-solid region, and the weighted mass operator becomes singular.  The
affine scaling in~\eqref{eq:alpha-def} leaves the analytic geometry unchanged
and preserves the transport identity derived below.  Its modelling effect is
the presence of a residual fictitious fluid in the body; this effect and the
joint limits $\varepsilon\to0$ and $\alpha_{\min}\to0$ are discussed in
Section~\ref{sec:model-convergence-formal}.

\begin{figure}[!htb]
\centering
\begin{tikzpicture}[scale=0.78,>=Latex]
  \fill[blue!4] (-3.35,-2.35) rectangle (3.35,2.35);
  \fill[gray!25] (0,0) circle (1.15);
  \path[fill=orange!22,even odd rule]
    (0,0) circle (1.34) (0,0) circle (0.96);
  \draw[thick] (-3.35,-2.35) rectangle (3.35,2.35);
  \draw[very thick] (0,0) circle (1.15);
  \draw[thick,dashed,orange!80!black] (0,0) circle (0.96);
  \draw[thick,dashed,orange!80!black] (0,0) circle (1.34);
  \fill (0,0) circle (1.5pt);
  \draw[->,thick] (0,0) -- (0.62,0.50);
  \node at (0.10,0.52) {$\bX(t)$};
  \draw[->,thick] (1.15,0) -- (1.75,0)
    node[right] {$\bn$};
  \node at (0,-0.38) {$B(t)$};
  \node at (2.42,1.62) {fluid bulk};
  \node[orange!75!black] at (-2.32,1.35) {$d=L_\alpha$};
  \draw[->,orange!75!black] (-1.80,1.20) -- (-1.03,0.84);
  \node[orange!75!black] at (-2.35,-1.28) {$d=-L_\alpha$};
  \draw[->,orange!75!black] (-1.78,-1.12) -- (-0.79,-0.55);
  \node at (1.48,-1.18) {$\Gamma(t)$};
  \draw[->] (1.20,-1.03) -- (0.80,-0.80);
  \node[anchor=north east] at (3.26,2.25) {$\Omega$};
  \node[orange!75!black] at (2.38,-1.75) {interface region $\Gamma_\varepsilon(t)$};
  \draw[->,orange!75!black] (1.73,-1.56) -- (1.02,-0.82);
\end{tikzpicture}
\caption{\textbf{\textit{Geometric setting.}} A rigid body $B(t)$ is
embedded in the fixed domain $\Omega$.  The solid curve is the sharp surface
$\Gamma(t)$.  The two dashed level sets bound the orange interface region
$\Gamma_\varepsilon(t)$ in which the DE profile is numerically active; the
remaining pure-fluid and deep-solid regions are bulk regions.}
\label{fig:geometric-setting}
\end{figure}
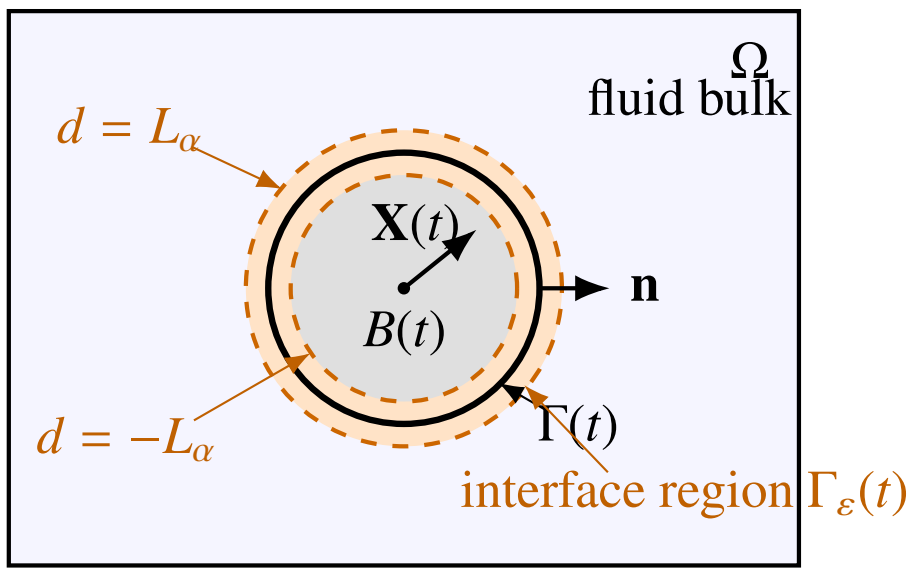

Figure~\ref{fig:geometric-setting} summarizes the geometry.  The sharp
surface $\Gamma(t)$ is retained only as the zero level set of
$d$.  The numerically active layer is the tubular neighbourhood
\begin{equation}
 \Gamma_\varepsilon(t):=\{\bx\in\Omega:|d(\bx,t)|<L_\alpha\},
 \label{eq:diffuse-tube}
\end{equation}
bounded by the two dashed level sets $d=\pm L_\alpha$.

We call $\Gamma_\varepsilon(t)$ the \emph{interface region}.  Its complement
$\Omega\setminus\overline{\Gamma_\varepsilon(t)}$ is the \emph{bulk region}
and consists of a pure-fluid part and a deep-solid part.  Section~
\ref{sec:special-quadrature} later uses this geometric partition to classify
mesh elements and select their quadrature rules.

\begin{remark}[Regularity of the geometry field]
\label{rem:regularity}
The signed distance $d_0$ is globally Lipschitz but loses differentiability
on the medial axis of $B_0$ and at geometric corners.  Hence the smooth DE
profile produces a globally Lipschitz geometry field, and its transport and
gradient identities are understood almost everywhere, or equivalently in
the weak sense.  For a $C^2$ boundary and $L_\alpha$ smaller than its reach,
$d_0$ and $\alpha$ are $C^2$ in the numerically active tubular neighbourhood.
Corners must therefore be rounded on the diffuse length scale, or the
geometric source must likewise be interpreted weakly.
\end{remark}

\subsection{Rigid-body motion and analytic geometry}
\label{sec:rigid-motion-models}

The rigid motion is described by the centre of mass $\bX$, orientation
$\bR$, translational velocity $\bV$, and angular velocity $\bomega$
introduced in Section~\ref{sec:geometric-setting}.  Their kinematics are
\begin{equation}
 \dot\bX=\bV,
 \qquad
 \dot\bR=[\bomega]_\times\bR,
 \label{eq:rigid-kinematics}
\end{equation}
and the velocity of every material point is the rigid field $\vs$ in
\eqref{eq:vs}.  The principal two-way coupled model in this work is the
unrestricted Newton--Euler system
\begin{equation}
\label{eq:rigid}
\boxed{\;
\begin{aligned}
\dot\bX&=\bV,
&\qquad m_b\dot\bV&=\bF_f+\bF_{\rm ext},\\
\dot\bR&=[\bomega]_\times\bR,
&\qquad \frac{\dd}{\dd t}(\bJ\bomega)
 &=\bT_f+\bT_{\rm ext},
\qquad \bJ=\bR\bJ_0\bR^\top .
\end{aligned}\;}
\end{equation}
Here $m_b$ and $\bJ_0$ are defined in~\eqref{eq:body-mass-inertia}, while
$\bJ=\bR\bJ_0\bR^\top$ is the spatial inertia tensor.  The terms $\bF_{\rm ext}$ and
$\bT_{\rm ext}$ collect applied loads, springs, damping, and constraint
reactions when present; they vanish for a freely moving body.  In two
dimensions, $\bR$ is parameterized by an angle $\theta$ and unrestricted
motion reduces to
\begin{equation}
 \dot\theta=\omega,
 \qquad
 m_b\dot\bV=\bF_f+\bF_{\rm ext},
 \qquad
 J_b\dot\omega=T_f+T_{\rm ext} .
 \label{eq:rigid-2d}
\end{equation}
Here $J_b$, defined in~\eqref{eq:body-mass-inertia}, is the scalar moment of
inertia about the out-of-plane axis through the centre of mass.

The constrained cases used below are stated explicitly.  A fixed body has
$\bX(t)=\bX_0$, $\bR(t)=\bR_0$, and
$\bV=\bomega=\mathbf0$.  The hinged assembly in the final numerical example
is described by the generalized-coordinate formulation in
Appendix~\ref{app:multiple-rigid-bodies}; its angular equation includes damping and a
nonlinear restoring torque.  Prescribed one-way trajectories and other
restrictions of the translational or rotational degrees of freedom are also
possible; representative diffuse-interface examples are given
in~\cite{Kemm2020,Menshov2024}, but these variants are not used here.

The conservation results in Section~\ref{sec:properties} refer to the free
Newton--Euler system~\eqref{eq:rigid} with zero external loading.  A fixed,
prescribed, or constrained body exchanges momentum and energy with its
support or actuator; the corresponding reaction and work terms must then be
included in any global balance.

The kinematics~\eqref{eq:rigid-kinematics} imply the exact transport identity
\begin{equation}
 \partial_t\alpha+\vs\cdot\nabla\alpha=0.
 \label{eq:alpha-transport}
\end{equation}
Theorem~\ref{thm:alpha} makes this statement precise.
Thus~\eqref{eq:alpha-transport} is an analytic
consequence of the rigid configuration, not an additional PDE to be
discretized.

\begin{theorem}[Closed-form solution of the volume-fraction equation for rigid bodies]
\label{thm:alpha}
Let $\bX(t)$, $\bR(t)$ be any $C^1$ trajectory in
$\Real^d\times\SO(d)$ and let $\bV=\dot\bX$,
$[\bomega]_\times=\dot\bR\bR^\top$, so that $\vs$ is given
by~\eqref{eq:vs}.  Then $\alpha(\bx,t)$ defined by~\eqref{eq:alpha-def} is
the unique bounded weak solution of~\eqref{eq:alpha-transport} with the
initial datum obtained from~\eqref{eq:alpha-def} at $t=0$.  In particular,
$\alpha(\cdot,t)$ is an
isometric image of $\alpha(\cdot,0)$; hence its regularity and profile scale
$\varepsilon$ are preserved, and its dependence on the trajectory is
entirely through $(\bX(t),\bR(t))$.
\end{theorem}

\begin{proof}
Write $\alpha(\bx,t)=\alpha_0(\by)$ with
$\by=\bR^\top(\bx-\bX)$ and
$\alpha_0=\alpha_{\min}+(1-\alpha_{\min})
\mathcal H_\varepsilon\circ d_0$. Then
\[
\partial_t\by=\dot\bR^\top(\bx-\bX)-\bR^\top\bV=-\bR^\top[\bomega]_\times(\bx-\bX)-\bR^\top\bV=-\bR^\top\vs,
\qquad
\nabla_{\bx}\by=\bR^\top,
\]
where we used $\dot\bR^\top=-\bR^\top[\bomega]_\times$, a consequence of $\dot\bR=[\bomega]_\times\bR$ and the skew-symmetry of $[\bomega]_\times$.  At every differentiability point of the Lipschitz function $\alpha_0$, the chain rule gives
\[
\partial_t\alpha+\vs\cdot\nabla\alpha=\nabla_{\by}\alpha_0\cdot\big(\partial_t\by+\bR^\top\vs\big)=0 .
\]
The identity therefore holds almost everywhere and in the distributional
sense.  Uniqueness in the corresponding bounded weak class follows from the
standard theory of linear transport with a Lipschitz velocity field, since
the characteristics of~\eqref{eq:alpha-transport} are exactly the trajectories $\bx(t)=\bX(t)+\bR(t)\by$ of the material points of the rigid body.
\end{proof}

\begin{remark}[Analytic indicator without interface maintenance]
The proof uses only the isometric rigid kinematics, not the Newton--Euler
dynamics, and therefore applies equally to prescribed and two-way coupled
rigid trajectories.  More generally, when a level-set or volume-fraction
field is transported numerically, numerical diffusion can broaden and
distort the interface and may require reinitialization, compression, or
sharpening procedures
\cite{OlssonKreiss2005,Shyue2014,Huang2023,White2025,Panchal2023}, as reviewed
in the Introduction.  The present construction avoids such interface
maintenance because the rigid geometry determines $\alpha$ analytically.
\end{remark}

\minorheading{Extension to multiple rigid bodies}
The construction extends to finitely many non-intersecting rigid bodies,
moving independently or linked by kinematic constraints, with one analytic
volume fraction for their union.  The formulation, qualifications, and
extension are given in Appendix~\ref{app:multiple-rigid-bodies}.  Subject to
the qualifications stated there, all properties and theorems established
below for a single body extend to the multiple-body formulation, while the
main text retains the single-body setting.

\subsection{Two-way coupled diffuse-interface formulation}
\label{sec:diffuse-flow}

Using the analytic geometry, the fluid and rigid-body states form a closed
two-way coupled system.  We use throughout the intrinsic conservative state
and its weighted counterpart
\begin{equation}
 \bU=(\rho,\bmm,\mathcal E)^\top,
 \qquad \bmm=\rho\bu,
 \qquad \mathcal E=\rho e+\frac{|\bmm|^2}{2\rho},
 \qquad \bW=\alpha\bU,
 \label{eq:states}
\end{equation}
where $\rho$, $\bu$, $e$, and $\mathcal E$ denote density, velocity,
specific internal energy, and total-energy density, respectively.  For the
ideal gas used below, the pressure is
\begin{equation}
 p=p(\bU):=(\gamma-1)\rho e
 =(\gamma-1)\left(\mathcal E-\frac{|\bmm|^2}{2\rho}\right),
 \qquad \gamma>1,
 \label{eq:ideal-gas-pressure}
\end{equation}
where $p(\,\cdot\,)$ denotes the equation-of-state map from the conservative
state $\bU$ in~\eqref{eq:states} to its thermodynamic pressure, and $\gamma$
is the ratio of specific heats.  The fluid equations are
\begin{equation}
\label{eq:fluid}
\boxed{\;
\begin{aligned}
\partial_t(\alpha\rho)+\nabla\cdot(\alpha\rho\bu)&=0,\\
\partial_t(\alpha\bmm)+\nabla\cdot\big(\alpha\bmm\otimes\bu+\alpha p\,\bId\big)&=p\,\nabla\alpha,\\
\partial_t(\alpha\mathcal E)+\nabla\cdot\big(\alpha(\mathcal E+p)\bu\big)&=p\,\vs\cdot\nabla\alpha,
\end{aligned}\;}
\end{equation}
or compactly $\partial_t\bW+\nabla\cdot\bF(\bW,\alpha)=\bS(\bW,\alpha,\vs)$ with
\begin{equation}
\bF=\begin{pmatrix}\alpha\bmm\\ \alpha\bmm\otimes\bu+\alpha p\bId\\ \alpha(\mathcal E+p)\bu\end{pmatrix},\qquad
\bS=p\begin{pmatrix}0\\ \nabla\alpha\\ \vs\cdot\nabla\alpha\end{pmatrix}.
\end{equation}
Equivalently,
$\bF(\bW,\alpha)=\alpha\Feul(\bU)$, where the intrinsic Euler flux is
\begin{equation}
 \Feul(\bU)
 =\bigl(\bmm,\ \bmm\otimes\bu+p\bId,\ 
        (\mathcal E+p)\bu\bigr)^\top .
 \label{eq:euler-flux}
\end{equation}
Since $\alpha$ is continuous and known, $\bS$ is a classical source term and no path in the sense of~\cite{DalMaso1995} is needed.

The pressure force and torque that close the Newton--Euler
system~\eqref{eq:rigid} are
\begin{equation}
\label{eq:force}
\boxed{\;
\bF_f(t)=-\int_\Omega p\,\nabla\alpha\dd\bx,\qquad
\bT_f(t)=-\int_\Omega(\bx-\bX)\times p\,\nabla\alpha\dd\bx ,\;}
\end{equation}
respectively.  In two dimensions, the scalar torque is
\[
T_f=-\int_\Omega p\big[(x_1-X_1)\partial_2\alpha-(x_2-X_2)\partial_1\alpha\big]\dd\bx .
\]

Thus the analytic geometry, \eqref{eq:fluid}, \eqref{eq:force}, and
\eqref{eq:rigid} form the closed two-way coupled system.

We now give a physical interpretation of the diffuse coupling.  Expanding
\eqref{eq:fluid} and using the transport identity
\eqref{eq:alpha-transport} gives
\begin{equation}
\begin{aligned}
 \alpha\bigl[\partial_t\rho+\nabla\cdot(\rho\bu)\bigr]
 +\rho(\bu-\vs)\cdot\nabla\alpha&=0,\\
 \alpha\bigl[\partial_t\bmm
 +\nabla\cdot(\bmm\otimes\bu+p\bId)\bigr]
 +\bmm(\bu-\vs)\cdot\nabla\alpha&=\mathbf0,\\
 \alpha\bigl[\partial_t\mathcal E
 +\nabla\cdot((\mathcal E+p)\bu)\bigr]
 +(\mathcal E+p)(\bu-\vs)\cdot\nabla\alpha&=0.
\end{aligned}
\label{eq:physical-relative-coupling}
\end{equation}
The continuous identities above use the globally smooth DE profile, for which
$\nabla\alpha$ is double-exponentially small, but not exactly zero, away from
the interface.  In floating-point arithmetic, the machine-equivalent
truncation of Remark~\ref{rem:de-machine-truncation} makes $\alpha$ exactly
constant and $\nabla\alpha=\mathbf0$ in every bulk region.  There,
\eqref{eq:physical-relative-coupling} reduces exactly to the Euler equations
for the intrinsic state $\bU$.  Within the
diffuse interface, all fluid--solid coupling enters through
$(\bu-\vs)\cdot\nabla\alpha$; because $\nabla\alpha$ is normal to the
diffuse level sets, this factor is precisely the relative normal motion of
the fluid and the body, weighted by the interface profile gradient.

\subsubsection{Model convergence: the roles of
\texorpdfstring{$\varepsilon$ and $\alpha_{\min}$}{epsilon and alpha-min}}
\label{sec:model-convergence-formal}

The present formulation is a diffuse-interface model containing a residual
solid-side fluid.  Its two modelling parameters have distinct roles:
$\varepsilon$ sets the thickness of the interfacial layer, whereas
$\alpha_{\min}$ sets the amount of fictitious fluid retained in the body.
For finite $(\varepsilon,\alpha_{\min})$, the model is therefore not identical to the
physical sharp-interface problem.  The latter consists of the Euler
equations in $\Omega_f(t)$, the inviscid moving-wall condition
\begin{equation}
 (\bu_e-\vs)\cdot\bn=0\qquad\text{on }\Gamma(t),
 \label{eq:physical-slip-wall}
\end{equation}
and the pressure loading
\begin{equation}
 \bF_f^\sharp=-\int_{\Gamma(t)}p_w\bn\,\dd S,
 \qquad
 \bT_f^\sharp=-\int_{\Gamma(t)}
  (\bx-\bX)\times p_w\bn\,\dd S ,
 \label{eq:physical-sharp-loading}
\end{equation}
where $\bu_e$ is the exterior-fluid velocity and $p_w$ is its wall-pressure
trace.  Conditions~\eqref{eq:physical-slip-wall}--
\eqref{eq:physical-sharp-loading} are the standard sharp-interface coupling
used, for example, by moving-grid, embedded-boundary, and cut-cell FSI
methods~\cite{HenshawSchwendeman2006,Monasse2012,Pasquariello2016,
Schneiders2016}.

We use \emph{model convergence} to mean the joint continuum limit
\begin{equation}
 (\varepsilon,\alpha_{\min})\longrightarrow(0,0),
 \label{eq:model-convergence-definition}
\end{equation}
in which the diffuse model formally approaches
\eqref{eq:physical-slip-wall}--\eqref{eq:physical-sharp-loading}.  The
arguments below identify the limiting behavior of the system.  They are
formal consistency arguments, not a rigorous convergence proof for
the parameterized family of nonlinear solutions.  Such a proof is beyond
the scope of this work.  Section~\ref{sec:acoustic-modelling-convergence}
provides numerical evidence for both parameter limits.

\minorheading{Sharp-interface limit at fixed $\alpha_{\min}>0$}
Let $\alpha_{\min}>0$ be fixed.  From~\eqref{eq:alpha-def},
\begin{equation}
 \alpha_{\varepsilon,\alpha_{\min}}
 \xrightarrow{\varepsilon\to0}
 \alpha_{0,\alpha_{\min}}
 :=\alpha_{\min}+(1-\alpha_{\min})\chi_{\Omega_f(t)}
 =\begin{cases}
    1,&\bx\in\Omega_f(t),\\
    \alpha_{\min},&\bx\in B(t),
   \end{cases}
 \label{eq:fixed-alphamin-sharp-alpha}
\end{equation}
where $\chi_{\Omega_f(t)}$ is the characteristic function of the exterior
fluid domain defined in Section~\ref{sec:formulation}.  Thus shrinking
$\varepsilon$ alone produces a geometrically sharp interface, but it does
not remove the solid-side fluid.

To make the resulting interface condition explicit, denote the exterior
physical-fluid and interior fictitious-fluid traces by subscripts $e$ and
$i$, respectively, set
$V_n:=\vs\cdot\bn$, $u_{k,n}:=\bu_k\cdot\bn$ for
$k\in\{e,i\}$, and write $\llbracket g\rrbracket:=g_e-g_i$.  Integrating
\eqref{eq:fluid} through a vanishing normal pillbox gives the formal jump
relations
\begin{equation}
\begin{aligned}
 \llbracket\alpha\rho(u_n-V_n)\rrbracket&=0,\\
 \llbracket\alpha\rho\bu(u_n-V_n)+\alpha p\bn\rrbracket
   &=(1-\alpha_{\min})p_\Gamma\bn,\\
 \llbracket\alpha\mathcal E(u_n-V_n)+\alpha p u_n\rrbracket
   &=(1-\alpha_{\min})p_\Gamma V_n,
\end{aligned}
\label{eq:fixed-alphamin-jump-conditions}
\end{equation}
where $\alpha_e=1$, $\alpha_i=\alpha_{\min}$, and $p_\Gamma$ denotes a
finite limiting interface pressure whose existence is assumed in this
formal argument.  We emphasize again that this is only a formal limiting
discussion; a rigorous proof of the existence of this limit is beyond the
scope of the present work.  In particular, the
mass relation in~\eqref{eq:fixed-alphamin-jump-conditions} is
\begin{equation}
 \boxed{\;
 \rho_e(u_{e,n}-V_n)
 =\alpha_{\min}\rho_i(u_{i,n}-V_n)=:j_\Gamma .\;}
 \label{eq:permeable-sharp-wall}
\end{equation}
For $\alpha_{\min}>0$, the exterior relative mass flux is therefore coupled
to the fictitious-fluid flux and need not vanish.  The limit is a sharp but
permeable transmission interface, rather than the physical impermeable
wall~\eqref{eq:physical-slip-wall}.  If the traces of the fictitious state
remain bounded, the leakage flux in~\eqref{eq:permeable-sharp-wall} is
$O(\alpha_{\min})$.

The same limit determines the rigid loading.  Since $\bn=\nabla d$ points
from the body into the exterior fluid,
\begin{equation}
 \nabla\alpha_{\varepsilon,\alpha_{\min}}
 =(1-\alpha_{\min})\mathcal H_\varepsilon'(d)\nabla d
 \rightharpoonup(1-\alpha_{\min})\bn\,\delta_{\Gamma(t)} .
 \label{eq:fixed-alphamin-gradient-limit}
\end{equation}
Consequently, the diffuse definitions~\eqref{eq:force} approach
\begin{equation}
 \bF_f\longrightarrow
 -(1-\alpha_{\min})\int_{\Gamma(t)}p_\Gamma\bn\,\dd S,
 \qquad
 \bT_f\longrightarrow
 -(1-\alpha_{\min})\int_{\Gamma(t)}
  (\bx-\bX)\times p_\Gamma\bn\,\dd S .
 \label{eq:fixed-alphamin-force-limit}
\end{equation}
Hence the fixed-$\alpha_{\min}$ sharp-interface limit contains both a
permeable interface and a residual $1-\alpha_{\min}$ scaling of the pressure
loading.  Kemm et
al.~\cite{Kemm2020} obtain the impermeable normal-velocity condition only
for a volume fraction whose solid-side value is exactly zero; their
generalized Rankine--Hugoniot analysis is consistent with the subsequent
$\alpha_{\min}\to0$ limit considered next.

The following prescribed-field estimate quantifies the geometric consistency
of the diffuse surface integral; it does not address the PDE limit above.

\begin{theorem}[Diffuse loading consistency at fixed $\alpha_{\min}$]
\label{thm:diffuse-loading-consistency}
Let $\Gamma(t)$ be a compact $C^2$ surface whose reach exceeds
$L_\alpha$, assume that its distance from $\partial\Omega$ is bounded below
independently of $\varepsilon$, and let
$\alpha_{\varepsilon,\alpha_{\min}}$ be defined by
\eqref{eq:alpha-def}, with $0<\alpha_{\min}<1$ fixed.
If $g\in W^{1,\infty}(\Omega)$ has trace $g_\Gamma$ on
$\Gamma(t)$, then
\begin{equation}
 \left\|
  \int_{\Omega}
       g(\bx)\nabla\alpha_{\varepsilon,\alpha_{\min}}(\bx,t)\,\dd\bx
  -(1-\alpha_{\min})
    \int_{\Gamma(t)}g_\Gamma\bn\,\dd S
 \right\|
 \le
 C_\Gamma(1-\alpha_{\min})\varepsilon
 \|g\|_{W^{1,\infty}(\Omega)},
 \label{eq:diffuse-surface-error}
\end{equation}
where $C_\Gamma$ is independent of $\varepsilon$ and of the rigid pose.
The estimate applies componentwise to vector-valued integrands.
\end{theorem}

Theorem~\ref{thm:diffuse-loading-consistency} is a direct adaptation of the
normal-coordinate estimate of Boyd et al.~\cite[Thm.~2]{Boyd2026}.  Their
argument is applied here to the smooth DE profile, with the tubular Jacobian
and the factor $1-\alpha_{\min}$ included.  The double-exponentially small
tail outside a fixed tubular neighbourhood is absorbed into the same bound;
the proof is
therefore not repeated.  Applying the theorem to a prescribed pressure field
$p\in W^{1,\infty}(\Omega)$ gives the explicit loading estimates
\begin{equation}
 \begin{aligned}
 \left\|
  \bF_f+(1-\alpha_{\min})
   \int_{\Gamma(t)}p|_{\Gamma(t)}\bn\,\dd S
 \right\|
 &\le C_F(1-\alpha_{\min})\varepsilon
   \|p\|_{W^{1,\infty}(\Omega)},\\
 \left\|
  \bT_f+(1-\alpha_{\min})
   \int_{\Gamma(t)}(\bx-\bX)\times p|_{\Gamma(t)}\bn\,\dd S
 \right\|
 &\le C_T(1-\alpha_{\min})\varepsilon
   \|p\|_{W^{1,\infty}(\Omega)},
 \end{aligned}
 \label{eq:diffuse-loading-error}
\end{equation}
where $C_T$ also depends on the body diameter.  These estimates concern the
loading integrals evaluated for a given smooth pressure field; they do not
establish convergence of the pressure produced by the nonlinear PDE or
identify its limiting interface pressure $p_\Gamma$.  The
$O(\varepsilon)$ bound need not be sharp: for the centred DE profile and
sufficiently smooth data and geometry, the first signed normal moment
vanishes and a higher rate may occur; no universal improved rate is asserted.

\minorheading{Fictitious-fluid limit $\alpha_{\min}\to0$}
The positive lower bound in~\eqref{eq:alpha-def} is indispensable
for computation: setting $\alpha_{\min}=0$ makes recovery of $\bU$ from
$\bW$ singular in the body and destroys the non-degenerate hyperbolic
evolution there.  For every finite $\alpha_{\min}>0$, however, the
deep-solid region contains an intrinsic Euler state.  We call this state the
\emph{fictitious fluid}.  It is not part
of the target physical problem, yet it can affect the exterior solution
through the transmission flux~\eqref{eq:permeable-sharp-wall}.

If the fictitious-fluid traces remain bounded and the exterior density
satisfies $\rho_e\ge\rho_*>0$ uniformly as $\alpha_{\min}\to0$, then
\begin{equation}
 j_\Gamma=\alpha_{\min}\rho_i(u_{i,n}-V_n)\longrightarrow0,
 \qquad
 (\bu_e-\vs)\cdot\bn\longrightarrow0 .
 \label{eq:alphamin-impermeable-limit}
\end{equation}
Thus the permeability vanishes and the physical slip-wall condition
\eqref{eq:physical-slip-wall} is recovered.  Moreover, if the formally
assumed interface pressure converges to the physical wall pressure, then
$p_\Gamma\to p_w$ and~\eqref{eq:fixed-alphamin-force-limit} becomes
\begin{equation}
 \bF_f\longrightarrow
 -\int_{\Gamma(t)}p_w\bn\,\dd S,
 \qquad
 \bT_f\longrightarrow
 -\int_{\Gamma(t)}(\bx-\bX)\times p_w\bn\,\dd S,
 \label{eq:alphamin-force-limit}
\end{equation}
which is precisely the physical sharp-interface loading
\eqref{eq:physical-sharp-loading}.  Equations
\eqref{eq:permeable-sharp-wall} and
\eqref{eq:fixed-alphamin-force-limit} formally indicate an
$O(\alpha_{\min})$ perturbation when all traces stay uniformly bounded, but
they do not constitute a general error estimate: the long-time dynamics of
the fictitious state can invalidate that boundedness assumption.  Both
$\varepsilon\to0$ and $\alpha_{\min}\to0$ are therefore essential to model
convergence in the sense of~\eqref{eq:model-convergence-definition}.

\section{Numerical scheme}
\label{sec:scheme}
\label{sec:numerics}

In this section, we present the numerical scheme for the proposed
fluid--rigid-body system.  Throughout, $\alpha$ is the analytic coefficient
$\alpha_{\varepsilon,\alpha_{\min}}$ in~\eqref{eq:alpha-def}, evaluated
pointwise from the current rigid configuration; it is neither projected into
the DG space nor advanced as an unknown.  We reserve a star exclusively for
numerical fluxes.  We first state the elementwise weak form to expose the
weighted state $\alpha\bU$ and the special quadrature strategy, and then give
the quadrature-expanded semi-discrete operator and time discretization.

\subsection{Elementwise DG weak form}
\label{sec:elementwise-weak-form}

The spatial discretization is written in two dimensions; the
tensor-product extension to three dimensions is direct.  Let
$\mathcal T_h$ be a fixed Cartesian partition of $\Omega$, and define
\begin{equation}
 \mathbb V_h^N
 :=\{v\in L^2(\Omega):v|_K\in\mathbb Q_N(K)
       \text{ for every }K\in\mathcal T_h\},
 \qquad
 \bU_h|_K=\sum_{a=1}^{n_p}\bU_{K,a}\phi_a ,
 \label{eq:dg-space}
\end{equation}
where $n_p=(N+1)^2$ and $\{\phi_a\}_{a=1}^{n_p}$ is the tensor-product
Lagrange basis at the $(N+1)^2$ Gauss--Lobatto--Legendre (GLL) nodes.
The same space is used for every Euler component and on every element.
Writing $\bU_h=(\rho_h,\bmm_h,\mathcal E_h)^\top$, the pressure associated
pointwise with the DG conservative state is
\begin{equation}
 p_h(\bx,t):=p\bigl(\bU_h(\bx,t)\bigr),
 \label{eq:discrete-pressure}
\end{equation}
where the equation-of-state map $p(\,\cdot\,)$ is defined in
\eqref{eq:ideal-gas-pressure}.  At every quadrature node, $p_h$ is evaluated
pointwise from the corresponding value of $\bU_h$ through this equation of
state.

Before choosing any quadrature, multiply~\eqref{eq:fluid} by a scalar test
function $\phi\in\mathbb Q_N(K)$ and integrate its flux divergence by parts.
The target elementwise weak form is
\begin{equation}
\boxed{\;
\begin{aligned}
 \frac{\dd}{\dd t}\int_K\alpha\bU_h\phi\,\dd\bx
 ={}&\int_K\alpha\Feul(\bU_h):\nabla\phi\,\dd\bx
 -\int_{\partial K}\alpha\,
   \Feul^*(\bU_h^-,\bU_h^+;\bn_K)\phi\,\dd s\\
 &+\int_K p_h
 \begin{pmatrix}
 0\\ \nabla\alpha\\ \vs\cdot\nabla\alpha
 \end{pmatrix}\phi\,\dd\bx ,
\end{aligned}\;}
\label{eq:target-weak-form}
\end{equation}
Here $\bn_K$ is the outward unit normal, $\bU_h^-$ and $\bU_h^+$ are the
interior and exterior traces, $\Feul^*$ is a consistent numerical
flux, and the derived pressure $p_h$ is defined in
\eqref{eq:discrete-pressure}.  Equation~\eqref{eq:target-weak-form} is not yet the
semi-discrete scheme: none of its volume or face integrals has been assigned
a quadrature rule.

In~\eqref{eq:target-weak-form} and the following spatial discretization, we
advance the $\alpha$-weighted variable $\alpha\bU$, rather than $\bU$.
There are two reasons for this choice.  First, if the coefficient vector
$\mathbf U_K$ were advanced directly, the time-dependent weighted mass matrix
$M_K$ would have to be differentiated and the element equation would
take the form
\begin{equation}
 M_K\frac{\dd\mathbf U_K}{\dd t}
 =\mathbf R_K(\mathbf U_K,\alpha)-\dot M_K\mathbf U_K,
 \label{eq:direct-U-product-rule}
\end{equation}
where $\mathbf R_K$ is the DG flux--source residual.  The separate
approximation of $\dot M_K\mathbf U_K$ would then have to be exactly
compatible with the geometry quadratures in $\mathbf R_K$.  Second, the
weighted formulation makes the positivity proof for the weighted cell
average, the coupled conservation identities, and the moment preservation of
the post-processing operators direct.  Without a compatible discretization
of $\dot M_K\mathbf U_K$, these algebraic properties would no longer follow
directly from~\eqref{eq:direct-U-product-rule}.

\begin{remark}[Post-processing under a weighted invariant]
The weighted update also constrains post-processing: the OE and Zhang--Shu
limiters modify the intrinsic polynomial $\bU_h$ but must preserve its
$\alpha$-weighted moment rather than the ordinary cell average.  The
compatible constructions are given in Sections~\ref{sec:oe}
and~\ref{sec:positivity}.
\end{remark}

\subsection{Special DG quadrature strategy}
\label{sec:special-quadrature}

By Remark~\ref{rem:de-machine-truncation}, the implemented coefficient
$\alpha$ is exactly constant on a bulk element but a steep, non-polynomial
function on an interface element.  Resolving the latter requires higher-order
quadrature, whereas a bulk residual can use the native rule.  We therefore
transfer the geometric partition of Section~\ref{sec:geometric-setting} to
the fixed mesh and assign quadrature rules by element and face type.

\subsubsection{Element classification}
\label{sec:element-classification}

For a fixed rigid configuration, define
\begin{equation}
 \mathcal T_\Gamma(t)
 :=\{K\in\mathcal T_h:K\cap\Gamma_\varepsilon(t)\ne\varnothing\},
 \qquad
 \mathcal T_{\rm bulk}(t)
 :=\mathcal T_h\setminus\mathcal T_\Gamma(t).
 \label{eq:element-classes}
\end{equation}
Elements in $\mathcal T_\Gamma$ are \emph{interface elements}; elements in
$\mathcal T_{\rm bulk}$ are \emph{bulk elements}.  The latter include both
pure-fluid and deep-solid elements.  A bulk element is called a
\emph{transition bulk element} if at least one of its faces is shared with an
interface element.  This name records a face-integration requirement; it does
not define a third approximation space or a third disjoint element class.

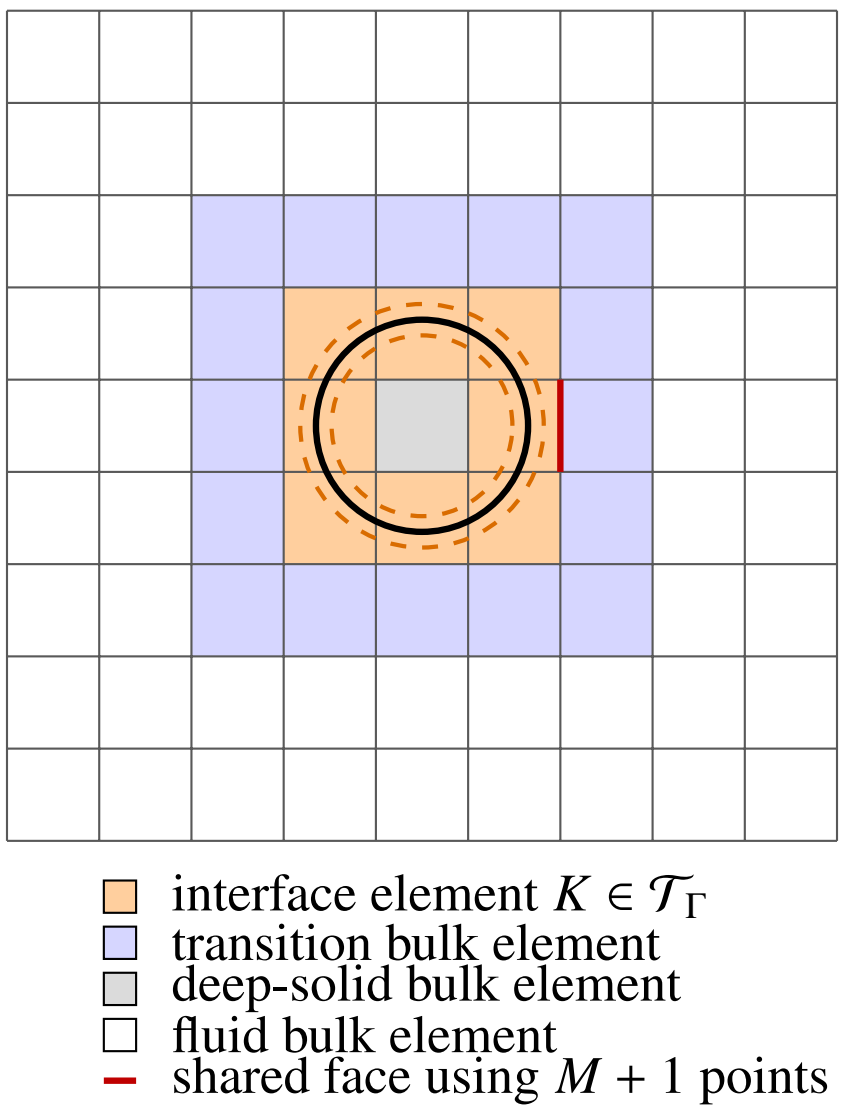
\begin{figure}[!htb]
\centering
\begin{tikzpicture}[scale=0.61,>=Latex]
  \foreach \i/\j in {2/2,3/2,4/2,5/2,6/2,
                       2/3,6/3,2/4,6/4,2/5,6/5,
                       2/6,3/6,4/6,5/6,6/6}
    {\fill[blue!16] (\i,\j) rectangle ++(1,1);}
  \foreach \i/\j in {3/3,4/3,5/3,3/4,5/4,3/5,4/5,5/5}
    {\fill[orange!38] (\i,\j) rectangle ++(1,1);}
  \fill[gray!28] (4,4) rectangle ++(1,1);
  \draw[step=1cm,black!65,thin] (0,0) grid (9,9);
  \draw[very thick] (4.5,4.5) circle (1.15);
  \draw[thick,dashed,orange!85!black] (4.5,4.5) circle (0.98);
  \draw[thick,dashed,orange!85!black] (4.5,4.5) circle (1.32);
  \draw[very thick,red!75!black] (6,4) -- (6,5);
  \fill[orange!38] (1.05,-0.78) rectangle (1.40,-0.43);
  \draw (1.05,-0.78) rectangle (1.40,-0.43);
  \node[anchor=west] at (1.58,-0.60)
    {interface element $K\in\mathcal T_\Gamma$};
  \fill[blue!16] (1.05,-1.28) rectangle (1.40,-0.93);
  \draw (1.05,-1.28) rectangle (1.40,-0.93);
  \node[anchor=west] at (1.58,-1.10) {transition bulk element};
  \fill[gray!28] (1.05,-1.78) rectangle (1.40,-1.43);
  \draw (1.05,-1.78) rectangle (1.40,-1.43);
  \node[anchor=west] at (1.58,-1.60) {deep-solid bulk element};
  \fill[white] (1.05,-2.28) rectangle (1.40,-1.93);
  \draw (1.05,-2.28) rectangle (1.40,-1.93);
  \node[anchor=west] at (1.58,-2.10) {fluid bulk element};
  \draw[very thick,red!75!black] (1.05,-2.60) -- (1.40,-2.60);
  \node[anchor=west] at (1.58,-2.60)
    {shared face using $M+1$ points};
\end{tikzpicture}
\caption{\textbf{\textit{Special DG quadrature strategy.}}
Orange cells are interface elements.  Blue cells are transition bulk
elements.  White and gray cells are ordinary fluid and deep-solid bulk
elements, respectively.  The red interface--bulk face is evaluated with one
shared interface rule.}
\label{fig:element-classification}
\end{figure}

Figure~\ref{fig:element-classification} illustrates these roles.

The exact intersection in~\eqref{eq:element-classes} is replaced in the
implementation by the following conservative test.

\begin{lemma}[Safe nine-probe classification]
\label{lem:nine-probe}
Let $K$ be a rectangle of side lengths $\Delta x_K$ and $\Delta y_K$, and
let $\{\bx_{K,j}\}_{j=1}^9$ contain its four vertices, four face centres and
centre.  Define
\[
 r_K^{\rm probe}:=\frac14\sqrt{\Delta x_K^2+\Delta y_K^2},
 \qquad
 d_K^{\min}:=\min_jd(\bx_{K,j}),
 \qquad
 d_K^{\max}:=\max_jd(\bx_{K,j}).
\]
Then
\begin{equation}
\label{eq:band}
\begin{aligned}
 d_K^{\min}-r_K^{\rm probe}\ge L_\alpha
 &\ \Longrightarrow\ K\ \text{is pure fluid},\\
 d_K^{\max}+r_K^{\rm probe}\le-L_\alpha
 &\ \Longrightarrow\ K\ \text{is deep solid},\\
 \text{otherwise}
 &\ \Longrightarrow\ K\in\mathcal T_\Gamma .
\end{aligned}
\end{equation}
Consequently, an element is labelled as bulk only when it lies entirely
outside the numerically active layer $\Gamma_\varepsilon(t)$; every unresolved
case is conservatively assigned to $\mathcal T_\Gamma$.
\end{lemma}

\begin{proof}
Every point $\bx\in K$ lies within $r_K^{\rm probe}$ of at least one probe
$\bx_{K,j}$.  Since signed distance is $1$-Lipschitz,
$|d(\bx)-d(\bx_{K,j})|\le r_K^{\rm probe}$.  Hence the first condition
in~\eqref{eq:band} implies $d(\bx)\ge L_\alpha$ throughout $K$, and the second
implies $d(\bx)\le-L_\alpha$ throughout $K$.  All remaining cases are
conservatively assigned to $\mathcal T_\Gamma$.
\end{proof}

\subsubsection{Volume and face quadrature rules}
\label{sec:quadrature-rules}

We use a native $(N+1)$-point and a higher-order $(M+1)$-point GLL rule in
each coordinate, with $M>N$.  The weighted moment
$\int_K\alpha\bU_h\phi\,\dd\bx$ on the left-hand side of
\eqref{eq:target-weak-form} is evaluated with the higher-order rule on every
element.  On the right-hand side, a bulk element uses the native rule for the
flux volume and geometric source, whereas an interface element uses the
higher-order rule.  Thus the higher-order mass quadrature is uniform across the
mesh, while residual overintegration is restricted to the elements in which
the non-polynomial geometry must be resolved.  The boundary-flux integral is
treated by the shared face rule described below.

On an interior face, the two neighbours always use one shared quadrature, so
that the numerical flux is evaluated at the same points and inserted into
the two residuals with opposite signs.  There are three cases:
\begin{itemize}
 \item a bulk--bulk face uses the $(N+1)$-point one-dimensional GLL rule;
 \item an interface--interface face uses the $(M+1)$-point one-dimensional
       GLL rule;
 \item an interface--bulk face uses the $(M+1)$-point rule on both sides.
\end{itemize}
A physical boundary face uses the rule associated with its adjacent element.
Consequently, a transition bulk element still uses the native rule in its
volume, but uses $M+1$ face points on every face touching an interface
element and $N+1$ points on each remaining face.  The use of different face
orders on the same transition element changes neither conservation nor the
numerical flux itself.

The classification changes only the integration rule: every element retains
the same $\mathbb Q_N$ polynomial, $(N+1)^2$ solution DOFs and test space.
Values at higher-order quadrature points are obtained by evaluating that
polynomial, without introducing another approximation space or projection.

\subsubsection{Interface resolution}
\label{sec:interface-resolution-analysis}

A representative weighted integrand has the form $\alpha P_{d_N}$, where
$P_{d_N}$ collects the polynomial factors from the degree-$N$ trial state,
test function and locally polynomialized flux, with effective coordinate
degree $d_N\lesssim2N$.  The native $(N+1)$-point GLL rule is exact through
degree $2N-1$, while an $(M+1)$-point rule is exact through degree $2M-1$.
Reserving approximately degree $2N$ for $P_{d_N}$ therefore leaves the
geometry budget
\begin{equation}
 k_\alpha^{\rm budget}=2M-1-2N=2(M-N)-1 .
 \label{eq:geometry-quadrature-budget}
\end{equation}
The number of elements spanning the diffuse layer is proportional to
$\varepsilon/h$, up to the fixed profile-width factor.  Combining it with
\eqref{eq:geometry-quadrature-budget} gives the dimensionless diagnostic
\begin{equation}
 \chi_{N,M}
 :=\bigl[2(M-N)-1\bigr]\frac{\varepsilon}{h}.
 \label{eq:geometry-resolution-index}
\end{equation}
The index $\chi_{N,M}$ is a resolution diagnostic rather than an a priori
error bound because the Euler flux is nonlinear and $\alpha$ is not a
polynomial.  If either $\varepsilon/h$ or $M-N$ is too small, the weighted
mass, flux and source integrals can be under-resolved; accuracy and moving
free-stream preservation may then deteriorate.  Once the profile is adequately resolved, the
quadrature error rapidly saturates, and further increases of either parameter
bring little benefit.  Section~\ref{sec:interface-resolution-test} varies
$M-N$ and $\varepsilon/h$ separately to identify their respective effects
and gives practical resolution guidance for $N=2,3$.
\subsection{Semi-discrete DG formulation}
\label{sec:semi-discrete}

At each evaluation of the semi-discrete operator, the analytic geometry is
re-evaluated and the elements are reclassified.  We first define the
integration operator, then the weighted moment and intrinsic-state recovery,
and finally the four contributions to the coupled residual.

Let $\widehat K=[-1,1]^2$, let $\Phi_K:\widehat K\to K$ be the affine map,
and set $J_K:=|\det D\Phi_K|$.  More explicitly, the tensor-product basis
introduced in~\eqref{eq:dg-space} is constructed from the one-dimensional
degree-$N$ Lagrange functions $\{\ell_i^{(N)}\}_{i=0}^N$ at the GLL solution
nodes:
\begin{equation}
 \ell_i^{(N)}(\xi_j^{(N)})=\delta_{ij},
 \qquad
 \phi_a\bigl(\Phi_K(\xi,\eta)\bigr)
 =\ell_{a_1}^{(N)}(\xi)\ell_{a_2}^{(N)}(\eta),
 \label{eq:tensor-product-nodal-basis}
\end{equation}
where $a\leftrightarrow(a_1,a_2)$ and $b\leftrightarrow(b_1,b_2)$ denote
tensor-product solution-node indices.  For either quadrature degree
$\nu\in\{N,M\}$, define the element integration functional
\begin{equation}
 \mathcal Q_K^{(\nu)}(f)
 :=J_K\sum_{r=0}^{\nu}\sum_{s=0}^{\nu}
 \varpi_r^{(\nu)}\varpi_s^{(\nu)}
 f\!\left(\Phi_K(\xi_r^{(\nu)},\xi_s^{(\nu)})\right),
 \label{eq:element-quadrature-functional}
\end{equation}
where $\{\xi_r^{(\nu)},\varpi_r^{(\nu)}\}_{r=0}^{\nu}$ are the $(\nu+1)$-point
one-dimensional GLL nodes and weights.  Equation
\eqref{eq:element-quadrature-functional} is applied componentwise when $f$
is vector valued.  In general, we use different quadrature degrees for the
residual on bulk and interface elements, namely,
\begin{equation}
 \nu_K:=
 \begin{cases}
  N,&K\in\mathcal T_{\rm bulk}(t),\\
  M,&K\in\mathcal T_\Gamma(t).
 \end{cases}
 \label{eq:residual-quadrature-degree}
\end{equation}
Thus the cell-volume residual uses $\mathcal Q_K^{(\nu_K)}$.  In contrast,
the mass matrix uses the same quadrature degree $M$ on every element, as
explained in the following subsection.

\subsubsection{Weighted moments and intrinsic-state recovery}
\label{sec:analytic-mass}

For each basis function in~\eqref{eq:dg-space}, the advanced variable is
the weighted moment
\begin{equation}
 \bW_{K,a}
 :=\mathcal Q_K^{(M)}(\alpha\bU_h\phi_a),
 \qquad a=1,\ldots,n_p.
 \label{eq:W}
\end{equation}
Collect the degree-$N$ coefficients and their moments in the
$n_p\times4$ arrays
\begin{equation}
 \mathbf U_K:=\bigl(\bU_{K,1},\ldots,\bU_{K,n_p}\bigr)^\top,
 \qquad
 \mathbf W_K:=\bigl(\bW_{K,1},\ldots,\bW_{K,n_p}\bigr)^\top .
 \label{eq:element-coefficient-vectors}
\end{equation}
Then
\begin{equation}
 M_K(t)\mathbf U_K=\mathbf W_K,\qquad
 (M_K)_{ab}(t)
 :=\mathcal Q_K^{(M)}(\alpha\phi_a\phi_b),
 \qquad a,b=1,\ldots,n_p.
 \label{eq:analytic-stage-mass}
\end{equation}
The uniform mass quadrature admits distinct efficient realizations for the
constant bulk profile and the non-polynomial interface profile.

One quadrature degree for the mass matrix on all elements is important when
the body moves.  If the mass rule followed the element class, $M_K(t)$ would
jump whenever $K$ changed class although the geometry varies continuously;
at fixed $\mathbf W_K$, this would produce an artificial jump in
$M_K^{-1}\mathbf W_K$.  Moreover, $M_K(t)$ would have no classical time
derivative at a switching time, whereas the free-stream identity of
Theorem~\ref{thm:freestream} requires this derivative.  Using
$\mathcal Q_K^{(M)}$ on every element removes this classification dependence.

\minorheading{Bulk elements}
On $K\in\mathcal T_{\rm bulk}$, the analytic profile is constant,
$\alpha|_K=\alpha_K$, with the two prescribed values
\begin{equation}
 \alpha_K=
 \begin{cases}
  1,&K\ \text{is a pure-fluid bulk element},\\
  \alpha_{\min},&K\ \text{is a deep-solid bulk element}.
 \end{cases}
 \label{eq:bulk-alpha-values}
\end{equation}
Using the basis notation in~\eqref{eq:tensor-product-nodal-basis}, introduce
the one-dimensional reference matrix
\begin{equation}
 (\mathsf M_1^{(M)})_{ij}
 :=\sum_{r=0}^{M}\varpi_r^{(M)}
 \ell_i^{(N)}\!\left(\xi_r^{(M)}\right)
 \ell_j^{(N)}\!\left(\xi_r^{(M)}\right),
 \label{eq:bulk-reference-mass}
\end{equation}
The bulk mass matrix is then
\begin{equation}
 (M_K)_{ab}
 =\alpha_KJ_K
 (\mathsf M_1^{(M)})_{a_1b_1}(\mathsf M_1^{(M)})_{a_2b_2}.
 \label{eq:bulk-high-order-mass}
\end{equation}
The matrix $\mathsf M_1^{(M)}$ and its inverse are precomputed once, and
\eqref{eq:bulk-high-order-mass} and its inverse are applied by two
one-dimensional tensor contractions.  Thus no elementwise dense
factorization is required in the bulk.  A transition bulk element uses the
same high-order mass matrix; its shared-face rule does not alter
\eqref{eq:bulk-high-order-mass}.

\minorheading{Interface elements}
On $K\in\mathcal T_\Gamma$, the coefficient $\alpha$ is
non-polynomial and the mass matrix is evaluated with $\mathcal Q_K^{(M)}$:
\begin{equation}
 (M_K)_{ab}
 =J_K\sum_{r=0}^{M}\sum_{s=0}^{M}
  \varpi_r^{(M)}\varpi_s^{(M)}
  \alpha_{K,rs}\,
  \phi_a(\bx_{K,rs})\phi_b(\bx_{K,rs}),
 \label{eq:interface-weighted-mass}
\end{equation}
where
$\bx_{K,rs}:=\Phi_K(\xi_r^{(M)},\xi_s^{(M)})$ and
$\alpha_{K,rs}:=\alpha(\bx_{K,rs},t)$.
Since $\alpha\ge\alpha_{\min}>0$ and the GLL
weights are positive, both the bulk and interface realizations of $M_K$ are
symmetric positive definite and hence invertible.  For each interface
element, the implementation assembles~\eqref{eq:interface-weighted-mass} and
computes the Cholesky factorization $M_K=C_KC_K^\top$.  Density, all momentum
components, and total energy are recovered as multiple right-hand sides of
the same triangular solves.

The coefficient array $\mathbf W_K$ is the evolved fluid unknown.  At each
operator evaluation, $M_K$ is given by~\eqref{eq:bulk-high-order-mass} on a
bulk element and by~\eqref{eq:interface-weighted-mass} on an interface
element, after which the intrinsic polynomial is recovered from
\begin{equation}
 \mathbf U_K=M_K^{-1}\mathbf W_K .
 \label{eq:intrinsic-state-recovery}
\end{equation}
The current analytic geometry therefore determines the algebraic recovery of
the physical state from the stored weighted coefficients.

\subsubsection{Fluid residual and discrete rigid loading}
\label{sec:fluid-residual-loading}

The right-hand side of the elementwise weak form~\eqref{eq:target-weak-form}
contains a volume Euler-flux term, a face numerical-flux term and a
geometric source.  The same geometric functional also defines the
equal-and-opposite rigid force and torque.  We now specify the discretization
of these four contributions in this order.

Fix an element $K$, let $\nu_K$ be defined by
\eqref{eq:residual-quadrature-degree}, and set
$n_q=(\nu_K+1)^2$.
Let $\{(\bx_q,\varpi_q)\}_{q=1}^{n_q}$ be the resulting volume rule.
For the local operators below we suppress the element subscript $K$ and set
\begin{equation}
 V_{qa}:=\phi_a(\bx_q),\qquad
 H:=\operatorname{diag}(\varpi_1,\ldots,\varpi_{n_q}).
 \label{eq:volume-evaluation-weight-matrices}
\end{equation}
For $i=1,2$, let $D_i$ be the tensor-product GLL differentiation matrix in
the physical coordinate $x_i$ on the selected $\nu_K$ grid, and
set
\begin{equation}
 G_i:=D_iV,
 \qquad (G_i)_{qa}=\partial_{x_i}\phi_a(\bx_q).
 \label{eq:rectangular-gradient-matrix}
\end{equation}
Thus $V=I$ on a bulk element, whereas on an interface element $V$ is
the tensor interpolation from the degree-$N$ solution nodes to the
$(M+1)^2$ quadrature nodes.  On a face $f$, define similarly
\begin{equation}
 (\widehat E_f)_{ra}:=\phi_a(\widehat\bx_{f,r}),\qquad
 \widehat H_f:=\operatorname{diag}
 (\widehat\varpi_{f,1},\ldots,\widehat\varpi_{f,n_f}),
 \label{eq:face-evaluation-weight-matrices}
\end{equation}
where $\{(\widehat\bx_{f,r},\widehat\varpi_{f,r})\}_{r=1}^{n_f}$ is the
single-valued shared-face rule of Section~\ref{sec:special-quadrature}.
The hat distinguishes this numerical-flux rule from the native
element-boundary rule introduced below.  The quantities
$\varpi_r^{(\nu)}$ are reference GLL weights.  By contrast, the
unparenthesized volume and face weights used in the local operators include
the corresponding affine metric factors.  In particular, if
$q\leftrightarrow(r,s)$, then
\begin{equation}
 \varpi_q
 =J_K\varpi_r^{(\nu_K)}\varpi_s^{(\nu_K)},
 \qquad
 \sum_{q=1}^{n_q}\varpi_q f(\bx_q)
 =\mathcal Q_K^{(\nu_K)}(f),
 \label{eq:physical-volume-weights}
\end{equation}
whereas both the native face weights $\varpi_{f,r}$ and the shared weights
$\widehat\varpi_{f,r}$ include the physical face Jacobian $|f|/2$.  The
matrices $D_i$ and all tensor
interpolation and trace matrices are
precomputed on the reference element; only the affine metric factors depend
on $K$.

\minorheading{Volume integration}
The Euler flux contribution inside $K$ is
\begin{equation}
 \bR_{K,a}^{\rm vol}
 :=\sum_{q=1}^{n_q}\varpi_q\alpha_q
 \Feul(\bU_q):\nabla\phi_a(\bx_q),
 \label{eq:volume-residual}
\end{equation}
where
$\alpha_q:=\alpha(\bx_q,t)$ and
$\bU_q:=\bU_h(\bx_q)$.

For the matrix form, let
\begin{equation}
 \boldsymbol\alpha:=(\alpha_1,\ldots,\alpha_{n_q})^\top,
 \qquad A:=\operatorname{diag}(\boldsymbol\alpha),
 \label{eq:weighted-volume-flux-vector}
\end{equation}
and let $\mathbf F_i\in\Real^{n_q\times4}$ collect the Euler flux in
direction $x_i$, with row $q$ equal to $\bF_i(\bU_q)^\top$, where
$\Feul=(\bF_1,\bF_2)$.  Collecting
$\bR_{K,a}^{\rm vol}$ over all test indices gives
\begin{equation}
 \boxed{
 \mathbf R_K^{\rm vol}
 =\sum_{i=1}^2G_i^{\mathsf T}HA\mathbf F_i .}
 \label{eq:volume-residual-matrix}
\end{equation}
Equation~\eqref{eq:volume-residual-matrix} is the usual weak nodal-DG volume
operator, evaluated on the element-dependent GLL grid.

\minorheading{Face flux}

For a face normal $\bn$, we use the local Lax--Friedrichs flux
\citep{Kopriva2009}
\begin{equation}
 \Feul^*(\bU^-,\bU^+;\bn)
 :=\frac12\bigl(\Feul(\bU^-)+\Feul(\bU^+)\bigr)\cdot\bn
   -\frac{\lambda}{2}(\bU^+-\bU^-),
 \qquad
 \lambda:=\max_{\pm}\bigl(|\bu^\pm\cdot\bn|+a^\pm\bigr).
 \label{eq:lf}
\end{equation}
For the orientation fixed by $\bn=\bn_{K,f}$, $\bU^-$ is the trace from the
interior of $K$, whereas $\bU^+$ is the trace from the neighbouring element;
on a physical boundary, $\bU^+$ is the prescribed exterior boundary state.
Here $a^\pm=\sqrt{\gamma p^\pm/\rho^\pm}$ are their sound speeds.  Since the
analytic geometry is single valued on every face, the complete face
contribution is
\begin{equation}
 \bR_{K,a}^{\rm face}
 :=-\sum_{f\subset\partial K}\sum_{r=1}^{n_f}
 \widehat\varpi_{f,r}\widehat\alpha_{f,r}
 \Feul^*(\bU_{f,r}^-,\bU_{f,r}^+;\bn_{K,f})
 \phi_a(\widehat\bx_{f,r}),
 \label{eq:face-residual}
\end{equation}
where $\widehat\alpha_{f,r}:=\alpha(\widehat\bx_{f,r},t)$,
$\bU_{f,r}^\pm:=\bU_h^\pm(\widehat\bx_{f,r})$, and $\bn_{K,f}$ is the outward unit
normal of $K$ on $f$.  The common face points make the two interior-face
contributions cancel pointwise when elements are summed.

Define the diagonal face geometry and nodal numerical-flux arrays by
\begin{equation}
 A_f:=\operatorname{diag}
 (\widehat\alpha_{f,1},\ldots,\widehat\alpha_{f,n_f}),
 \qquad
 (\mathbf F_f^*)_{r,:}
 :=\Feul^*(\bU_{f,r}^-,\bU_{f,r}^+;\bn_{K,f})^\top.
 \label{eq:weighted-face-flux-vector}
\end{equation}
The matrix form of~\eqref{eq:face-residual} is therefore
\begin{equation}
 \boxed{
 \mathbf R_K^{\rm face}
 =-\sum_{f\subset\partial K}\widehat E_f^{\mathsf T}
   \widehat H_fA_f\mathbf F_f^* .}
 \label{eq:face-residual-matrix}
\end{equation}

\minorheading{Geometric source}

We first rewrite the geometric source at the continuous level.  For a vector
field $\bw$ and a DG test function $\phi\in\mathbb Q_N(K)$, represented in the
tensor-product nodal basis~\eqref{eq:tensor-product-nodal-basis}, the relevant
element functional is
\begin{equation}
 \mathscr L_K(\bw;\phi)
 :=\int_K p_h\phi\,\bw\cdot\nabla\alpha\,\dd\bx .
 \label{eq:continuous-geometric-source}
\end{equation}
The momentum sources in~\eqref{eq:target-weak-form} correspond to
$\bw=\be_1,\be_2$, while the energy source corresponds to
$\bw=\vs$, with $\vs$ defined in~\eqref{eq:vs}.  The product rule and the
divergence theorem give the general identity
\begin{equation}
 \mathscr L_K(\bw;\phi)
 =\int_{\partial K}\alpha p_h\phi\,
       \bw\cdot\bn_K\,\dd s
     -\int_K\alpha\nabla\cdot(p_h\phi\bw)\,\dd\bx .
\label{eq:geometric-source-ibp}
\end{equation}
We discretize the integrated form~\eqref{eq:geometric-source-ibp}, rather
than inserting the steep analytic derivative $\nabla\alpha$ directly
into~\eqref{eq:continuous-geometric-source}, for two reasons.  First, the
geometry then enters only through its point values, avoiding a separate
evaluation of a sharply varying analytic derivative.  Second, the resulting
volume--boundary pairing can use exactly the SBP operator appearing in the
Euler pressure residual.  This common algebraic structure produces the
pressure--source cancellation required by the well-balance and free-stream
arguments in Theorems~\ref{thm:wb} and~\ref{thm:freestream}.

The native volume rule of element $K$ contains $(\nu_K+1)^2$ tensor-product
GLL nodes.  Let
$\{(\bx_{f,r},\varpi_{f,r})\}_{r=1}^{\nu_K+1}$ be its native rule on face
$f$.  Because these face nodes are a subset of the tensor-product volume
nodes, define the restriction and face-weight matrices explicitly by
\begin{equation}
 (R_f)_{rq}:=
 \begin{cases}
  1,&\bx_q=\bx_{f,r},\\
  0,&\text{otherwise},
 \end{cases}
 \qquad
 H_f:=\operatorname{diag}
 (\varpi_{f,1},\ldots,\varpi_{f,\nu_K+1}).
 \label{eq:native-face-operators}
\end{equation}
For the shared numerical-flux operators introduced in
\eqref{eq:face-evaluation-weight-matrices}, an ordinary face satisfies
$\widehat E_f=R_f$ and $\widehat H_f=H_f$.  On a
transition face viewed from its bulk neighbour, $R_f$ and $H_f$ use the
$N+1$ native face nodes, whereas $\widehat E_f$ evaluates the degree-$N$
trace at the shared $M+1$ nodes and $\widehat H_f$ contains their weights.
Using the native operators, define
\begin{equation}
 B_i
 :=\sum_{f\subset\partial K}R_f^{\mathsf T}
 H_f\,n_{f,i}R_f,
 \qquad i=1,2.
 \label{eq:sbp-boundary-matrix}
\end{equation}
where $n_{f,i}$ is the $x_i$ component of the outward normal.
The local SBP pair consists of the physical volume matrix $H$, the
physical-coordinate differentiation matrix $D_i$, and the native boundary
matrices $H_f$ entering~\eqref{eq:sbp-boundary-matrix}.  The shared matrix
$\widehat H_f$ belongs only to the numerical-flux operator
\eqref{eq:face-residual-matrix}; on a transition face it is not substituted
for $H_f$ in $B_i$.

Let $\boldsymbol p$ contain the values of $p_h$ at the local volume nodes,
and define
\begin{equation}
 P:=\operatorname{diag}(\boldsymbol p),\qquad
 W_i(\bw):=\operatorname{diag}\bigl(w_i(\bx_1),\ldots,w_i(\bx_{n_q})\bigr).
 \label{eq:source-diagonal-matrices}
\end{equation}
We discretize~\eqref{eq:geometric-source-ibp} with these native volume and
boundary rules and denote the resulting functional again by
$\mathscr L_K$.  For every test function $\phi_a$, define
\begin{equation}
\begin{aligned}
 \mathscr L_K(\bw;\phi_a)
 :={}&\sum_{f\subset\partial K}\sum_{r=1}^{\nu_K+1}
 \varpi_{f,r}\alpha_{f,r}p_{f,r}
 \phi_a(\bx_{f,r})\,\bw(\bx_{f,r})\cdot\bn_f\\
 &-\sum_{q=1}^{n_q}\varpi_q\alpha_q
 \left[\nabla_h\cdot(p_h\phi_a\bw)\right]_q .
\end{aligned}
 \label{eq:sbp-geometric-source-component}
\end{equation}
Here $\alpha_{f,r}:=\alpha(\bx_{f,r},t)$ and
$p_{f,r}:=p(\bU_h^-(\bx_{f,r}))$.  The symbol $\nabla_h$ means that $D_i$
is applied to the complete nodal product $p_h\phi_aw_i$.

Collecting~\eqref{eq:sbp-geometric-source-component} over all test indices
gives the matrix identity
\begin{equation}
\boxed{
 \boldsymbol\ell_K(\bw)
 :=\sum_{i=1}^2V^{\mathsf T}PW_i(\bw)
 \left(B_i-D_i^{\mathsf T}H\right)\boldsymbol\alpha,
 \qquad
 (\boldsymbol\ell_K(\bw))_a=\mathscr L_K(\bw;\phi_a).}
 \label{eq:Gw}
\end{equation}
In the continuous equations, the geometric source is zero wherever
$\alpha$ is constant.  The following result shows that
\eqref{eq:Gw} preserves this property algebraically; otherwise a nonphysical
volume force would be introduced throughout the bulk.

\begin{lemma}[Algebraic vanishing of the geometric source in the bulk]
\label{lem:bulk-source-vanishing}
For every bulk element $K$, every discrete pressure field and every test
function $\phi_a$, the SBP source~\eqref{eq:Gw} satisfies
\begin{equation}
 \mathscr L_K(\bw;\phi_a)=0.
 \label{eq:bulk-source-zero}
\end{equation}
\end{lemma}
\begin{proof}
The tensor-product GLL operators satisfy
\begin{equation}
 HD_i+D_i^{\mathsf T}H=B_i,
 \qquad D_i\boldsymbol1=\boldsymbol0,
 \label{eq:element-sbp-identity}
\end{equation}
which is the matrix form of the elementwise discrete divergence theorem
\citep{Kopriva2009,Gassner2013}.  Substitution into~\eqref{eq:Gw}, together
with commutativity of the diagonal matrices $H$, $P$, and $W_i(\bw)$, gives
the equivalent strong form
\begin{equation}
 \boldsymbol\ell_K(\bw)
 =V^{\mathsf T}HP
 \left(\sum_{i=1}^2W_i(\bw)D_i\right)\boldsymbol\alpha.
 \label{eq:geometric-source-strong-form}
\end{equation}
This equivalence uses only the SBP identity; in particular, it does not
assume a discrete Leibniz rule for the generally non-polynomial nodal
product $p_h\phi_aw_i$.  On a bulk element,
\eqref{eq:bulk-alpha-values} gives
$\boldsymbol\alpha=\alpha_K\boldsymbol1$, and hence
$D_i\boldsymbol\alpha=\alpha_KD_i\boldsymbol1=\boldsymbol0$ for both
coordinates.  Equation~\eqref{eq:geometric-source-strong-form} therefore
implies $\boldsymbol\ell_K(\bw)=\boldsymbol0$, which proves
\eqref{eq:bulk-source-zero} for every test function.
\end{proof}

The implementation uses the equivalent strong
form~\eqref{eq:geometric-source-strong-form}, evaluating the geometry
derivative only on interface elements and setting the bulk contributions to
zero.

With $\be_1$ and $\be_2$ denoting the Cartesian basis vectors, collect all
Euler source components in the $n_p\times4$ array
\begin{equation}
 \mathbf R_K^{\rm src}
 :=\left[\boldsymbol0,\boldsymbol\ell_K(\be_1),
          \boldsymbol\ell_K(\be_2),
          \boldsymbol\ell_K(\vs)\right].
 \label{eq:source-h}
\end{equation}

\minorheading{Rigid loading}
For a free single body in two dimensions, the discrete pressure force and
torque are evaluated with the same geometric functional as the fluid source.
In direct correspondence with the implementation, define its constant-mode
value by the strong-form quadrature
\begin{equation}
 \mathscr L_K(\bw;1)
 :=\sum_{q=1}^{n_q}\varpi_q p_q\,
 \bw(\bx_q)\cdot(\nabla_h\alpha)_q
 =\boldsymbol1_q^{\mathsf T}HP
 \left(\sum_{i=1}^2W_i(\bw)D_i\right)\boldsymbol\alpha,
 \label{eq:constant-mode-geometric-source}
\end{equation}
where $\boldsymbol1_q$ is the vector of ones on the volume quadrature grid.
This quantity is also exactly the zero-order moment of the assembled source.
Indeed, if $\boldsymbol1_p$ denotes the vector of ones in the nodal DG basis,
then $V\boldsymbol1_p=\boldsymbol1_q$, and
\begin{equation}
 \boldsymbol1_p^{\mathsf T}\boldsymbol\ell_K(\bw)
 =\mathscr L_K(\bw;1).
 \label{eq:constant-mode-source-compatibility}
\end{equation}
The discrete rigid load is therefore
\begin{equation}
 \bF_h=-\sum_{K\in\mathcal T_h}
   \bigl(\mathscr L_K(\be_1;1),\mathscr L_K(\be_2;1)\bigr)^\top,
 \qquad
 T_h=-\sum_{K\in\mathcal T_h}\mathscr L_K(\bw_\perp;1).
 \label{eq:force-h}
\end{equation}
Here $\be_3$ is the out-of-plane unit vector and
$\bw_\perp(\bx):=\be_3\times(\bx-\bX)$ is the rotational velocity field of
unit angular speed about the centre of mass $\bX$.  Equation~\eqref{eq:force-h}
is the elementwise discretization of the global diffuse loading in
\eqref{eq:force}.  Since $\mathscr L_K(\bw;1)=0$ algebraically on every
bulk element, the sum is restricted to $K\in\mathcal T_\Gamma$ in the
implementation.  This common definition gives the following discrete power
identity.

\begin{lemma}[Discrete fluid--rigid power duality]
\label{lem:power-duality}
For the free two-dimensional body,
\begin{equation}
 \sum_K\mathscr L_K(\vs;1)
 =-\bV\cdot\bF_h-\omega T_h .
 \label{eq:duality-h}
\end{equation}
\end{lemma}
\begin{proof}
Since $\vs=\bV+\omega\bw_\perp$, the result follows directly from the
linearity of~\eqref{eq:Gw} in $\bw$ and definition~\eqref{eq:force-h}.
\end{proof}

\subsubsection{Coupled semi-discrete system}

Combining~\eqref{eq:volume-residual-matrix}, \eqref{eq:face-residual-matrix}, and
\eqref{eq:source-h}, the spatial semi-discretization of the Euler equations
in the elementwise weak form~\eqref{eq:target-weak-form} is, for
$K\in\mathcal T_h$,
\begin{equation}
\boxed{
 \frac{\dd\mathbf W_K}{\dd t}
 =\mathbf R_K^{\rm vol}+\mathbf R_K^{\rm face}+\mathbf R_K^{\rm src},
 \qquad
 M_K\mathbf U_K=\mathbf W_K .
 }
\label{eq:scheme}
\end{equation}
For the unrestricted two-dimensional body with no external
loading, the coupled Newton--Euler equations are
\begin{equation}
 \dot\bX=\bV,\qquad m_b\dot\bV=\bF_h,\qquad
 \dot\theta=\omega,\qquad J_b\dot\omega=T_h .
 \label{eq:semi-discrete-rigid}
\end{equation}
Thus
\begin{equation}
 \by:=\bigl(\{\mathbf W_K\}_{K\in\mathcal T_h},\bz_b\bigr)
 \label{eq:coupled-unknown}
\end{equation}
is the unknown of one coupled semi-discrete ODE.  For the system
\eqref{eq:semi-discrete-rigid},
$\bz_b=(\bX,\theta,\bV,\omega)$.

\subsection{Time discretization}
\label{sec:time-discretization}

Let $\by$ be the coupled state defined in~\eqref{eq:coupled-unknown}, and
let $\mathcal L(\by)$ denote
\eqref{eq:scheme}--\eqref{eq:semi-discrete-rigid}.  We use the third-order
SSP Runge--Kutta method
\begin{equation}
\begin{aligned}
 \by^{(1)}&=\by^n+\Delta t\,\mathcal L(\by^n),\\
 \by^{(2)}&=\frac34\by^n+\frac14\left[
 \by^{(1)}+\Delta t\,\mathcal L(\by^{(1)})\right],\\
 \by^{n+1}&=\frac13\by^n+\frac23\left[
 \by^{(2)}+\Delta t\,\mathcal L(\by^{(2)})\right].
\end{aligned}
\label{eq:ssprk3}
\end{equation}
The analytic geometry and the weighted mass are evaluated from the rigid
state of the corresponding stage.  The post-processing operators introduced
next are applied to $\by^{(1)}$, $\by^{(2)}$, and $\by^{n+1}$, before any
subsequent residual evaluation.

% =====================================================================
\section{Post-processing operators}
\label{sec:postprocess}

High-order DG approximations may develop Gibbs-type oscillations near shocks
and other under-resolved discontinuities.  Such oscillations reduce accuracy
and may eventually drive the density or pressure outside the physically
admissible set.  We suppress them with an oscillation-eliminating (OE)
post-processing operator based on the OEDG framework
\cite{PengSunWu2025,YangFu2027}.  The OE step is followed by a Zhang--Shu
positivity-preserving limiter \cite{ZhangShu2010,ZhangShu2011}, which provides
an additional safeguard for the density and pressure.

The two post-processing operators act on the intrinsic Euler polynomial
$\bU_h$, since this is the physical fluid state in which oscillations and
admissibility are defined.  At the same time, the DG scheme advances the
$\alpha$-weighted moments~\eqref{eq:W}.  The standard OE and Zhang--Shu
operators must therefore be modified so that they change $\bU_h$ without
changing its zero-order $\alpha$-weighted moment.

\subsection{Oscillation-eliminating filter}
\label{sec:oe}

We first recall the classical OE operator of Peng, Sun, and
Wu~\cite{PengSunWu2025}, which is the starting point of the present
construction.  Let
$(v,w)_K=\int_K vw\,\dd\bx$, let $P_K^m$ denote the ordinary $L^2(K)$
projection onto $\mathbb Q_m(K)$, and set $P_K^{-1}=P_K^0$.  For any scalar
component $w_h$ of the DG state, the classical element-local OE equation is
\begin{equation}
 \left(\dfrac{\partial w_\sigma}{\partial\widehat t},v\right)_K
 +s\sum_{m=0}^N\delta_K^m(w_h)
   (w_\sigma-P_K^{m-1}w_\sigma,v)_K=0,
 \qquad
 w_\sigma(0)=w_h,
 \label{eq:oe-classical-ode}
\end{equation}
for every $v\in\mathbb Q_N(K)$.  Here $\widehat t$ is a
pseudo-time, $\delta_K^m\ge0$ is the damping strength at polynomial level
$m$, and $s>0$ is an optional global scale factor; the original OEDG operator
corresponds to $s=1$.  Since the strengths are frozen during the OE step,
\eqref{eq:oe-classical-ode} is linear and has the exact solution
\begin{equation}
 T_Kw_h=P_K^0w_h+
 \sum_{k=1}^N
 \exp\!\left[-s\Delta t\sum_{m=0}^k\delta_K^m(w_h)\right]
 (P_K^k-P_K^{k-1})w_h .
 \label{eq:oe-standard-map}
\end{equation}
Thus OE is an exact modal filter: the ordinary cell average $P_K^0w_h$ is
unchanged, whereas every higher polynomial shell is exponentially damped.

For completeness, we state the Cartesian derivative-jump strengths used in
this work.  For an interior face $f$, define
\begin{align}
 \mathcal J_{f,0}(w_h)
 &=|f|^{-1}\int_f |[\![w_h]\!]|\,\dd S, \nonumber\\
 \mathcal J_{f,m}(w_h)
 &=|f|^{-1}\int_f\left(
 |[\![\partial_x^m w_h]\!]|+|[\![\partial_y^m w_h]\!]|
 \right)\dd S,\qquad m\ge1 ,
 \label{eq:oe-jumps}
\end{align}
for a scalar polynomial $w_h$.  The face integrals are evaluated with the
shared GLL face rule selected in Section~\ref{sec:quadrature-rules}.  If
$D_w=\|w_h-\avg{w_h}_\Omega\|_{L^\infty(\Omega)}$, where
\begin{equation*}
 \avg{w_h}_\Omega:=\frac{1}{|\Omega|}\int_\Omega w_h\,\dd\bx,
\end{equation*}
the corresponding
scale-invariant face coefficient is
\begin{equation}
 \sigma_{K,m}^{(f)}(w_h)
 =\frac{(2m+1)h_K^m}{2(2N-1)m!}
  \frac{\mathcal J_{f,m}(w_h)}{D_w},
 \qquad
 \delta_K^m(w_h)=\frac{\beta_K}{h_K}
 \sum_{f\subset\partial K}\sigma_{K,m}^{(f)}(w_h),
 \label{eq:oe-scalar-strength}
\end{equation}
where
$h_K=\tfrac12\min\{\Delta x_K,\Delta y_K\}$ is the inradius of the Cartesian
element and $\beta_K$ is an estimate of the local maximum wave speed.  The
global normalization follows~\cite{PengSunWu2025}; the derivative-jump
constants and wave-speed scaling follow the scale- and evolution-invariant
OEDG construction~\cite{PengSunWu2025,YangFu2027}.

The classical map preserves the ordinary mean of $\bU_h$, whereas the
advanced zero-order moment on an interface element is
$\mathcal Q_K^{(M)}(\alpha\bU_h)$.  A related weighted conservative OE map was
introduced by~\citet{FuLiu2026} for a stationary metric weight.  Here the
weight is the moving analytic $\alpha$, and the inner product uses the
$(M+1)$-point rule defining the advanced moment.  Accordingly, use the
higher-order functional
$\mathcal Q_K^{(M)}$ defined in~\eqref{eq:element-quadrature-functional} and
define the weighted inner product and its nested orthogonal projections by
\begin{equation}
 (v,w)_{\alpha,K}:=\mathcal Q_K^{(M)}(\alpha vw),
 \qquad
 (P_{\alpha,K}^m v-v,z)_{\alpha,K}=0
 \quad\forall z\in\mathbb Q_m(K),
 \label{eq:oe-weighted-projection}
\end{equation}
with $P_{\alpha,K}^{-1}=P_{\alpha,K}^0$.  The resulting OE operator is the
pseudo-time problem
\begin{equation}
 \left(\dfrac{\partial\bU_\sigma}{\partial\widehat t},\bv\right)_{\alpha,K}
 +s\sum_{m=0}^N\delta_K^m
   (\bU_\sigma-P_{\alpha,K}^{m-1}\bU_\sigma,\bv)_{\alpha,K}=0,
 \qquad \bU_\sigma(0)=\bU_h .
 \label{eq:localized-oe}
\end{equation}
The geometry and the damping strengths are frozen for
$0\le\widehat t\le\Delta t$.  Weighted orthogonality again diagonalizes the
hierarchical polynomial shells, so~\eqref{eq:localized-oe} also has an exact
solution:
\begin{equation}
 \boxed{\;
 \bU_h^{\rm OE}
 =P_{\alpha,K}^0\bU_h+
 \sum_{k=1}^N
 \exp\!\left[-s\Delta t\sum_{m=0}^k\delta_K^m\right]
 (P_{\alpha,K}^k-P_{\alpha,K}^{k-1})\bU_h .\;}
 \label{eq:oe-weighted-map}
\end{equation}
On a Cartesian mesh, the preceding projection formula can be written
explicitly using orthogonal polynomials.  Let $P_i$ be the Legendre
polynomial of degree $i$ and set
\begin{equation*}
 \psi_i(\xi):=\sqrt{2i+1}\,P_i(\xi),
 \qquad
 \frac12\int_{-1}^{1}\psi_i\psi_j\,\dd\xi=\delta_{ij}.
\end{equation*}
Thus $\psi_0=1$.  Define
$\Psi_{ij}(\xi,\eta):=\psi_i(\xi)\psi_j(\eta)$ on the reference element
$\widehat K=[-1,1]^2$ introduced before
\eqref{eq:element-quadrature-functional}.  The two element classes are
treated separately.
\begin{itemize}[leftmargin=2.1em]
 \item
 \emph{Bulk elements.}

 Since $\alpha|_K=\alpha_K$ is constant, the $(M+1)$-point rule exactly
 evaluates products of degree-$N$ polynomials.  The Legendre modes are
 therefore orthogonal in $(\cdot,\cdot)_{\alpha,K}$,
 $P_{\alpha,K}^m=P_K^m$, and the filter is exactly the classical Cartesian
 OE filter.  If
 $\bU_h=\sum_{i,j=0}^N\widehat{\bU}_{K,ij}\Psi_{ij}$, then
 \begin{equation}
  \bU_h^{\rm OE}
  =\widehat{\bU}_{K,00}\Psi_{00}
  +\sum_{\substack{0\le i,j\le N\\ \max(i,j)\ge1}}
  \exp\!\left[-s\Delta t
       \sum_{m=0}^{\max(i,j)}\delta_K^m\right]
  \widehat{\bU}_{K,ij}\Psi_{ij}.
  \label{eq:oe-bulk-cartesian}
 \end{equation}
 No weighted Gram matrix or factorization is needed.  A transition bulk
 element uses the same filter; its higher-order shared-face rule enters only
 the jump indicator.

 \item
 \emph{Interface elements.}

 Here $\alpha$ is nonconstant, so the ordinary Legendre modes are not
 orthogonal in $(\cdot,\cdot)_{\alpha,K}$.  Order the $n_p$ modes, beginning
 with the constant mode $k=0$, by
 $\kappa_k=\max(i_k,j_k)$, and define
 \begin{equation}
  \mathsf V_{ak}:=\Psi_{i_k j_k}(\xi_a,\eta_a),
  \qquad
  \widehat{\mathbf U}_K:=\mathsf V^{-1}\mathbf U_K,
  \label{eq:oe-modal-transform}
 \end{equation}
 where $(\xi_a,\eta_a)$ is the $a$th solution node and $\mathbf U_K$ is
 defined in~\eqref{eq:element-coefficient-vectors}.  Using the dense
 weighted mass matrix $M_K$ already defined in
 \eqref{eq:analytic-stage-mass} and evaluated with
 $\mathcal Q_K^{(M)}$, form
 \begin{equation}
  G_K:=\mathsf V^\top M_K\mathsf V=L_KL_K^\top.
  \label{eq:oe-weighted-gram}
 \end{equation}
 Since $\alpha\ge\alpha_{\min}>0$, $G_K$ is symmetric positive definite.  Define
 \begin{equation}
  (\Lambda_K)_{kk}:=
  \begin{cases}
   1,&\kappa_k=0,\\[1mm]
   \displaystyle
   \exp\!\left[-s\Delta t
          \sum_{m=0}^{\kappa_k}\delta_K^m\right],
      &\kappa_k\ge1.
  \end{cases}
  \label{eq:oe-modal-damping-matrix}
 \end{equation}
 Then
 \begin{equation}
  \boxed{
  \widehat{\mathbf U}_K^{\rm OE}
  =L_K^{-\top}\Lambda_KL_K^\top\widehat{\mathbf U}_K,
  \qquad
  \mathbf U_K^{\rm OE}=\mathsf V\widehat{\mathbf U}_K^{\rm OE}.}
  \label{eq:oe-weighted-map-cartesian}
 \end{equation}
 Thus the damping acts on $L_K^\top\widehat{\mathbf U}_K$, rather than
 directly on the ordinary Legendre coefficients.  The ordering by
 $\kappa_k$ and the lower-triangular structure of $L_K$ preserve the
 nested spaces $\mathbb Q_0(K)\subset\cdots\subset\mathbb Q_N(K)$, making
 \eqref{eq:oe-weighted-map-cartesian} algebraically equivalent to
 \eqref{eq:oe-weighted-map}.  Indeed, the columns of
 $\mathsf V L_K^{-\top}$ are orthonormal in $(\cdot,\cdot)_{\alpha,K}$;
 because $L_K^{-\top}$ is upper triangular under the $\kappa_k$ ordering,
 its first $\dim\mathbb Q_m(K)$ columns span $\mathbb Q_m(K)$.  Moreover, if
 $\be_0$ selects the constant
 mode, then
 \begin{equation}
  \mathcal Q_K^{(M)}(\alpha\bU_h)
  =\be_0^\top G_K\widehat{\mathbf U}_K
  =(L_K)_{00}\be_0^\top L_K^\top\widehat{\mathbf U}_K.
  \label{eq:oe-interface-moment-factor}
 \end{equation}
 Because $(\Lambda_K)_{00}=1$, the weighted zero-order moment is unchanged,
 although the ordinary unweighted mean may change.  The matrices
 $\mathsf V$ and $\mathsf V^{-1}$ are precomputed; on each selected
 interface element, one factorization of $G_K$ is reused for all conservative
 components.
\end{itemize}
Taking $\bv$ constant in~\eqref{eq:localized-oe} gives
\begin{equation}
 \mathcal Q_K^{(M)}(\alpha\bU_h^{\rm OE})
 =\mathcal Q_K^{(M)}(\alpha\bU_h),
 \label{eq:oe-weighted-conservation}
\end{equation}
which is precisely the zero-order invariant required by the advanced
variable~\eqref{eq:W}.

The damping strengths are computed from the intrinsic polynomial $\bU_h$,
never from $\alpha\bU_h$, so that the prescribed geometry is not interpreted
as a fluid jump.  The reported calculations use a geometry-free global
normalization.  Let $\mathcal X_h$ be the union of the native DG solution
nodes of all elements and define the physical-volume mean
\begin{equation}
 \langle q_h\rangle_{\Omega,h}
 :=\frac{1}{|\Omega|}\sum_{K\in\mathcal T_h}|K|\,\overline q_K,
 \qquad
 \overline q_K:=\frac{1}{|K|}\int_Kq_h\,\dd\bx .
 \label{eq:oe-discrete-global-mean}
\end{equation}
For the density, grouped momentum, and total energy, respectively, set
\begin{align}
 D_\rho&:=\max_{\bx\in\mathcal X_h}
   |\rho_h(\bx)-\langle\rho_h\rangle_{\Omega,h}|,
 &S_\rho&:=\max_{\bx\in\mathcal X_h}|\rho_h(\bx)|,\nonumber\\
 D_{\bmm}&:=\max_{\bx\in\mathcal X_h}
   \|\bmm_h(\bx)-\langle\bmm_h\rangle_{\Omega,h}\|_2,
 &S_{\bmm}&:=\max_{\bx\in\mathcal X_h}\|\bmm_h(\bx)\|_2,\nonumber\\
 D_{\mathcal E}&:=\max_{\bx\in\mathcal X_h}
   |\mathcal E_h(\bx)-\langle\mathcal E_h\rangle_{\Omega,h}|,
 &S_{\mathcal E}&:=\max_{\bx\in\mathcal X_h}|\mathcal E_h(\bx)|.
 \label{eq:oe-global-normalizations}
\end{align}
To avoid amplifying roundoff when a component is constant, introduce the
guarded quotient
\begin{equation}
 \mathscr R(J;D,S):=
 \begin{cases}
  J/D,&D>\tau_{\rm OE}\max\{1,S\},\\
  0,&D\le\tau_{\rm OE}\max\{1,S\},
 \end{cases}
 \qquad \tau_{\rm OE}=10^{-13}.
 \label{eq:oe-guarded-normalization}
\end{equation}
Thus an exactly constant or roundoff-level component contributes no damping;
no division by a vanishing denominator is performed.  For the grouped
momentum, $\mathcal J_{f,m}(\bmm_h)$ is obtained from
\eqref{eq:oe-jumps} by replacing the scalar absolute value with the Euclidean
norm of the momentum jump.  The damping coefficient used by all conservative
components is
\begin{equation}
 \begin{aligned}
 \sigma_{K,m}^{(f)}
 &=\frac{(2m+1)h_K^m}{2(2N-1)m!}
 \max\Bigl\{
  \mathscr R(\mathcal J_{f,m}(\rho_h);D_\rho,S_\rho),
  \mathscr R(\mathcal J_{f,m}(\bmm_h);D_{\bmm},S_{\bmm}),\\[-1mm]
 &\hspace{52mm}
  \mathscr R(\mathcal J_{f,m}(\mathcal E_h);D_{\mathcal E},S_{\mathcal E})
 \Bigr\},\\
 \delta_K^m
 &=\frac{\beta_K}{h_K}
 \sum_{\substack{f\subset\partial K\\ f\ \text{interior}}}
 \sigma_{K,m}^{(f)}.
 \end{aligned}
 \label{eq:oe-conservative-strength}
\end{equation}
where $\beta_K=\|\overline{\bu}_K\|+\overline a_K$, and
$\overline{\bu}_K$ and $\overline a_K$ are the velocity and sound speed
computed from the element-average conservative state.  Only interior faces
enter~\eqref{eq:oe-conservative-strength}; physical-boundary faces are
excluded as in~\cite{YangFu2027}.

\begin{remark}[Grouped momentum damping]
\label{rem:oe-grouped-momentum}
Unlike the standard componentwise OEDG operator, we treat momentum as one
vector and use the single guarded quantity
$\mathscr R(\mathcal J_{f,m}(\bmm_h);D_{\bmm},S_{\bmm})$ in
\eqref{eq:oe-conservative-strength}.  This prevents a roundoff-level jump in
a nearly constant momentum component from producing false damping, while
giving one rotation-covariant damping factor for the momentum vector.
\end{remark}

\begin{remark}[Damping and selection controls]
Following~\cite{YangFu2027}, the scalar $s>0$ controls the overall damping
strength, while the inexpensive zero-order indicator
\[
 \mathcal I_K^{\rm OE}=\sum_{f\subset\partial K}\sigma_{K,0}^{(f)}
\]
selects the elements on which the full OE operator is applied: an element is
filtered when $\mathcal I_K^{\rm OE}>C$, where $C\ge0$ is the selection threshold.
Thus $C=0$ recovers the global OE operator.  No upper bound is imposed on
$s$; its value is reported with each shock problem.  These two controls
change the strength and support of the filter, but not the weighted
invariant~\eqref{eq:oe-weighted-conservation}.
\end{remark}

\subsection{Positivity preservation and the Zhang--Shu limiter}
\label{sec:positivity}

High-order DG approximations may produce negative density or pressure in
regions where these quantities are already small, and the OE filter alone
does not guarantee admissibility.  We therefore follow the source-aware
positivity strategy for Euler balance laws
\cite{ZhangShu2011,WuXing2021,LiuGuoJiangZhang2025}: a Forward--Euler update
first preserves an admissible $\alpha$-weighted cell average under a suitable
CFL condition, after which the Zhang--Shu limiter
\cite{ZhangShu2010,ZhangShu2011} enforces nodal admissibility.  Unlike the
classical limiter, the present operator acts on $\bU_h$ while preserving the
zero-order weighted moment $\mathcal Q_K^{(M)}(\alpha\bU_h)$.

For an ideal gas let
\[
 \mathcal G=\{\bU=(\rho,\bmm,\mathcal E)^\top:
 \rho>0,\ \mathscr I(\bU):=\mathcal E-|\bmm|^2/(2\rho)>0\}.
\]
Here $\mathscr I(\bU)=\rho e$ is the internal-energy density.  The admissible
set $\mathcal G$ is a convex, positively homogeneous cone.  Define the
zero-order weighted moment and its associated intrinsic average by
\begin{equation}
 \bZ_K:=\mathcal Q_K^{(M)}(\alpha\bU_h),
 \qquad
 \overline{\bU}_{\alpha,K}
 :=\frac{\bZ_K}{\mathcal Q_K^{(M)}(\alpha)},
 \qquad \mathcal Q_K^{(M)}(\alpha)>0.
 \label{eq:pp-weighted-average}
\end{equation}
On a bulk element, $\alpha=\alpha_K$ is constant and $\bU_h$ has degree
$N$, so both GLL rules integrate the zero-order moment exactly:
\begin{equation}
 \mathcal Q_K^{(M)}(\alpha_K\bU_h)
 =\mathcal Q_K^{(N)}(\alpha_K\bU_h).
 \label{eq:bulk-zero-moment-equivalence}
\end{equation}
Consequently, the standard native-grid convex decomposition remains valid in
the bulk.  On an interface element, the higher-order rule
$\mathcal Q_K^{(M)}$ is used consistently in both the advanced moment and
the residual decomposition.

For a face $f$, let
\begin{equation}
 \bR_{K,f}^{\rm face}:=-\sum_{r=1}^{n_f}
 \widehat\varpi_{f,r}\widehat\alpha_{f,r}
 \Feul^*(\bU^-_{f,r},\bU^+_{f,r};\bn_{K,f})
 \label{eq:pp-face-residual}
\end{equation}
be its contribution to the zero-order residual.  In a face-adapted positive
GLL decomposition of $\bZ_K$, denote by $\mu_{K,f,r}>0$ the coefficient of
the interior trace state $\bU^-_{f,r}$.  With $\lambda_{f,r}$ denoting the LF
speed in~\eqref{eq:lf}, define
\begin{equation}
 \tau_{K,f}:=\min_r
 \frac{\mu_{K,f,r}}
      {\widehat\varpi_{f,r}\widehat\alpha_{f,r}\lambda_{f,r}} .
 \label{eq:tauf}
\end{equation}
For bulk and transition elements, $\mu_{K,f,r}$ contains the endpoint weight
of the $(N+1)$-point normal rule; only an interface element uses the
$(M+1)$-point normal rule.  The tangential rule is the shared face rule in
\eqref{eq:pp-face-residual}.

The zero-order geometric source is
\[
 \bg_K:=\bigl(\mathscr L_K(\be_1;1),
 \mathscr L_K(\be_2;1)\bigr)^\top,
 \qquad q_K:=\mathscr L_K(\vs;1),
 \qquad \bS_K:=(0,\bg_K,q_K)^\top .
\]
Writing
$\bZ_K=(Z_{K,\rho},\bZ_{K,\bmm},Z_{K,\mathcal E})^\top$, set
\[
 \mathscr I_K:=\mathscr I(\bZ_K)
 =Z_{K,\mathcal E}
 -\frac{|\bZ_{K,\bmm}|^2}{2Z_{K,\rho}},\qquad
 \eta_K^{\rm src}:=q_K
 -\frac{\bZ_{K,\bmm}}{Z_{K,\rho}}\cdot\bg_K,\qquad
 \zeta_K^{\rm src}:=\frac{|\bg_K|^2}{2Z_{K,\rho}},
\]
and
\begin{equation}
 \tau_{K,{\rm src}}:=
 \begin{cases}
 \dfrac{\eta_K^{\rm src}
 +\sqrt{(\eta_K^{\rm src})^2+4\zeta_K^{\rm src}\mathscr I_K}}
 {2\zeta_K^{\rm src}},&\zeta_K^{\rm src}>0,\\
 +\infty,&\zeta_K^{\rm src}=0,\ \eta_K^{\rm src}\ge0,\\
 \mathscr I_K/(-\eta_K^{\rm src}),
 &\zeta_K^{\rm src}=0,\ \eta_K^{\rm src}<0,
 \end{cases}
 \qquad
 \tau_K^{\rm PP}=
 \left(\sum_{f\subset\partial K}\tau_{K,f}^{-1}
             +\tau_{K,{\rm src}}^{-1}\right)^{-1}.
 \label{eq:tauS}
\end{equation}
Here $\tau_{K,{\rm src}}$ is the largest time for which the isolated source update
$\bZ_K+\tau\bS_K$ remains in $\mathcal G$, and $1/(+\infty)$ is understood
as zero in~\eqref{eq:tauS}.

Let $\mathcal X_K^{\rm PP}$ denote the elementwise checking set defined in
Appendix~\ref{app:theta-selection}: it contains the native solution grid and
every additional tensor grid required to express $\bZ_K$ with positive
weights at the shared face nodes.

\begin{theorem}[Positivity of the weighted cell average]
\label{thm:pp}
Assume that
$\bU_h|_K(\bx)\in\mathcal G$ for every
$\bx\in\mathcal X_K^{\rm PP}$ and every element $K$, that every exterior
state supplied by a physical-boundary treatment belongs to $\mathcal G$, and
that $\alpha\ge\alpha_{\min}>0$.  If a Forward--Euler step satisfies
$0<\Delta t<\tau_K^{\rm PP}$ for every element, then
\[
 \bZ_K^{\rm FE}
 :=\bZ_K+\Delta t
 \left(\sum_{f\subset\partial K}\bR_{K,f}^{\rm face}+\bS_K\right)
 \in\mathcal G,
 \qquad
 \overline{\bU}_{\alpha,K}^{\rm FE}
 :=\frac{\bZ_K^{\rm FE}}
 {\mathcal Q_K^{(M)}(\alpha^{\rm FE})}\in\mathcal G ,
\]
where $\alpha^{\rm FE}$ is reconstructed from the updated rigid state.
\end{theorem}

Standard periodic, reflective, outflow, and admissible inflow boundary
treatments satisfy the boundary assumption and do not change the proof.

Since SSPRK3 is a convex combination of Forward--Euler steps and both
post-processing operators preserve $\bZ_K$, the conclusion extends stage by
stage when the same restriction is satisfied at every stage.

The proof follows the standard LF convex-decomposition argument, with one
admissible time assigned to each face and one to the geometric source.  Their
harmonic combination in~\eqref{eq:tauS} is a sufficient, generally
conservative CFL bound.  Details are given in
\ref{app:pp-proof}.

After the average is admissible, define
\begin{equation}
 \boxed{\;
 \bU_h^{\rm PP}
 =\overline{\bU}_{\alpha,K}
 +\theta_K(\bU_h-\overline{\bU}_{\alpha,K}),
 \qquad 0\le\theta_K\le1 \;}.
 \label{eq:zs-weighted}
\end{equation}
The element-dependent checking sets and the implemented construction of
$\theta_K$ are given in~\ref{app:theta-selection}.

% =====================================================================
\section{Important properties}
\label{sec:properties}

We consider three properties: conservation of the coupled fluid--rigid-body
system, well-balancedness, and free-stream preservation.  Conservation and
well-balancedness hold as exact algebraic properties of the semi-discrete
scheme.  Free-stream preservation is not algebraically exact at finite
interface resolution: an error arises in the diffuse-interface elements, but
it can be estimated and controlled.

Throughout this section, the domain is periodic in both coordinate
directions.  The analytic rigid geometry and all associated fields are
constructed consistently from the same local periodic image, and each
element intersects at most one periodic copy of the active diffuse layer.
In particular, $\alpha$ has matching traces on paired boundaries.  Analogous
statements can also hold under suitable non-periodic boundary treatments,
which are not considered here.

\begin{theorem}[Conservation of the coupled fluid--rigid-body system]
\label{thm:conservation}
Consider the two-dimensional formulation under the periodic setting stated
above, and assume that
$\bF_{\rm ext}=\mathbf0$ and $T_{\rm ext}=0$.  With a single-valued face
flux and the same geometric functional in the fluid source and rigid load,
the unlimited semi-discrete method satisfies
\begin{align}
 \frac{\dd}{\dd t}\sum_K Z_{K,\rho}&=0,\label{eq:cons-mass}\\
 \frac{\dd}{\dd t}\left[
 \sum_K \bZ_{K,\bmm}+m_b\bV\right]&=\mathbf0,
 \label{eq:cons-momentum}\\
 \frac{\dd}{\dd t}\left[
 \sum_K Z_{K,\mathcal E}+K_{\rm rb}\right]&=0,
 \label{eq:cons-energy}
\end{align}
where $\bZ_K$ is the weighted moment defined in
\eqref{eq:pp-weighted-average}, the subscripts select its density, momentum,
and energy entries, and
$K_{\rm rb}=\tfrac12m_b|\bV|^2+\tfrac12J_b\omega^2$ is the
rigid-body kinetic energy.  Hence the fluid weighted mass, the coupled total
linear momentum, and the coupled total energy are conserved by the spatially
discrete fluid--rigid-body system.
\end{theorem}
\begin{proof}
Choose $\phi=1$ in~\eqref{eq:scheme}.  Its volume term vanishes.  Every
interior face uses one quadrature rule and one numerical flux, but the two
neighbouring elements use opposite normals; hence its two contributions
cancel pointwise.  Periodically paired faces cancel by the same argument.
The mass source is zero, which proves~\eqref{eq:cons-mass}.

Let
\[
 \bG_h:=\sum_K\bigl(\mathscr L_K(\be_1;1),
 \mathscr L_K(\be_2;1)\bigr)^\top .
\]
The summed fluid momentum equation and Newton's equation are, respectively,
\[
 \frac{\dd}{\dd t}\sum_K\bZ_{K,\bmm}
 =\bG_h,
 \qquad
 m_b\dot{\bV}=\bF_h=-\bG_h,
\]
where the second identity follows from~\eqref{eq:force-h}.
Adding the two identities proves~\eqref{eq:cons-momentum}.
Likewise the fluid energy source is
$\sum_K\mathscr L_K(\vs;1)$.  Rigid-body mechanics and
\eqref{eq:duality-h} give
\[
 \frac{\dd K_{\rm rb}}{\dd t}
 =\bV\cdot\bF_h+\omega T_h
 =-\sum_K\mathscr L_K(\vs;1),
\]
which proves~\eqref{eq:cons-energy}.
\end{proof}

Because~\eqref{eq:cons-mass} and~\eqref{eq:cons-momentum} are linear
invariants, SSPRK3 preserves them at every stage.  The weighted-moment
preservation of the OE and Zhang--Shu operators therefore extends these two
conservation identities to the fully discrete method.

\begin{theorem}[Uniform-state well-balancedness]
\label{thm:wb}
Under the periodic setting stated above, let $N\ge1$ and consider
$\rho_h=\rho_0>0$, $\bu_h=\mathbf0$, $p_h=p_0>0$, and
$\bV=\mathbf0$, $\omega=0$.  Let $\by_\star$ denote the coupled state
consisting of this uniform intrinsic state and the stationary rigid
configuration.  Assume that
$\bF_{\rm ext}=\mathbf0$ and $T_{\rm ext}=0$.  The semi-discrete
scheme~\eqref{eq:scheme}, with
the volume, face, and geometric-source operators
\eqref{eq:volume-residual-matrix}, \eqref{eq:face-residual-matrix}, and
\eqref{eq:Gw}, preserves this state exactly for every admissible geometry
quadrature.  The computed rigid force and torque are zero.  If $\rho_0$ and
$p_0$ exceed the prescribed
positivity floors, SSPRK3 with the OE and Zhang--Shu operators preserves the
same state fully discretely.
\end{theorem}
\begin{proof}
At the stated state, $\vs=\mathbf0$.  The two traces on every interior face
coincide, so consistency of~\eqref{eq:lf} removes the LF dissipation.  The
mass and energy residuals vanish because $\bu_h=\vs=\mathbf0$.

Consider momentum component $i$.  On an ordinary bulk or interface element,
equations~\eqref{eq:volume-residual-matrix},
\eqref{eq:face-residual-matrix}, and~\eqref{eq:Gw} give
\begin{align}
 \mathbf R_{K,m_i}^{\rm vol}
 &=p_0V^{\mathsf T}D_i^{\mathsf T}H\boldsymbol\alpha,\nonumber\\
 \mathbf R_{K,m_i}^{\rm face}
 &=-p_0V^{\mathsf T}B_i\boldsymbol\alpha,\nonumber\\
 \boldsymbol\ell_K(\be_i)
 &=p_0V^{\mathsf T}
   \left(B_i-D_i^{\mathsf T}H\right)\boldsymbol\alpha.
 \label{eq:well-balanced-matrix-cancellation}
\end{align}
Hence these three terms cancel exactly.  On a transition bulk element, the
Euler flux on a high face uses the shared $(M+1)$-point rule whereas $B_i$
uses the native $(N+1)$-point rule, so the two face operators are not
identical.  At the stated state, however, $\alpha$ and $p_h$ are constant on
that face and the remaining integrand is the trace of a degree-$N$ test
function.  The shared rule is therefore only an over-integration of the same
face integral, and the cancellation in
\eqref{eq:well-balanced-matrix-cancellation} remains exact.  Recalling the
source residual $\mathbf R_K^{\rm src}$ from~\eqref{eq:source-h}, the complete
right-hand side of the fluid scheme~\eqref{eq:scheme} therefore satisfies
\begin{equation}
 \mathbf R_K^{\rm vol}+\mathbf R_K^{\rm face}
 +\mathbf R_K^{\rm src}=\mathbf0,
 \qquad K\in\mathcal T_h .
 \label{eq:well-balanced-fluid-rhs}
\end{equation}

To evaluate the rigid load, let
$\bw\in\{\be_1,\be_2,\bw_\perp\}$.  Each component of these fields is affine
on every element under the periodic construction above and hence, for
$N\ge1$, is reproduced exactly by the nodal basis:
\begin{equation}
 w_i=\sum_a w_i(\bx_a)\phi_a,\qquad
 \sum_{i,a}w_i(\bx_a)\mathscr L_K(\be_i;\phi_a)
 =\mathscr L_K(\bw;1).
 \label{eq:well-balanced-rigid-test-combination}
\end{equation}
Define the nodal discrete divergence by
$(\nabla_h\cdot\bw)_q:=\sum_{i=1}^2(D_i\boldsymbol w_i)_q$.
The selected SBP differentiation matrices differentiate the translational
and rotational fields exactly, so $\nabla_h\cdot\bw=0$ at every node.
Multiplying the component-$i$ momentum equation tested by $\phi_a$ by
$w_i(\bx_a)$ and summing over $i$, $a$, and the mesh gives a pressure volume
contribution
$p_0\sum_K\mathcal Q_K^{(\nu_K)}(\alpha\nabla_h\cdot\bw)=0$.
The same periodic construction makes $\alpha$ and the normal trace of $\bw$
single-valued on every interior or periodically paired face.  Since the two
outward normals are opposite, all face contributions cancel pointwise.
Consequently,
\begin{equation}
 \sum_K\mathscr L_K(\bw;1)=0,
 \qquad \bw\in\{\be_1,\be_2,\bw_\perp\}.
 \label{eq:well-balanced-zero-generalized-load}
\end{equation}
Equations~\eqref{eq:force-h} and~\eqref{eq:semi-discrete-rigid} then give
\begin{equation}
 \bF_h=\mathbf0,\qquad T_h=0,\qquad
 \dot\bX=\dot\bV=\mathbf0,\qquad
 \dot\theta=\dot\omega=0.
 \label{eq:well-balanced-rigid-rhs}
\end{equation}
Combining~\eqref{eq:well-balanced-fluid-rhs} and
\eqref{eq:well-balanced-rigid-rhs} in the coupled ODE
\eqref{eq:scheme}--\eqref{eq:semi-discrete-rigid} yields
\begin{equation}
 \mathcal L(\by_\star)=\mathbf0.
 \label{eq:well-balanced-coupled-rhs}
\end{equation}

Every Forward--Euler constituent of~\eqref{eq:ssprk3} therefore leaves the
complete coupled state $\by_\star$ unchanged, so the rigid geometry, $M_K$,
and $\mathbf U_K$ remain unchanged at every stage.  Moreover, all intrinsic jumps
used by OE vanish, so its damping coefficients are zero, while every
positivity checking point equals the admissible constant state, giving
$\theta_{\rho,K}=\theta_{p,K}=\theta_K=1$.  Both post-processing operators
are therefore inactive, and the fully discrete state remains $\by_\star$,
up to floating-point errors.
\end{proof}

This result concerns a spatially uniform state and does not extend to a
stationary density contact, which is generally diffused by the LF flux.

We next study free-stream preservation for a translating rigid body, namely
preservation of a spatially uniform state under moving geometry, a standard
requirement for ALE and other moving-domain methods
\citep{Guillard2000,Farhat2001,MinoliKopriva2011}.  At finite
geometry-quadrature order, the present method does not preserve the
translating free stream as an exact algebraic identity, but the resulting
error can be estimated and controlled.  In ALE methods, the \emph{discrete
geometric conservation law} (DGCL) is central to free-stream preservation: it
requires the discrete change of the geometric measure to balance the
transport induced by the geometry motion
\citep{Guillard2000,Farhat2001}.  We introduce below the analogous
diffuse-interface DGCL and show that its residual directly determines the
free-stream error.  For each element and test function, define this residual
by
\begin{equation}
\begin{aligned}
 r_{K,a}:={}&\mathcal Q_K^{(M)}\!\left(
   \partial_t\alpha\phi_a\right)
 -\mathcal Q_K^{(\nu_K)}\!\left(
   \alpha\bV\cdot\nabla\phi_a\right)\\
 &+\sum_{f\subset\partial K}\sum_{r=1}^{n_f}
   \widehat\varpi_{f,r}\widehat\alpha_{f,r}
   \bV\cdot\bn_{K,f}\,\phi_a(\widehat\bx_{f,r}),
 \qquad a=1,\ldots,n_p.
\end{aligned}
 \label{eq:dgcl}
\end{equation}
Let $\br_K:=(r_{K,1},\ldots,r_{K,n_p})^\top$.  This residual measures the
failure of the discrete rate of change of an $\alpha$-weighted basis moment
to equal its transport by the moving rigid geometry.  On an interface
element, $\nu_K=M$, and the SBP identity
together with~\eqref{eq:alpha-transport} gives
$r_{K,a}=\mathcal Q_K^{(M)}\!\left(\phi_a\bV\cdot
(D_h\alpha-\nabla\alpha)\right)$, where $D_h\alpha$ is the gradient obtained
with the selected nodal SBP differentiation matrices; more precisely,
$(D_h\alpha)_i:=D_i\boldsymbol\alpha$, $i=1,2$, with
$\boldsymbol\alpha$ the nodal profile vector.  Thus the residual measures the
mismatch between the discrete and analytic profile gradients in the diffuse
layer.  At the continuous
level, integration by parts and the rigid transport identity
\eqref{eq:alpha-transport} give
\begin{equation}
 \int_K \partial_t\alpha\,\phi_a\,\dd\bx
 -\int_K\alpha\bV\cdot\nabla\phi_a\,\dd\bx
 +\int_{\partial K}\alpha\bV\cdot\bn_K\,\phi_a\,\dd s
 =\int_K\bigl(\partial_t\alpha+\nabla\cdot(\alpha\bV)\bigr)
   \phi_a\,\dd\bx=0,
 \label{eq:continuous-gcl-moment}
\end{equation}
where $\nabla\cdot\bV=0$ for a rigid translation.  Thus $\br_K$ is purely a
discrete geometry-quadrature defect.  With this definition, we establish the
following result.

\begin{theorem}[DGCL identity for a translating free stream]
\label{thm:freestream}
Let the body translate with constant velocity $\bV$ and without rotation,
assume $\bF_{\rm ext}=\mathbf0$ and $T_{\rm ext}=0$, and consider the uniform
intrinsic state under the periodic setting stated above:
\begin{equation}
 \bU_h\equiv\bU_0
 :=\left(\rho_0,\rho_0\bV,
 \frac{p_0}{\gamma-1}+\frac12\rho_0|\bV|^2\right)^\top,
 \qquad \rho_0>0,\quad p_0>0.
 \label{eq:free-stream-state}
\end{equation}
Then the DGCL residual~\eqref{eq:dgcl} determines the value of the
semi-discrete intrinsic-state vector field at the free-stream state through
\begin{equation}
 \left.M_K\frac{\dd\mathbf U_K}{\dd t}
 \right|_{\mathbf U_K=\boldsymbol1\bU_0^\top}
 =-\br_K\bU_0^\top .
 \label{eq:analytic-fsp-defect}
\end{equation}
\end{theorem}
\begin{proof}
Suppose first that, at the current time, the intrinsic coefficients satisfy
$\mathbf U_K=\boldsymbol1\bU_0^\top$ on every element.  The two intrinsic
traces at every interior or periodically paired face then coincide, so the
dissipative part of the numerical flux~\eqref{eq:lf} vanishes.  Because the fluid velocity in
\eqref{eq:free-stream-state} equals the rigid translational velocity $\bV$,
the Euler flux is the sum of the advective contribution
$\bU_0\otimes\bV$ and the constant-pressure contribution.  The latter
cancels the geometric source by the same pressure--source cancellation used
in Theorem~\ref{thm:wb}.  Therefore row $a$ of the weighted-moment equation
\eqref{eq:scheme} reduces to
\begin{equation}
 \left(\frac{\dd\mathbf W_K}{\dd t}\right)_{a,:}
 =\left[
 \mathcal Q_K^{(\nu_K)}(\alpha\bV\cdot\nabla\phi_a)
 -\sum_{f\subset\partial K}\sum_{r=1}^{n_f}
  \widehat\varpi_{f,r}\widehat\alpha_{f,r}
  \bV\cdot\bn_{K,f}\,\phi_a(\widehat\bx_{f,r})
 \right]\bU_0^\top .
 \label{eq:free-stream-weighted-moment-rhs}
\end{equation}

The advanced variable is $\mathbf W_K=M_K\mathbf U_K$, not
$\mathbf U_K$.  Its time derivative must therefore be expanded as
\begin{equation}
 \frac{\dd\mathbf W_K}{\dd t}
 =M_K\frac{\dd\mathbf U_K}{\dd t}
  +\dot M_K\mathbf U_K.
 \label{eq:free-stream-mass-product-rule}
\end{equation}
At the uniform state, the partition of unity
$\sum_{b=1}^{n_p}\phi_b=1$ and the definition~\eqref{eq:analytic-stage-mass}
give, row by row,
\begin{equation}
 (\dot M_K\mathbf U_K)_{a,:}
 =\sum_{b=1}^{n_p}
   \mathcal Q_K^{(M)}(\partial_t\alpha\,\phi_a\phi_b)\bU_0^\top
 =\mathcal Q_K^{(M)}(\partial_t\alpha\,\phi_a)\bU_0^\top.
 \label{eq:free-stream-mass-derivative}
\end{equation}
Substituting~\eqref{eq:free-stream-mass-product-rule} and
\eqref{eq:free-stream-mass-derivative} into
\eqref{eq:free-stream-weighted-moment-rhs}, and moving the mass-derivative
term to the right-hand side, gives, by~\eqref{eq:dgcl},
\begin{equation}
 \left(M_K\frac{\dd\mathbf U_K}{\dd t}\right)_{a,:}
 =-r_{K,a}\bU_0^\top.
 \label{eq:free-stream-row-defect}
\end{equation}
Collecting all rows proves~\eqref{eq:analytic-fsp-defect}.  This calculation
also identifies the precise cancellation: the discrete transport of the
uniform state cancels $\dot M_K\boldsymbol1$ if and only if the DGCL residual
vanishes.  Equation~\eqref{eq:well-balanced-zero-generalized-load}, whose
derivation requires only constant pressure, gives zero resultant rigid force
and torque.  Hence the assumed constant translation is compatible with the
coupled rigid-body equation.
\end{proof}

On a bulk element, constant $\alpha$ and the discrete divergence theorem give
$\br_K=\mathbf0$ algebraically, including for overintegrated transition
faces.  The semi-discrete free-stream error therefore originates in the
diffuse-interface elements and is controlled by their DGCL residual.

\begin{remark}[Fully discrete free-stream error]
The semi-discrete identity in Theorem~\ref{thm:freestream} motivates the
following empirical, rather than rigorous, fully discrete estimate.  Define
the all-domain error
\begin{equation}
 E_{\infty,\Omega}(t)
 :=\max_K\max_{1\le a\le n_p}\max_{1\le c\le4}
 |U_{K,a,c}(t)-U_{0,c}|.
 \label{eq:fsp-linf-global}
\end{equation}
Here $K$ ranges over all elements, $a$ denotes a native DG node, and $c$
indexes the four conservative components
$\{\rho,m_1,m_2,\mathcal E\}$.  For a resolved diffuse interface, the
observed SSPRK3 error is described by
\begin{equation}
 E_{\infty,\Omega}(T)\lesssim C_t(T)\Delta t^3+
 C_g(T)\max_{\substack{n,s,K\\t_{n,s}\le T}}
 \left\|M_K(t_{n,s})^{-1}\br_K(t_{n,s})\right\| .
 \label{eq:fully-discrete-fsp-bound}
\end{equation}
Section~\ref{sec:free-stream-numerical-test} examines its
temporal--geometric structure using both the all-domain and exterior-fluid
errors.
\end{remark}

\section{Numerical examples}
\label{sec:examples}

The numerical examples assess spatial and modelling convergence,
well-balancedness and free-stream preservation through
smooth verification problems.  Quantitative shock benchmarks and more
complex qualitative examples then test the method in strongly nonlinear
fluid--rigid-body interactions.

All computations use SSPRK3~\eqref{eq:ssprk3}.  The sufficient positivity
restriction in Theorem~\ref{thm:pp} is an existence result and is generally
too conservative to select production time steps.  Every time step therefore
starts from the standard Euler CFL estimate
\eqref{eq:production-fluid-cfl}.  After each Runge--Kutta stage, we follow the
restart strategy of~\citet{YangFu2027}: the positivity of the
$\alpha$-weighted cell average is checked in every element.  If this condition
fails in any element, the complete Runge--Kutta step is rejected,
$\Delta t\leftarrow\Delta t/2$, and restarted.  The procedure is repeated
until the step is accepted or a prescribed minimum time step is reached; the
examples below use $\Delta t_{\min}=10^{-9}$ unless stated otherwise.

The fluid estimate is the standard explicit Euler CFL condition
\citep{YangFu2027},
\begin{equation}
 \Delta t_{\rm fluid}
 =\frac{{\rm CFL}}{2N+1}
 \min_K\frac{r_{K,\rm in}}
 {\displaystyle\max_{\bx\in\mathcal X_K^{\rm CFL}}
  (|\bu(\bx)|+a(\bx))} .
 \label{eq:production-fluid-cfl}
\end{equation}
Here $r_{K,\rm in}$ is the element inradius, and
$\mathcal X_K^{\rm CFL}$ contains the relevant volume and face quadrature
points.  Unless stated otherwise, ${\rm CFL}=0.50$.

The rigid-interface sweep is limited using
\[
 V_\Gamma=\|\bV\|+|\omega|R_{\max},\qquad
 A_\Gamma=\|\dot{\bV}\|
 +|\dot\omega|R_{\max}+|\omega|^2R_{\max},
 \qquad L_\Gamma=\nu_{\rm rb}h_\Gamma .
\]
The corresponding estimate is
\begin{equation}
 \Delta t_{\rm rb}=
 \frac{2L_\Gamma}
 {\sqrt{V_\Gamma^2+2A_\Gamma L_\Gamma}+V_\Gamma},
 \label{eq:rigid-sweep-bound}
\end{equation}
where $R_{\max}$ is the maximum distance from the centre of mass and
$h_\Gamma$ is the smallest mesh length in the diffuse layer, and the
dimensionless parameter $\nu_{\rm rb}>0$ prescribes the permitted interface
sweep as a fraction of $h_\Gamma$.  Unless stated otherwise,
$\nu_{\rm rb}=0.25$.  If
$A_\Gamma=0$,~\eqref{eq:rigid-sweep-bound} reduces to
$L_\Gamma/V_\Gamma$; if $A_\Gamma=V_\Gamma=0$, this restriction is inactive.
The proposed step is
$\Delta t=\min(\Delta t_{\rm fluid},\Delta t_{\rm rb})$.
The short derivation is given in~\ref{app:rigid-sweep}.

In all the following numerical examples, we denote the pure exterior-fluid
region by
\begin{equation}
 \Omega_{f,\mathrm{bulk}}(t)
 =\{\bx:\alpha(\bx,t)=1\}.
 \label{eq:canonical-bulk-region}
\end{equation}
Here the governing equations reduce to the standard Euler equations.  By the
machine-equivalent truncation in Remark~\ref{rem:de-machine-truncation}, the
code identifies this region by $d\ge L_\alpha=3.35\varepsilon$, where the
implemented profile is exactly one.

The fictitious fluid is initialized by smoothly extending the exterior
physical-fluid state through the solid region.

\subsection{Smooth moving-cylinder test}
\label{sec:shu-moving-cylinder}

This genuinely two-dimensional smooth problem serves two purposes.  We first
use it to verify the interface-resolution discussion in
Section~\ref{sec:interface-resolution-analysis}, because the analytic profile
must be integrated accurately before any spatial-convergence statement is
meaningful.  With the resolved parameter range identified, the same problem
then measures the spatial accuracy of the complete moving-interface scheme.

\minorheading{Problem setup}
The construction follows the smooth moving-body tests of
Tan and Shu~\cite{TanShu2011} and Cheng et al.~\cite{Cheng2021}.  In those
tests the solution is smooth only in the exterior physical fluid; because the
present model also evolves an interior fictitious fluid, we instead construct
a globally smooth periodic solution whose smoothness extends through the
body.  Let $\Omega=[0,8]^2$ be periodic in both directions.  A circular body
of radius $R=1$ is initially centred at $(4,4)$, has mass $m_b=1$ and moment
of inertia $J_b=1/2$, and initially moves with
\begin{equation}
 \bV(0)=\left(-\frac{1}{\sqrt8},-\frac{1}{\sqrt8}\right)^{\!\top},
 \qquad \omega(0)=0.
 \label{eq:shu-body-motion}
\end{equation}
The fluid has $\rho=p=1$ and $\gamma=1.4$.  To state the initial condition
explicitly, introduce circle-centred coordinates
$(\xi,\eta)=(x-4,y-4)$, set $L_w=4$, and define
\begin{align}
 q&=\frac{\xi^2+\eta^2-R^2}{R^2},\qquad
 f(q)=q e^{-q^2},\nonumber\\
 w(\xi,\eta)&=
 \cos^{16}\!\left(\frac{\pi\xi}{2L_w}\right)
 \cos^{16}\!\left(\frac{\pi\eta}{2L_w}\right),\nonumber\\
 g(\xi,\eta)&=1+\frac14
 \sin\!\left(\frac{\pi\xi}{L_w}\right)
 \cos\!\left(\frac{\pi\eta}{L_w}\right),\nonumber\\
 \psi(\xi,\eta)&=0.15R\,f(q)w(\xi,\eta)g(\xi,\eta),\qquad
 \bu(\bx,0)=\bV(0)+
 \begin{pmatrix}\partial_\eta\psi\\-\partial_\xi\psi\end{pmatrix}.
 \label{eq:shu-smooth-velocity}
\end{align}
The trigonometric window makes the field periodic and globally smooth, while
$f(0)=0$ makes $\psi$ constant on the initial circle.  Consequently
$(\bu-\bV)\cdot\bn=0$ there exactly.  The initial state is therefore
compatible with the moving impermeable boundary.  The body follows the
unrestricted two-dimensional Newton--Euler model~\eqref{eq:rigid-2d}, with
$\bF_{\rm ext}=\mathbf0$ and $T_{\rm ext}=0$.  All runs terminate at
$T=0.2$, before any shock or loss of smoothness is observed, and disable OE
and the Zhang--Shu limiter.

\minorheading{Reference solution and error measurement}
The construction preserves the entropy indicator
\begin{equation}
 S(\bU):=\frac{p}{\rho^\gamma}
 \label{eq:shu-entropy-indicator}
\end{equation}
at its exact value $S=1$ throughout the entire domain.  Indeed, for a smooth
solution, the mass and energy equations together with
\eqref{eq:alpha-transport} give
\begin{equation}
 \frac{\mathrm D\rho}{\mathrm Dt}
 =-\rho(\nabla\!\cdot\bu+\lambda_\alpha),
 \qquad
 \frac{\mathrm Dp}{\mathrm Dt}
 =-\gamma p(\nabla\!\cdot\bu+\lambda_\alpha),
 \qquad
 \lambda_\alpha:=\frac{(\bu-\vs)\cdot\nabla\alpha}{\alpha},
 \label{eq:shu-global-entropy-transport}
\end{equation}
and hence $\mathrm DS/\mathrm Dt=0$.  Since
$\alpha\ge\alpha_{\min}>0$ and initially $\rho=p=1$, this identity holds in
the exterior physical fluid, the diffuse interface and the interior
fictitious fluid alike, as long as the solution remains smooth and no shock
forms.  For the
interface-resolution study, we use the normalized $\alpha$-weighted
$L^1$ error
\begin{equation}
 E_{\alpha,1}(T)
 =\frac{\displaystyle\int_\Omega
   \alpha(\bx,T)|S(\bU_h(\bx,T))-1|\,\dd\bx}
  {\displaystyle\int_\Omega\alpha(\bx,T)\,\dd\bx}.
 \label{eq:shu-alpha-weighted-error}
\end{equation}
This diagnostic includes the diffuse interface, where the resolution error
is concentrated.  For the spatial-convergence study, we report
\begin{align}
 E_{f,1}(T)
 &=\frac{1}{|\Omega_{f,\mathrm{bulk}}(T)|}
   \int_{\Omega_{f,\mathrm{bulk}}(T)}|S(\bU_h)-1|\,\dd\bx,
 \label{eq:shu-pure-fluid-error}\\
 E_{\Omega,1}(T)
 &=\frac{1}{|\Omega|}\int_\Omega|S(\bU_h)-1|\,\dd\bx.
 \label{eq:shu-full-domain-error}
\end{align}
The first measures the physical exterior flow.  The second is meaningful
because $S=1$ is an exact intrinsic-state property of the continuous diffuse
problem, including its interface and fictitious-fluid regions.  All three
diagnostic integrals use the same order-40 rule, independently of the
discretization parameters.

\minorheading{Results and discussion}

\subsubsection{Interface-resolution test}
\label{sec:interface-resolution-test}

The mesh and time step are held fixed,
so that changing $\varepsilon$ does not simultaneously introduce a
spatial-refinement effect.  We use a $100^2$ mesh,
\begin{equation}
 h=0.080,\qquad \Delta t=2.0\times10^{-4},\qquad
 \alpha_{\min}=10^{-3},
 \label{eq:shu-resolution-fixed-parameters}
\end{equation}
and sweep
\begin{equation}
 \frac{\varepsilon}{h}\in\{0.250,0.50,1.0,2.0\},
 \qquad M-N\in\{2,3,4,6,8\},
 \qquad N\in\{2,3\}.
 \label{eq:shu-resolution-sweep}
\end{equation}

\begin{figure}[!htb]
\centering
\includegraphics[width=0.98\textwidth]{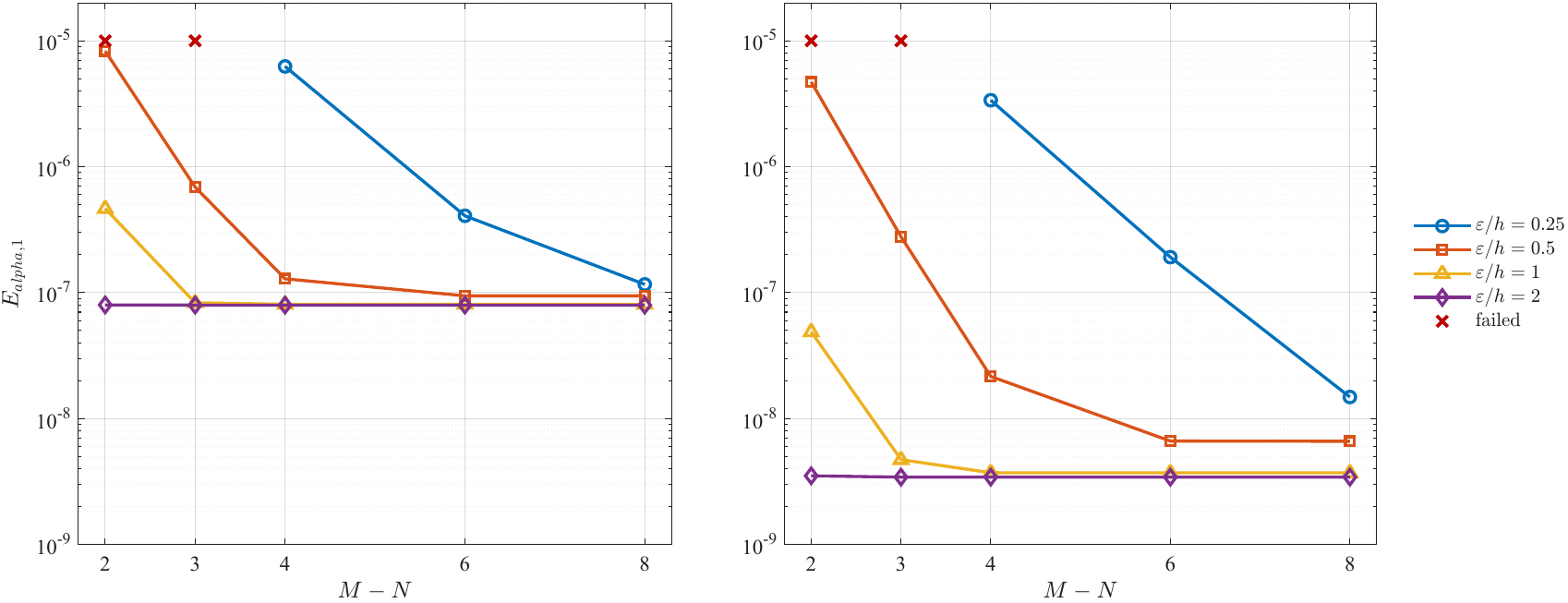}
\caption{\textbf{\textit{Interface-resolution test.}} Dependence of the
$\alpha$-weighted entropy error on $\varepsilon/h$ and $M-N$ for $N=2$ and
$N=3$.  Failed under-resolved calculations are marked explicitly.}
\label{fig:shu-interface-resolution}
\end{figure}

\begin{table}[!htb]
\centering
\small
\begin{tabular}{cccccc}
\toprule
$N$ & $\varepsilon/h$ & $M-N=2$ & $M-N=3$ & $M-N=4$ & largest tested\\
\midrule
$2$ & $0.250$ & failed & failed & $6.26\times10^{-6}$ & $1.16\times10^{-7}$\\
$2$ & $0.50$ & $8.29\times10^{-6}$ & $6.89\times10^{-7}$ & $1.29\times10^{-7}$ & $9.43\times10^{-8}$\\
$2$ & $1.0$ & $4.65\times10^{-7}$ & $8.30\times10^{-8}$ & $8.08\times10^{-8}$ & $8.08\times10^{-8}$\\
$2$ & $2.0$ & $7.99\times10^{-8}$ & $7.96\times10^{-8}$ & $7.96\times10^{-8}$ & $7.96\times10^{-8}$\\
\midrule
$3$ & $0.250$ & failed & failed & $3.37\times10^{-6}$ & $1.48\times10^{-8}$\\
$3$ & $0.50$ & $4.71\times10^{-6}$ & $2.78\times10^{-7}$ & $2.16\times10^{-8}$ & $6.59\times10^{-9}$\\
$3$ & $1.0$ & $4.88\times10^{-8}$ & $4.72\times10^{-9}$ & $3.71\times10^{-9}$ & $3.70\times10^{-9}$\\
$3$ & $2.0$ & $3.51\times10^{-9}$ & $3.42\times10^{-9}$ & $3.42\times10^{-9}$ & $3.42\times10^{-9}$\\
\bottomrule
\end{tabular}
\caption{\textbf{\textit{Interface-resolution test.}} Representative
$\alpha$-weighted entropy $L^1$ errors.  The final column uses the largest
tested $M-N$; the complete sweep is represented by
Figure~\ref{fig:shu-interface-resolution}.}
\label{tab:shu-interface-resolution}
\end{table}

For both polynomial degrees, $\varepsilon/h=0.250$ with $M-N=2$ or $3$ is so
under-resolved that a non-admissible Euler state is produced when the
Zhang--Shu limiter is disabled.  Increasing either the number of cells
across the layer or the surplus quadrature order rapidly reduces the error,
after which further overintegration produces no measurable benefit.  The
data verify the resolution mechanism of
Section~\ref{sec:interface-resolution-analysis} and support the conservative
working choice
\begin{equation}
 \boxed{\ \varepsilon/h\ge0.5,\qquad M-N\ge4\ },
 \label{eq:shu-resolution-recommendation}
\end{equation}
for $N=2,3$ and the present double-exponential profile.  This is a
conservative minimum practical requirement, rather than a saturation
criterion or an a priori error bound.  Below this range, interface-resolution
errors may become pronounced and can cause loss of admissibility, whereas
satisfying it does not preclude problem-dependent resolution errors or the
need for further refinement.  The combined diagnostic $\chi_{N,M}$ records
the partial compensation between $\varepsilon/h$ and $M-N$, but is not a
universal threshold.

\subsubsection{Spatial convergence}
\label{sec:shu-spatial-convergence}

Having identified a practical interface-resolution baseline, we next test
the spatial discretization itself.  We set
\begin{equation}
 \varepsilon=0.10,\qquad \alpha_{\min}=10^{-3},\qquad M=N+6,
 \label{eq:shu-spatial-parameters}
\end{equation}
and use uniform $N_e\times N_e$ meshes with
$N_e=32,64,128,256$, where $N_e$ is the number of elements in each
coordinate direction.  To prevent the
third-order temporal error from reducing the observed spatial rate, we set
\begin{equation}
 \Delta t=0.0040h^{(N+1)/3},\qquad h=8/N_e.
 \label{eq:shu-spatial-dt}
\end{equation}
Thus $\Delta t^3=O(h^{N+1})$.  Along this mesh sequence,
$\varepsilon/h\in\{0.40,0.80,1.60,3.20\}$, while $M-N=6$.  The three finest
meshes satisfy~\eqref{eq:shu-resolution-recommendation}; the coarsest mesh may
retain a modest pre-asymptotic interface-resolution contribution.

\begin{table}[!htb]
\centering
\small
\begin{tabular}{cccccc}
\toprule
$N$ & $N_e$ & $E_{f,1}$ & order & $E_{\Omega,1}$ & order\\
\midrule
$1$ & $32$  & $1.96\times10^{-6}$ & --    & $2.40\times10^{-5}$ & --\\
    & $64$  & $3.79\times10^{-7}$ & $2.37$ & $5.16\times10^{-6}$ & $2.22$\\
    & $128$ & $8.66\times10^{-8}$ & $2.13$ & $1.06\times10^{-6}$ & $2.28$\\
    & $256$ & $1.99\times10^{-8}$ & $2.12$ & $2.63\times10^{-7}$ & $2.02$\\
\midrule
$2$ & $32$  & $4.02\times10^{-7}$ & --    & $4.31\times10^{-6}$ & --\\
    & $64$  & $8.24\times10^{-8}$ & $2.28$ & $4.81\times10^{-7}$ & $3.16$\\
    & $128$ & $1.17\times10^{-8}$ & $2.82$ & $9.00\times10^{-8}$ & $2.42$\\
    & $256$ & $1.46\times10^{-9}$ & $3.00$ & $1.20\times10^{-8}$ & $2.91$\\
\midrule
$3$ & $32$  & $1.95\times10^{-7}$ & --    & $2.09\times10^{-6}$ & --\\
    & $64$  & $1.40\times10^{-8}$ & $3.81$ & $1.06\times10^{-7}$ & $4.30$\\
    & $128$ & $4.50\times10^{-10}$& $4.95$ & $4.18\times10^{-9}$ & $4.67$\\
    & $256$ & $2.29\times10^{-11}$& $4.30$ & $2.90\times10^{-10}$& $3.85$\\
\bottomrule
\end{tabular}
\caption{\textbf{\textit{Spatial convergence.}} Entropy $L^1$ errors for the
smooth moving-cylinder problem.}
\label{tab:shu-spatial-convergence}
\end{table}

The results demonstrate high-order convergence for all three polynomial
degrees.  In addition, the full-domain and pure-fluid diagnostics
display the same asymptotic trend on the resolved refinements, indicating
that the moving diffuse layer does not introduce an additional global loss of
order.

\subsection{Modelling convergence}
\label{sec:acoustic-modelling-convergence}

We assess the modelling convergence defined in
Section~\ref{sec:model-convergence-formal} using the scattering of a weak
acoustic pulse by a fixed sound-hard circular cylinder, following the
acoustic tests of Reiss~\cite{Reiss2021}.  The sharp-interface reference is
the classical Fourier--Bessel solution~\cite{Bojarski1984}.  The physical
sharp-interface model is approached in the joint limit
\begin{equation}
 (\varepsilon,\alpha_{\min})\longrightarrow(0,0).
 \label{eq:acoustic-joint-model-limit}
\end{equation}
We examine this limit by varying each parameter separately while holding the
other fixed.

\minorheading{Problem setup}
The periodic computational domain is \(\Omega=[0,4]^2\).  A circular cylinder
of radius \(R=1\) is centred at \(\bX_b=(2.2,2)^{\mathsf T}\) and follows the
fixed-body model described in Section~\ref{sec:rigid-motion-models}.  The
undisturbed state is
\begin{equation}
 \rho_0=1,\qquad p_0=\frac{1}{\gamma},\qquad
 \bu_0=\mathbf0,\qquad \gamma=1.4,
 \qquad c_0=\sqrt{\frac{\gamma p_0}{\rho_0}}=1.
 \label{eq:acoustic-background-state}
\end{equation}
At \(t=0\), a right-running, zero-mean acoustic pulse is prescribed by
\begin{align}
 p(\bx,0)-p_0&=A\,g\!\left(\frac{x-x_c}{\sigma}\right),
 &g(q)&=(1-2q^2)e^{-q^2},                                      \label{eq:acoustic-ricker-pressure}\\
 \rho(\bx,0)-\rho_0&=\frac{p(\bx,0)-p_0}{c_0^2},
 &\bu(\bx,0)&=\frac{p(\bx,0)-p_0}{\rho_0c_0}\,(1,0)^{\mathsf T},
 \label{eq:acoustic-ricker-state}
\end{align}
where \(x_c=0.66\), \(\sigma=0.12\), and
\(A=10^{-4}/\gamma\).  The total energy is reconstructed from
\eqref{eq:ideal-gas-pressure}; hence the prescribed pressure is represented exactly by the
initial conservative state.  The amplitude is sufficiently small that the
linear-acoustic reference is accurate, while the zero mean avoids a spurious
long-wave pressure offset in the periodic box.

Both parameter sweeps use $N=2$, $M=6$ and the fixed time step
$\Delta t=2.50\times10^{-4}$.  The $\varepsilon$ sweep uses a uniform
$200\times200$ mesh with $h=0.020$, whereas the $\alpha_{\min}$ sweep uses a
$400^2$ mesh with $h=0.010$ and the smaller fixed value
$\varepsilon=0.0050$.  We compare both the exterior pressure field and the
horizontal force history with their sharp-interface references.
All runs terminate at \(T=1.2\), before the acoustic wave returns through
the periodic boundaries.  No OE or Zhang--Shu limiting is applied.

\minorheading{Reference solution and error measurement}
We introduce polar coordinates centred at the cylinder by
\begin{equation}
 \bx=\bX_b+r(\cos\vartheta,\sin\vartheta)^{\mathsf T},
 \qquad r\ge R,\qquad 0\le\vartheta<2\pi.
 \label{eq:acoustic-cylinder-polar-coordinates}
\end{equation}
Let $p^\sharp(\bx,t)$ denote the solution of the linear acoustic equations in
the exterior $r\ge R$, subject to the sound-hard condition
$\partial_r p^\sharp=0$ at $r=R$ and the outgoing radiation condition.  It is
constructed by the Fourier--Bessel expansion detailed in
\ref{app:acoustic-sharp-reference}, which also gives the corresponding force
formula.
Numerically, we use
\(\Delta k=2.50\times10^{-3}\), \(k_{\max}=100\), angular modes
\(0\le n\le90\), and 641 quadratically clustered radial interpolation points.
An independent calculation with
\((\Delta k,k_{\max},n_{\max},N_r)=(5.0\times10^{-3},90,80,321)\)
changes the reference field by at most \(1.84\times10^{-4}\) relatively,
which is about six times smaller than the smallest field error reported
below.

For each $\varepsilon$, the field error is evaluated over the corresponding
$\Omega_{f,\mathrm{bulk}}(T)$ defined by~\eqref{eq:canonical-bulk-region}, so
the diffuse layer is excluded.  The pressure-error norm is evaluated in polar
coordinates using 480 angular midpoint directions and a 64-point
Gauss--Legendre rule along the part of each ray contained in
$\Omega_{f,\mathrm{bulk}}(T)$.

The two diagnostics below directly assess the complete diffuse PDE model
against the linear-acoustic sharp-interface reference.  They are logically
independent of the prescribed-field loading estimates in
Section~\ref{sec:model-convergence-formal}; in particular, no convergence
rate in the following tables is inferred from those estimates.  Let
$F_x^\sharp(t)$ denote the horizontal cylinder force obtained from the same
sharp solution.  The diffuse numerical pressure and force are denoted by
$p_h$ and $F_{x,h}$, respectively.  The normalized errors are
\begin{align}
 E_p^\sharp
 &=\frac{\|p_h(\cdot,T)-p^\sharp(\cdot,T)\|_{L^2(\Omega_{f,\mathrm{bulk}}(T))}}
 {\|p^\sharp(\cdot,T)-p_0\|_{L^2(\Omega_{f,\mathrm{bulk}}(T))}},
 \label{eq:acoustic-pressure-error}\\
 E_F^\sharp
 &=\left(
 \frac{\displaystyle\int_0^T|F_{x,h}(t)-F_x^\sharp(t)|^2\,\dd t}
 {\displaystyle\int_0^T|F_x^\sharp(t)|^2\,\dd t}
 \right)^{1/2}.
 \label{eq:acoustic-force-error}
\end{align}
The density error is not tabulated because linear acoustics gives
\(\rho^\sharp-\rho_0=(p^\sharp-p_0)/c_0^2\), making it essentially the same
diagnostic as~\eqref{eq:acoustic-pressure-error}.  Adjacent local slopes use
\(q=\log(E_j/E_{j+1})/\log(\mu_j/\mu_{j+1})\), where \(\mu\) denotes the
parameter being reduced.

\minorheading{Results and discussion}
The $\varepsilon$ and $\alpha_{\min}$ sweeps are reported in
Tables~\ref{tab:acoustic-epsilon-convergence} and
\ref{tab:acoustic-alpha-convergence}, respectively.

\noindent\textit{$\varepsilon$ path.}
We first fix \(\alpha_{\min}=10^{-4}\) and vary only \(\varepsilon\).

\begin{table}[!htb]
\centering
\begin{tabular}{cccccc}
\toprule
\(\varepsilon\) & \(\varepsilon/h\) & \(E_p^\sharp\) & order
& \(E_F^\sharp\) & order\\
\midrule
\(0.080\) & \(4.0\) & \(5.15\times10^{-1}\) & --    & \(4.68\times10^{-1}\) & --\\
\(0.060\) & \(3.0\) & \(2.59\times10^{-1}\) & 2.38 & \(2.44\times10^{-1}\) & 2.27\\
\(0.040\) & \(2.0\) & \(7.52\times10^{-2}\) & 3.05 & \(8.79\times10^{-2}\) & 2.51\\
\(0.030\) & \(1.50\) & \(2.97\times10^{-2}\) & 3.23 & \(4.46\times10^{-2}\) & 2.36\\
\(0.020\) & \(1.0\) & \(7.83\times10^{-3}\) & 3.29 & \(1.84\times10^{-2}\) & 2.18\\
\(0.010\) & \(0.50\) & \(1.20\times10^{-3}\) & 2.71 & \(4.74\times10^{-3}\) & 1.96\\
\bottomrule
\end{tabular}
\caption{\textbf{\textit{Modelling convergence.}} Convergence
along the $\varepsilon$ path at fixed \(\alpha_{\min}=10^{-4}\).  The pressure
field is measured at \(T=1.2\), whereas the force diagnostic uses the complete
history on \([0,T]\).}
\label{tab:acoustic-epsilon-convergence}
\end{table}

The errors continue to decrease throughout the sweep, including at
$\varepsilon/h=0.50$, the lower end of the baseline range recommended in
\eqref{eq:shu-resolution-recommendation}.

\medskip
\noindent\textit{$\alpha_{\min}$ path.}
We next fix \(\varepsilon=0.0050\) and vary \(\alpha_{\min}\).  Thus
$\varepsilon/h=0.50$ is fixed throughout this sweep.  Since $\varepsilon$
and the mesh are fixed, all cases use
the same observation region \(r\ge R+L_\alpha\).  Table~\ref{tab:acoustic-alpha-convergence}
reports errors against the same sharp reference, rather than differences
between two diffuse solutions.

\begin{table}[!htb]
\centering
\begin{tabular}{ccccc}
\toprule
\(\alpha_{\min}\) & \(E_p^\sharp\) & order & \(E_F^\sharp\) & order\\
\midrule
\(5.0\times10^{-2}\) & \(6.24\times10^{-2}\) & --    & \(9.21\times10^{-2}\) & --\\
\(2.50\times10^{-2}\) & \(3.17\times10^{-2}\) & 0.975 & \(4.65\times10^{-2}\) & 0.986\\
\(1.0\times10^{-2}\) & \(1.28\times10^{-2}\) & 0.992 & \(1.84\times10^{-2}\) & 1.01\\
\(5.0\times10^{-3}\) & \(6.40\times10^{-3}\) & 1.0 & \(9.0\times10^{-3}\) & 1.03\\
\(2.50\times10^{-3}\) & \(3.24\times10^{-3}\) & 0.983 & \(4.48\times10^{-3}\) & 1.01\\
\(1.0\times10^{-3}\) & \(1.48\times10^{-3}\) & 0.854 & \(2.37\times10^{-3}\) & 0.692\\
\(5.0\times10^{-4}\) & \(1.03\times10^{-3}\) & 0.516 & \(2.11\times10^{-3}\) & 0.172\\
\bottomrule
\end{tabular}
\caption{\textbf{\textit{Modelling convergence.}} Convergence
along the residual-volume-fraction path at fixed \(\varepsilon=0.0050\).  The
small-\(\alpha_{\min}\) plateau is the remaining finite-$\varepsilon$ and
discretization error, not a separate sharp solution.}
\label{tab:acoustic-alpha-convergence}
\end{table}

Table~\ref{tab:acoustic-epsilon-convergence} shows that the pressure and force
errors converge at rates of approximately two to three along the
\(\varepsilon\) path.  This is an observed rate for the present test and
profile, not a general convergence statement.

Along the \(\alpha_{\min}\) path, both the pressure and force errors converge
at approximately first order through
$\alpha_{\min}=2.5\times10^{-3}$.  Below that value, the force reaches the
fixed-$\varepsilon$ spatial-temporal floor before the pressure field.  Taken
together, the two tables demonstrate
numerical convergence along both coordinate paths in the two model
parameters and, equally importantly, show why one
parameter cannot be assigned an asymptotic rate after the other error source
has become dominant.  They do not by themselves establish a path-independent
rate for the joint limit~\eqref{eq:acoustic-joint-model-limit}.

\subsection{Well-balancedness and free-stream preservation}
\label{sec:uniform-state-tests}

These two tests use closely related uniform intrinsic states but examine two
different properties.  A stationary body tests the exact well-balancedness
stated in Theorem~\ref{thm:wb}, whereas a translating body tests the fully
discrete free-stream error estimate proposed in
\eqref{eq:fully-discrete-fsp-bound}.

\subsubsection{Uniform-state well-balancedness}
\label{sec:well-balanced-numerical-test}

\minorheading{Problem setup}
Let $\Omega=[0,1]^2$ be periodic and place a circle of radius $R=5/32$ at
$(1/2,1/2)$.  The body is initially at rest and follows the unrestricted
two-dimensional Newton--Euler model~\eqref{eq:rigid-2d}, with
$\bF_{\rm ext}=\mathbf0$ and $T_{\rm ext}=0$.  The intrinsic state, including
the fictitious region, is
\begin{equation}
 \rho_0=1.4,\qquad \bu_0=\mathbf0,\qquad p_0=1,
 \qquad \gamma=1.4.
 \label{eq:wb-test-state}
\end{equation}
We set $\varepsilon=1/64$, $\alpha_{\min}=10^{-3}$ and
$\Delta t=2.0\times10^{-4}$.  The complete numerical diffuse layer remains in the
interior.  All runs terminate at $T=0.1$ and disable both OE and the
Zhang--Shu limiter.

\minorheading{Reference solution and error measurement}
The exact solution is the stationary uniform state~\eqref{eq:wb-test-state}.
The flow error is the all-domain maximum norm $E_{\infty,\Omega}(T)$ defined
in~\eqref{eq:fsp-linf-global}.  For the rigid body, we define
\begin{equation}
 E_{\rm body}=\max\left\{
 \frac{\|\bX(T)-\bX(0)\|_\infty}{R},
 \frac{\|\bV(T)\|_\infty}{c_0},
 |\theta(T)-\theta(0)|,
 \frac{R|\omega(T)|}{c_0}\right\},
 \label{eq:wb-test-errors-new}
\end{equation}
where $c_0=\sqrt{\gamma p_0/\rho_0}$.  The four entries in $E_{\rm body}$
measure, respectively, the normalized centre displacement, translational
speed, angular displacement, and angular speed relative to the exact
stationary body.

\minorheading{Results and discussion}
The flow and rigid-body errors are reported in
Table~\ref{tab:well-balanced-test}.

\begin{table}[!htb]
\centering
\begin{tabular}{ccccc}
\toprule
mesh & $(N,M)$ & $\varepsilon/h$ & $E_{\infty,\Omega}(T)$ & $E_{\rm body}$\\
\midrule
$32^2$  & $(2,8)$ & $0.50$ & $4.69\times10^{-14}$ & $1.62\times10^{-17}$\\
$64^2$  & $(2,8)$ & $1.0$  & $5.89\times10^{-14}$ & $2.46\times10^{-17}$\\
$128^2$ & $(2,8)$ & $2.0$  & $7.99\times10^{-14}$ & $1.74\times10^{-16}$\\
\midrule
$128^2$ & $(1,6)$ & $2.0$ & $2.35\times10^{-14}$ & $5.24\times10^{-17}$\\
$128^2$ & $(2,6)$ & $2.0$ & $4.10\times10^{-14}$ & $4.78\times10^{-17}$\\
$128^2$ & $(3,8)$ & $2.0$ & $1.92\times10^{-13}$ & $1.67\times10^{-16}$\\
\bottomrule
\end{tabular}
\caption{\textbf{\textit{Well-balancedness.}} Fully discrete errors for the
uniform stationary state at $T=0.1$.}
\label{tab:well-balanced-test}
\end{table}

All $E_{\infty,\Omega}(T)$ values remain below $2.0\times10^{-13}$ and all
rigid-body errors are below $1.75\times10^{-16}$.  Their non-monotone
variation with mesh size and
polynomial degree is characteristic of accumulated floating-point and local
solve errors, rather than truncation error.  The experiment therefore
supports the exact-arithmetic statement of Theorem~\ref{thm:wb}.

\subsubsection{Translating free stream error}
\label{sec:free-stream-numerical-test}

\minorheading{Problem setup}
The domain is again the periodic unit square.  A circle of radius $R=0.18$
starts at $(0.3,0.3)$ and translates
with $\bV=(1,1)^\top$ and zero angular velocity.
The body does not cross a periodic boundary during this test.  The intrinsic
state is
\begin{equation}
 \begin{aligned}
  \rho_0&=1.4, & p_0&=1, & \bu_0&=(1,1)^\top,\\
  \varepsilon&=1/32, & \alpha_{\min}&=10^{-3}.
 \end{aligned}
 \label{eq:fsp-test-state-new}
\end{equation}
The body follows the unrestricted two-dimensional Newton--Euler
model~\eqref{eq:rigid-2d}, with $\bF_{\rm ext}=\mathbf0$ and
$T_{\rm ext}=0$.  All runs terminate at $T=0.4$, when the circle is centred
at $(0.7,0.7)$, and disable OE and the Zhang--Shu limiter.

\minorheading{Reference solution and error measurement}
The reference solution is the constant intrinsic state
$\bU(\bx,t)=\bU_0$ throughout the computational domain, including the
diffuse layer and the interior fictitious fluid.  We use two unscaled
componentwise maximum errors.  The first is the all-domain error
$E_{\infty,\Omega}$ defined in~\eqref{eq:fsp-linf-global}.  The second is
restricted to the pure exterior-fluid region
$\Omega_{f,\mathrm{bulk}}(t)$ defined by
\eqref{eq:canonical-bulk-region}:
\begin{equation}
 E_{\infty,f}(t)
 :=\max_{K,a,c\,:\,\bx_{K,a}\in\Omega_{f,\mathrm{bulk}}(t)}
 |U_{K,a,c}(t)-U_{0,c}|.
 \label{eq:fsp-linf-fluid}
\end{equation}
Here $\bx_{K,a}$ is the physical location of native DG node $a$ in element
$K$.  The all-domain error
$E_{\infty,\Omega}$ directly measures the free-stream defect in
Theorem~\ref{thm:freestream}, while $E_{\infty,f}$ measures the part of that
defect reaching the physical exterior fluid.

\begin{figure}[!htb]
\centering
\begin{subfigure}[t]{0.49\textwidth}
\centering
\includegraphics[width=\linewidth]{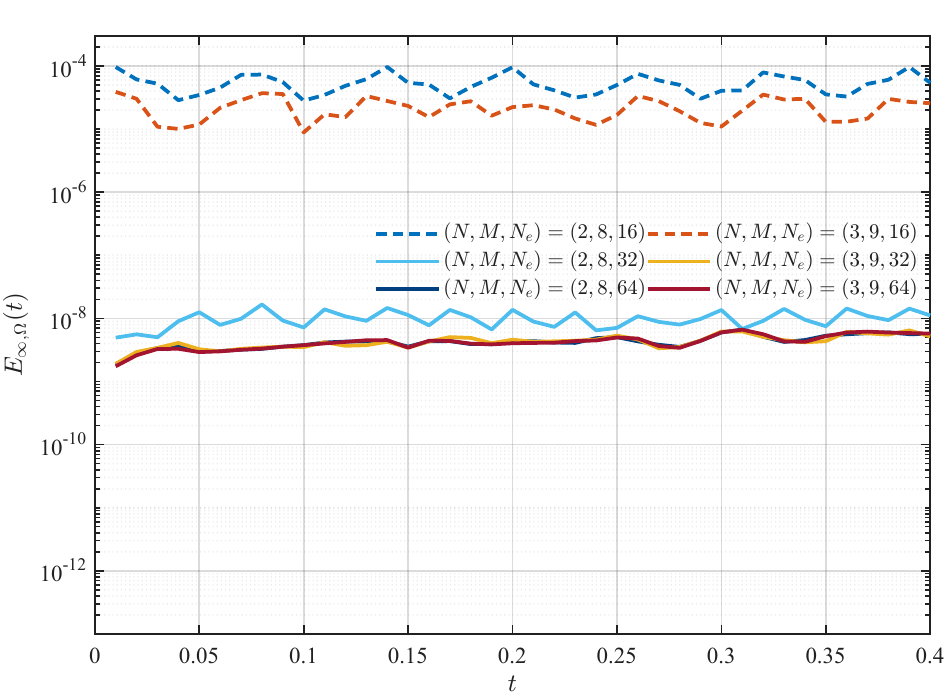}
\caption{All-domain error: spatial refinement.}
\label{fig:fsp-global-spatial-history}
\end{subfigure}
\hfill
\begin{subfigure}[t]{0.49\textwidth}
\centering
\includegraphics[width=\linewidth]{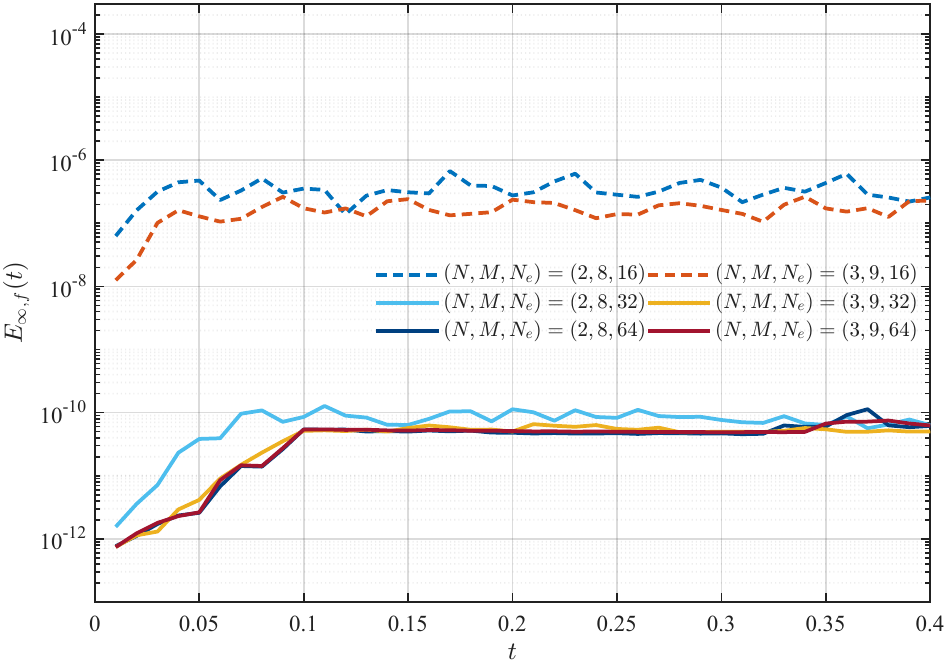}
\caption{Pure-fluid error: spatial refinement.}
\label{fig:fsp-fluid-spatial-history}
\end{subfigure}
\caption{\textbf{\textit{Free-stream preservation.}} Accumulation of the
fully discrete all-domain and pure-fluid maximum errors under spatial
refinement.  Identical vertical limits are used in both panels.}
\label{fig:fsp-error-history}
\end{figure}

\minorheading{Results and discussion}
The spatial and temporal studies are reported in
Tables~\ref{tab:fsp-space} and~\ref{tab:fsp-time}, respectively, and
the spatial-refinement error histories are shown in
Figure~\ref{fig:fsp-error-history}.

\begin{table}[!htb]
\centering
\begin{minipage}[t]{0.49\textwidth}
\centering
\scriptsize
\setlength{\tabcolsep}{2.8pt}
\begin{tabular}{ccccc}
\toprule
$N$ & $M$ & mesh & $E_{\infty,\Omega}(T)$ & $E_{\infty,f}(T)$\\
\midrule
$2$ & $8$ & $16^2$ & $5.42\times10^{-5}$ & $2.58\times10^{-7}$\\
$2$ & $8$ & $32^2$ & $1.11\times10^{-8}$ & $6.32\times10^{-11}$\\
$2$ & $8$ & $64^2$ & $5.65\times10^{-9}$ & $6.15\times10^{-11}$\\
$2$ & $8$ & $80^2$ & $5.92\times10^{-9}$ & $4.73\times10^{-11}$\\
\midrule
$3$ & $9$ & $16^2$ & $2.58\times10^{-5}$ & $2.30\times10^{-7}$\\
$3$ & $9$ & $32^2$ & $5.19\times10^{-9}$ & $5.02\times10^{-11}$\\
$3$ & $9$ & $64^2$ & $5.75\times10^{-9}$ & $6.25\times10^{-11}$\\
$3$ & $9$ & $80^2$ & $5.90\times10^{-9}$ & $4.62\times10^{-11}$\\
\bottomrule
\end{tabular}
\caption{\textbf{\textit{Free-stream preservation.}} Spatial-resolution
study at $T=0.4$ with $\Delta t=6.25\times10^{-6}$.}
\label{tab:fsp-space}
\end{minipage}
\hfill
\begin{minipage}[t]{0.49\textwidth}
\centering
\scriptsize
\setlength{\tabcolsep}{2.8pt}
\begin{tabular}{ccccc}
\toprule
$\Delta t$ & $E_{\infty,\Omega}(T)$ & order & $E_{\infty,f}(T)$ & order\\
\midrule
$5.00\times10^{-5}$ & $2.80\times10^{-6}$ & -- & $1.72\times10^{-8}$ & --\\
$2.50\times10^{-5}$ & $3.49\times10^{-7}$ & $3.00$ & $2.15\times10^{-9}$ & $3.00$\\
$1.25\times10^{-5}$ & $4.36\times10^{-8}$ & $3.00$ & $2.78\times10^{-10}$ & $2.95$\\
$6.25\times10^{-6}$ & $5.65\times10^{-9}$ & $2.95$ & $6.15\times10^{-11}$ & $2.17$\\
\bottomrule
\end{tabular}
\caption{\textbf{\textit{Free-stream preservation.}} Time-step study at
$T=0.4$ for $N=2$, $M=8$ and a $64^2$ mesh.}
\label{tab:fsp-time}
\end{minipage}
\end{table}

The all-domain error is roughly two orders of magnitude larger than its
pure-fluid restriction because the DGCL residual is generated in the diffuse
layer, which is excluded from $E_{\infty,f}$.  The latter therefore measures
only the smaller perturbation transmitted into the physical exterior fluid.
Spatially, the $16^2$ mesh, for which $\varepsilon/h=0.5$, is visibly
under-resolved for this sensitive geometry diagnostic.  Increasing the ratio
to one reduces both errors by about four orders of magnitude, after which
further refinement reaches floors near $10^{-9}$ and $10^{-11}$ in the
all-domain and pure-fluid norms, respectively.  In particular, refinement
from $64^2$ to $80^2$ changes the all-domain error by less than $5\%$ for
both degrees, without a systematic decrease, while the pure-fluid error
remains on the same $10^{-11}$ floor.  The $64^2$ mesh is therefore already
sufficient for the resolved free-stream test.

Under time-step refinement, the successive observed orders of
$E_{\infty,\Omega}(T)$ are $3.00$, $3.00$, and $2.95$; a fit through all four
values gives an order of $2.99$.  The pure-fluid error is likewise third
order before its last value reaches the $10^{-10}$ floor.  These results
support the third-order temporal term in
\eqref{eq:fully-discrete-fsp-bound} and show that the larger all-domain error
remains controlled once the moving diffuse geometry is resolved.

Overall, these results confirm that free-stream preservation is controlled
rather than algebraically exact at finite resolution.  The error is affected
by the resolution of the diffuse interface and by the temporal discretization;
once the corresponding spatial and temporal errors are sufficiently small,
the free-stream error remains well controlled.

\subsection{Shock-driven circular cylinder}
\label{sec:shock-driven-cylinder}

We consider the interaction of a planar shock with a freely moving circular
cylinder, a benchmark widely used in compressible fluid--rigid-body
coupling~\cite{HenshawSchwendeman2006,Luo2017,Balaji2018}.  This problem tests
whether the proposed method can stably and accurately resolve strong shocks
and the resulting two-way coupled rigid-body motion.

\minorheading{Problem setup}
We use the computational domain $\Omega=[0,4]^2$.  A circular
cylinder of radius $R=0.5$, diameter $D=1$, mass $m_b=0.25$, and moment of
inertia $J_b=0.031250$ is initially centred at
\begin{equation}
 \bX(0)=(1.5,2)^{\mathsf T},
 \qquad \bV(0)=\mathbf0,
 \qquad \omega(0)=0.
 \label{eq:shock-cylinder-initial-body}
\end{equation}
The body follows the unrestricted two-dimensional Newton--Euler
model~\eqref{eq:rigid-2d}, with $\bF_{\rm ext}=\mathbf0$ and
$T_{\rm ext}=0$.

A planar shock of Mach number $M_s=1.5$ is initially located at $x=0.5$ and
propagates in the positive $x$ direction.  With $\gamma=1.4$, the pre-shock
and post-shock primitive states are
\begin{equation}
 (\rho,u,v,p)_{\rm R}=(1.40,0,0,1.0),
 \qquad
 (\rho,u,v,p)_{\rm L}
 =(2.6069,0.69444,0,2.4583),
 \label{eq:shock-cylinder-states}
\end{equation}
where the subscripts ${\rm R}$ and ${\rm L}$ denote the states ahead of and
behind the shock, respectively.  The corresponding pre-shock sound speed is
$c_{\mathrm{R}}=1$.  The left boundary maintains the post-shock inflow, the right
boundary is transmissive, and slip-wall conditions are imposed at $y=0$ and
$y=4$.

We jointly refine the mesh size $h$ and diffuse thickness $\varepsilon$ while
keeping $\varepsilon/h=1.25$.  All runs use $N=2$, $M=7$,
$\alpha_{\min}=10^{-3}$, the OE operator with $s=2$ and
$C=10^{-3}$, and the Zhang--Shu limiter.  The time step is selected by the
CFL--restart procedure described above, with $\mathrm{CFL}=0.50$.  The three discretizations are listed in
Table~\ref{tab:shock-cylinder-discretizations}, and each calculation
terminates at $T=1.5$.  No time step is rejected by the restart procedure in
these calculations.

\begin{table}[!htb]
\centering
\begin{tabular}{ccc}
\toprule
mesh & $h$ & $\varepsilon$\\
\midrule
$200^2$ & $2.0\times10^{-2}$ & $2.50\times10^{-2}$\\
$400^2$ & $1.0\times10^{-2}$ & $1.25\times10^{-2}$\\
$600^2$ & $6.67\times10^{-3}$ & $8.33\times10^{-3}$\\
\bottomrule
\end{tabular}
\caption{\textbf{\textit{Shock-driven circular cylinder.}} Mesh and diffuse
thickness used in the joint refinement study.}
\label{tab:shock-cylinder-discretizations}
\end{table}

Following Refs.~\cite{Luo2017,Balaji2018}, we record the $x$-direction diffuse
force $F_{h,1}$ from~\eqref{eq:force-h}, the normalized cylinder velocity
$V_1/c_{\rm R}$, and the normalized displacement
\begin{equation}
 \frac{\Delta X_1}{D}
 :=\frac{X_1(t)-X_1(0)}{D}.
 \label{eq:shock-cylinder-displacement}
\end{equation}
The reference histories are obtained from the vector data of Figure~23 in
Ref.~\cite{Balaji2018}, which agrees closely with the overlapping-grid
solution of Ref.~\cite{HenshawSchwendeman2006}.

\minorheading{Results and discussion}
Upon impact, the incident shock accelerates the cylinder and produces a
reflected shock behind it.  The cylinder motion simultaneously generates a
compression wave in the pre-shock gas, which steepens into a bow shock.  The
diffracted incident shock, reflected shock, and bow shock subsequently
interact to form the complex transient pattern reported in
Refs.~\cite{Luo2017,Balaji2018}.

Table~\ref{tab:shock-cylinder-results} reports the mesh or reference in the
first column, followed by the peak $x$-direction force, the time at which this
peak occurs, the final normalized displacement, and the final normalized
velocity.  Under joint mesh--interface refinement, the displacement and
velocity approach the published reference closely.  The peak force is more
sensitive to refinement, but the finest-grid value also remains close to the
reference.  On the $600^2$ mesh, the relative differences are approximately
$-0.88\%$, $-0.056\%$, and $0.037\%$ in the peak force, final displacement,
and final velocity, respectively.

\begin{table}[!htb]
\centering
\small
\setlength{\tabcolsep}{5pt}
\begin{tabular}{ccccc}
\toprule
mesh/reference & $\max_t F_{h,1}$ & $t(\max F_{h,1})$ &
$\Delta X_1(T)/D$ & $V_1(T)/c_{\rm R}$\\
\midrule
$200^2$ & $1.3696$ & $0.37150$ & $0.96885$ & $1.0801$\\
$400^2$ & $1.3020$ & $0.36025$ & $0.96865$ & $1.0804$\\
$600^2$ & $1.2826$ & $0.36783$ & $0.96860$ & $1.0804$\\
Muralidharan and Menon~\cite{Balaji2018} & $1.2940$ & $0.3680$ & $0.96914$ & $1.080$\\
\bottomrule
\end{tabular}
\caption{\textbf{\textit{Shock-driven circular cylinder.}} Peak $x$-direction
force and final cylinder displacement and velocity at $T=1.5$.  The
published values are extracted from Figure~23 of Ref.~\cite{Balaji2018}.}
\label{tab:shock-cylinder-results}
\end{table}

\begin{figure}[!htb]
\centering
\begin{subfigure}[t]{0.48\textwidth}
\centering
\includegraphics[width=\linewidth]{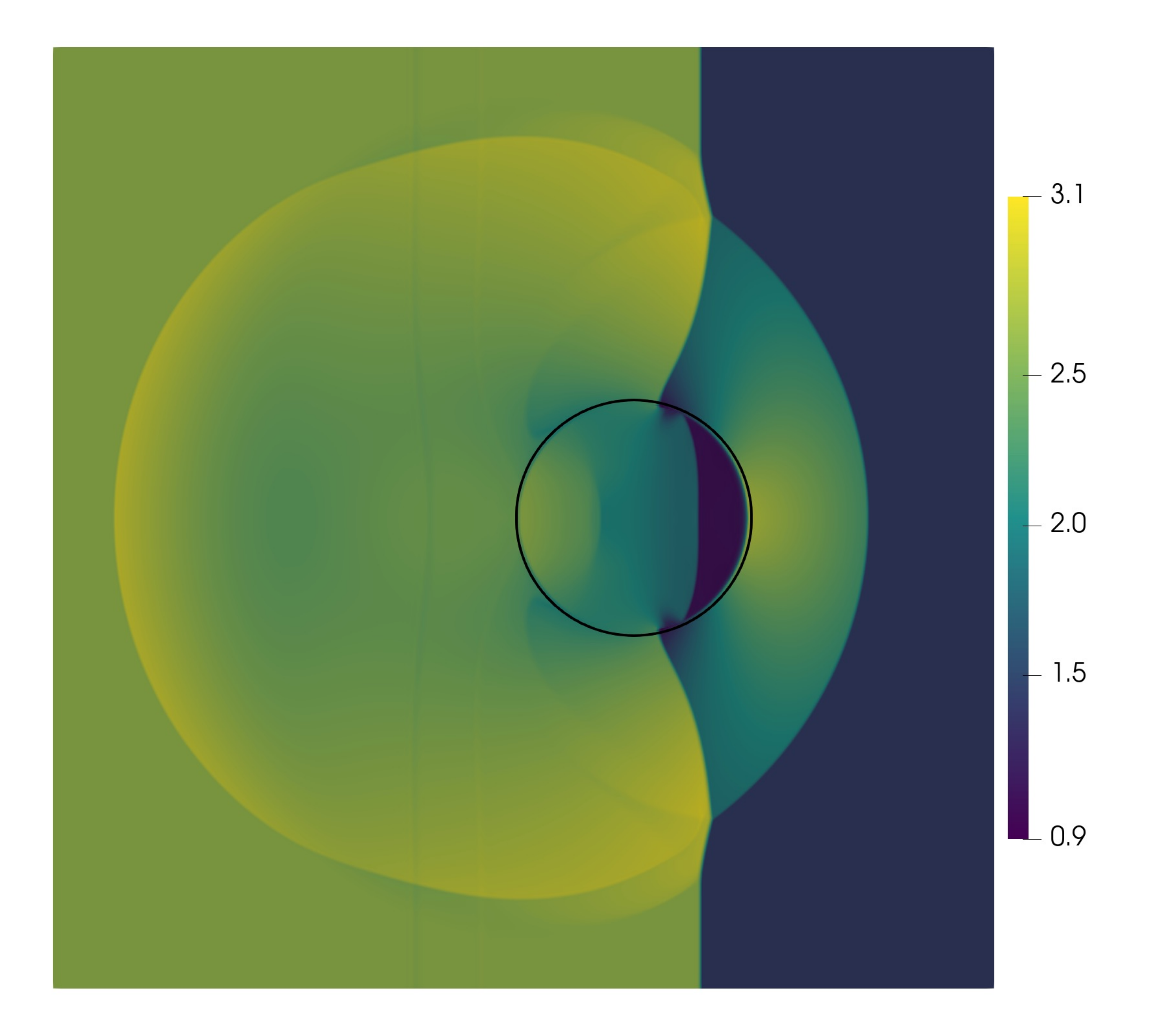}
\caption{Full-domain density.}
\label{fig:shock-cylinder-density-full-t15}
\end{subfigure}
\hfill
\begin{subfigure}[t]{0.48\textwidth}
\centering
\includegraphics[width=\linewidth]{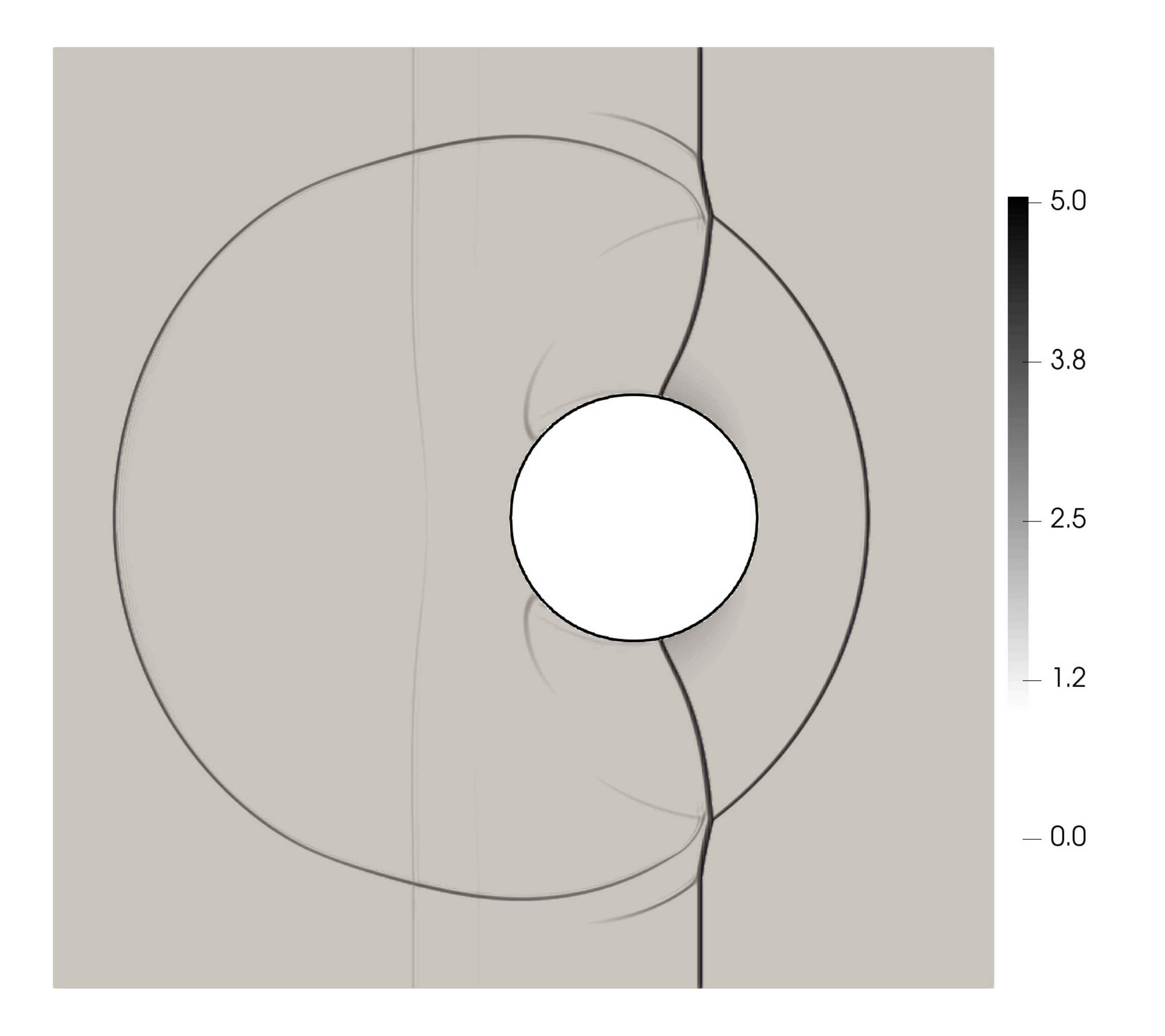}
\caption{Pure-fluid density Schlieren field.}
\label{fig:shock-cylinder-schlieren-t15}
\end{subfigure}
\caption{\textbf{\textit{Shock-driven circular cylinder.}} Density fields
at $t=1.5$.  The left panel includes the diffuse interface and
interior fictitious fluid, whereas the right panel retains only the pure
exterior-fluid region.}
\label{fig:shock-cylinder-density-fields}
\end{figure}

Figure~\ref{fig:shock-cylinder-density-fields} shows the full-domain density
and the density Schlieren field
$\log(1+|\nabla\rho_h|)$ restricted to
$\Omega_{f,\mathrm{bulk}}(t)$ defined in
\eqref{eq:canonical-bulk-region} at $t=1.5$.  The full-domain panel deliberately retains
the diffuse layer and interior fictitious fluid, thereby displaying the
auxiliary interior density and its interaction with the shock-induced flow
across the diffuse interface.  The pure-fluid Schlieren panel removes these
two regions and isolates the reflected, diffracted, and bow-shock structures
in the physical exterior fluid.

\begin{figure}[!htb]
\centering
\captionsetup[subfigure]{justification=centering}
\begin{subfigure}[t]{0.32\textwidth}
\centering
\includegraphics[width=\linewidth]{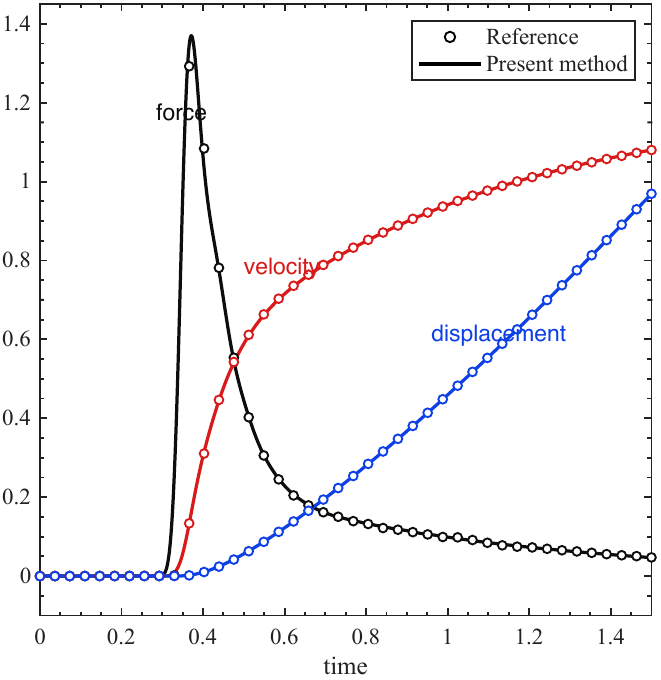}
\caption{$200^2$ mesh.}
\label{fig:shock-cylinder-history-200}
\end{subfigure}
\hfill
\begin{subfigure}[t]{0.32\textwidth}
\centering
\includegraphics[width=\linewidth]{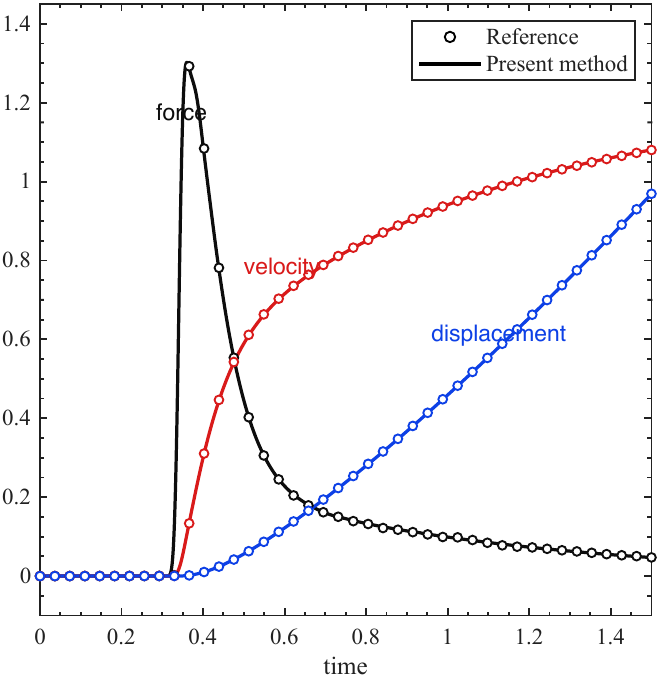}
\caption{$400^2$ mesh.}
\label{fig:shock-cylinder-history-400}
\end{subfigure}
\hfill
\begin{subfigure}[t]{0.32\textwidth}
\centering
\includegraphics[width=\linewidth]{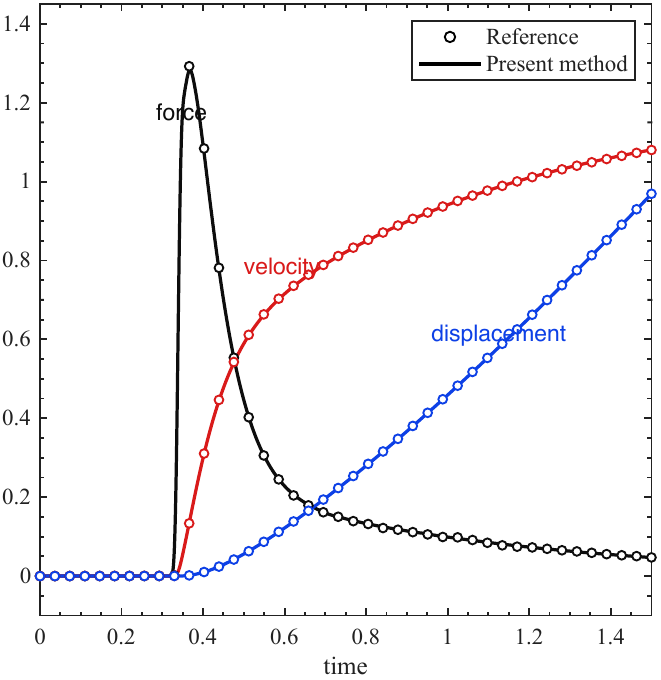}
\caption{$600^2$ mesh.}
\label{fig:shock-cylinder-history-600}
\end{subfigure}
\caption{\textbf{\textit{Shock-driven circular cylinder.}} Computed force,
normalized velocity, and normalized displacement histories compared with
the reference histories of Muralidharan and Menon~\cite{Balaji2018}.}
\label{fig:shock-cylinder-histories}
\end{figure}

Figure~\ref{fig:shock-cylinder-histories} compares the $x$-direction force,
normalized velocity, and normalized displacement on each of the three meshes
with the reference histories extracted from Figure~23 of Muralidharan and
Menon~\cite{Balaji2018}.  All three quantities approach the reference data as
the mesh is refined.  The force is the most sensitive quantity: its
full-history RMS discrepancy decreases from $3.21\times10^{-2}$ on the
$200^2$ mesh to $7.46\times10^{-3}$ on the $600^2$ mesh, while the velocity
and displacement histories are already close on all three meshes.

\subsection{Shock-induced lift-off of a circular cylinder}
\label{sec:cylinder-liftoff}

We next consider the classical cylinder lift-off benchmark, in which a
planar shock strikes a freely moving circular cylinder initially resting on
the lower wall~\cite{Shyue2008,TanShu2011,Wang2020,Cheng2021}.  The
asymmetric reflected pressure field accelerates the cylinder downstream and
away from the wall, providing a quantitative test of two-way coupling under
strong shock loading.

\minorheading{Problem setup}

The computational domain is
\[
 \Omega=[0,1]\times[0,0.2],
\]
and the gas has ratio of specific heats $\gamma=1.4$.  A right-moving Mach-3
shock is initially located at $x=0.08$.  The post-shock state on its left and
the quiescent pre-shock state on its right are
\begin{equation}
 (\rho,u,v,p)_L=(5.40,\,2.2222,\,0,\,10.333),
 \qquad
 (\rho,u,v,p)_R=(1.40,\,0,\,0,\,1.0),
 \label{eq:liftoff-initial-states}
\end{equation}
respectively.  The left boundary maintains the post-shock state, the right
boundary is a supersonic outflow, and the upper and lower boundaries are
reflective slip walls.

The cylinder has radius $R=0.05$ and material density $\rho_b=10.77$ per
unit span.  Hence
\[
 m_b=\rho_b\pi R^2,
 \qquad
 J_b=\frac12m_bR^2.
\]
It starts from rest and evolves according to the unrestricted two-dimensional
Newton--Euler system~\eqref{eq:rigid-2d}, with no external force or torque.
The sharp-interface benchmark places its centre at $(0.15,R)$, so that the
cylinder is tangent to the lower wall.  At finite $\varepsilon$, we instead
use
\begin{equation}
 \bX(0)=\bigl(0.15,\,R+L_\alpha\bigr)^\top,
 \qquad L_\alpha=3.35\varepsilon,
 \label{eq:liftoff-diffuse-centre}
\end{equation}
which retains the complete numerical diffuse layer inside the computational domain
without introducing a pure-fluid gap between the body and the wall.  This
geometry approaches the tangent sharp-interface configuration as
$\varepsilon\to0$.

We use $N=2$, $M=6$, CFL number $0.30$, and the OE operator
with $s=3.5$ and $C=5\times10^{-4}$, together with the Zhang--Shu limiter.  To reduce
the spatial and modelling errors simultaneously, the mesh and diffuse scale
are refined with $\varepsilon/h=1$:
\begin{equation}
 \begin{aligned}
 (N_{e,x},N_{e,y})={}&(800,160),\ (1200,240),\ (1800,360),\ (2700,540),\\
 h=\varepsilon={}&1.25\times10^{-3},\ 8.33\times10^{-4},\
 5.56\times10^{-4},\ 3.70\times10^{-4},
 \end{aligned}
 \label{eq:liftoff-refinement}
\end{equation}
and repeat the sequence for
$\alpha_{\min}\in\{10^{-3},10^{-4}\}$.  Each calculation ends at
$T=0.30085$, before the cylinder reaches the upper wall.  The computed final
centre position is compared with the finest-grid result reported by Wang
et al.~\cite{Wang2020}.  No time step is rejected by the restart procedure
in any run.

\minorheading{Results and discussion}
Table~\ref{tab:liftoff-centre} reports the physical cylinder-centre
coordinates under joint mesh--$\varepsilon$ refinement, together with the
finest-grid result of Wang et al.~\cite{Wang2020} at $t=0.30085$.

\begin{table}[!htb]
 \centering
 \small
 \setlength{\tabcolsep}{5pt}
 \begin{tabular}{c c c c c}
  \toprule
  Case & Mesh & $\varepsilon$ &
  \multicolumn{2}{c}{$t=0.30085$} \\
  \cmidrule(lr){4-5}
   & & & $x_c$ & $y_c$ \\
  \midrule
  \multirow{4}{*}{$\alpha_{\min}=10^{-3}$}
   & $800\times160$  & $1.25\times10^{-3}$ & 0.61957 & 0.13068 \\
   & $1200\times240$ & $8.33\times10^{-4}$ & 0.62204 & 0.13292 \\
   & $1800\times360$ & $5.56\times10^{-4}$ & 0.62393 & 0.13493 \\
   & $2700\times540$ & $3.70\times10^{-4}$ & 0.62541 & 0.13678 \\
  \midrule
  \multirow{4}{*}{$\alpha_{\min}=10^{-4}$}
   & $800\times160$  & $1.25\times10^{-3}$ & 0.61938 & 0.13063 \\
   & $1200\times240$ & $8.33\times10^{-4}$ & 0.62199 & 0.13282 \\
   & $1800\times360$ & $5.56\times10^{-4}$ & 0.62379 & 0.13503 \\
   & $2700\times540$ & $3.70\times10^{-4}$ & 0.62535 & 0.13707 \\
  \midrule
  Wang et al.~\cite{Wang2020}
   & $2500\times500$ & -- & 0.62540 & 0.14180 \\
  \bottomrule
 \end{tabular}
 \caption{\textbf{\textit{Shock-induced lift-off of a circular cylinder.}}
 Cylinder-centre coordinates at $t=0.30085$ under joint
 mesh--$\varepsilon$ refinement for two values of $\alpha_{\min}$.  The Wang
 et al. entry uses the finest grid, $\Delta h=1/2500$, reported in Table~2 of
 Ref.~\cite{Wang2020}.}
 \label{tab:liftoff-centre}
\end{table}

For both values of $\alpha_{\min}$, joint refinement of the mesh and diffuse
scale moves the final centre position progressively closer to the
sharp-interface result of Wang et al.~\cite{Wang2020}, especially in the
horizontal coordinate.  The differences between the two $\alpha_{\min}$
sequences are smaller than the mesh dependence.  On the finest mesh with
$\alpha_{\min}=10^{-4}$, the relative differences from the Wang et al.
position at $t=0.30085$ are $-0.0080\%$ in $x_c$ and $-3.34\%$ in $y_c$.
The vertical position remains appreciably more sensitive and exhibits a more
visible discrepancy from the reference.  This behavior is consistent with
the $L_\alpha$ upward displacement in \eqref{eq:liftoff-diffuse-centre}, which
directly perturbs the narrow body--wall pressure field responsible for
lift-off.

The pressure fields and cylinder trajectory shown below are obtained from the
finest calculation, with $(N_{e,x},N_{e,y})=(2700,540)$,
$\varepsilon=3.70\times10^{-4}$, and $\alpha_{\min}=10^{-4}$.

\begin{figure}[!htb]
\centering
\begin{subfigure}[t]{0.80\textwidth}
\centering
\includegraphics[width=\linewidth]{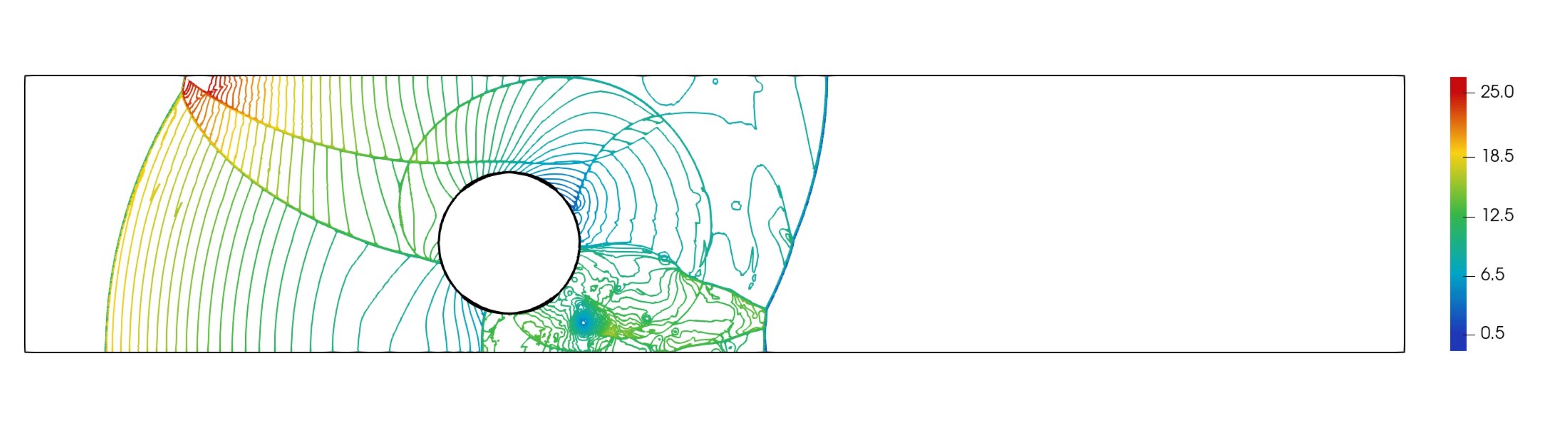}
\caption{Pressure contours at $t=0.1641$.}
\label{fig:liftoff-pressure-t01641}
\end{subfigure}

\medskip
\begin{subfigure}[t]{0.80\textwidth}
\centering
\includegraphics[width=\linewidth]{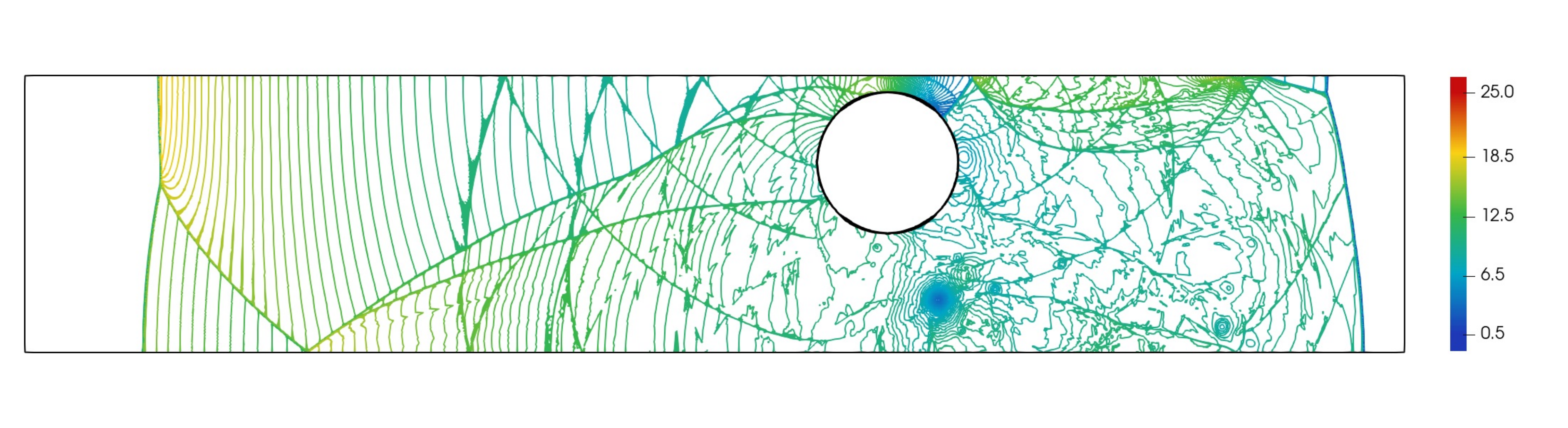}
\caption{Pressure contours at $t=0.30085$.}
\label{fig:liftoff-pressure-t030085}
\end{subfigure}
\caption{\textbf{\textit{Shock-induced lift-off of a circular cylinder.}}
Pressure contours at $t=0.1641$ and $t=0.30085$ using 50 and 90 levels,
respectively, over $0.5\le p\le25$.}
\label{fig:liftoff-pressure-contours}
\end{figure}

Figure~\ref{fig:liftoff-pressure-contours} presents the pressure field at
$t=0.1641$ and $t=0.30085$ using 50 and 90 contour levels, respectively,
over $0.5\le p\le 25$.  These snapshots show the evolution of the incident
and reflected shocks as the cylinder is accelerated downstream and lifted
from the lower wall.

\begin{figure}[!htb]
\centering
\includegraphics[width=0.92\textwidth]{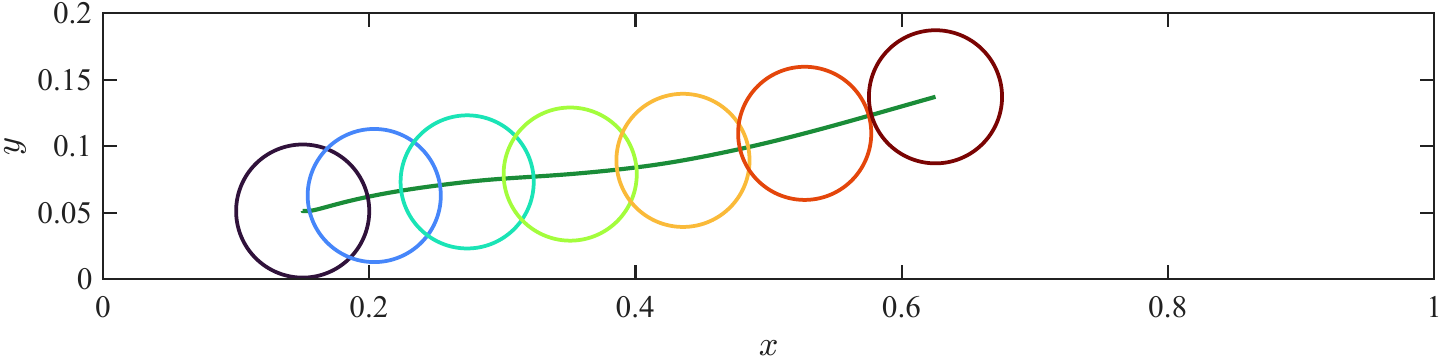}
\caption{\textbf{\textit{Shock-induced lift-off of a circular cylinder.}}
Trajectory of the cylinder centre and cylinder positions at
$t=0$, $0.07293$, $0.11852$, $0.16410$, $0.20968$, $0.25527$, and
$0.30085$.}
\label{fig:liftoff-centre-trajectory}
\end{figure}

Figure~\ref{fig:liftoff-centre-trajectory} superposes the cylinder positions
at seven times on the trajectory of its centre; similar results are shown in
Cheng et al.~\cite{Cheng2021}.  The result shows the
simultaneous downstream acceleration and lift-off caused by the asymmetric
shock loading.  The small initial clearance from the lower wall is the
diffuse-interface displacement prescribed in
\eqref{eq:liftoff-diffuse-centre}.

\subsection{Shock-driven flapping door}
\label{sec:flapping-doors}

Finally, we consider the interaction of a strong shock with a hinged door,
inspired by the flapping-door benchmark of Monasse et
al.~\cite{Monasse2012}.  The door assembly comprises two symmetric leaves
driven by one opening angle and provides a test of large constrained
rotation in the presence of shocks and narrow moving gaps.

\minorheading{Problem setup}

The channel and initial shock position are
\[
 \Omega=[0,1.4]\times[0,0.5],
 \qquad x_s(0)=0.1 .
\]
For $\gamma=1.4$, the post-shock state on the left and the quiescent
pre-shock state on the right are
\begin{equation}
 (\rho,u,v,p)_L=(3.8571,\,2.6294,\,0.0,\,10.333),
 \qquad
 (\rho,u,v,p)_R=(1.0,\,0.0,\,0.0,\,1.0).
 \label{eq:flapping-door-initial-states}
\end{equation}
These states define a right-moving Mach-3 shock.  The left boundary maintains
the post-shock state, the right boundary is transmissive, and the horizontal
boundaries are reflective slip walls.

\begin{figure}[!htb]
\centering
\begin{subfigure}[t]{0.28\textwidth}
\centering
\includegraphics[width=\linewidth]{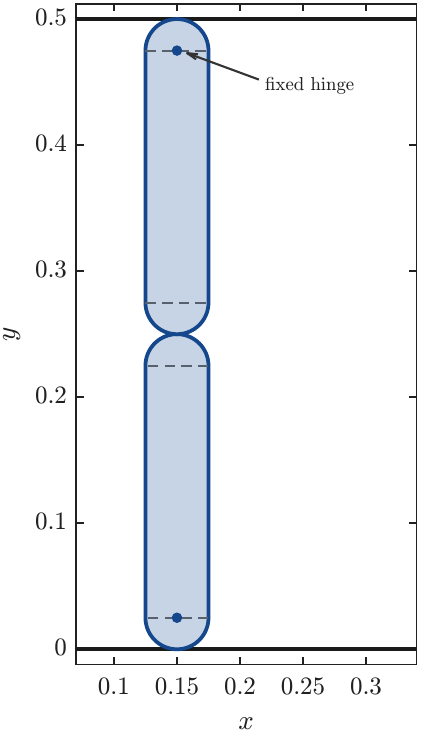}
\caption{Sharp-interface geometry.}
\label{fig:flapping-door-geometry-sharp}
\end{subfigure}
\hspace{0.03\textwidth}
\begin{subfigure}[t]{0.28\textwidth}
\centering
\includegraphics[width=\linewidth]{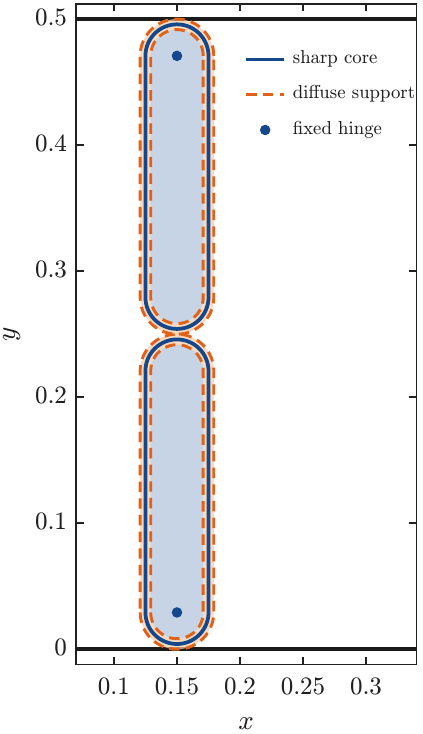}
\caption{Diffuse-interface geometry.}
\label{fig:flapping-door-geometry-diffuse}
\end{subfigure}
\caption{\textbf{\textit{Shock-driven flapping door.}} Sharp- and
diffuse-interface constructions of the initially closed door.  The blue
points mark the fixed hinge centres about which the two leaves rotate.}
\label{fig:flapping-door-geometry}
\end{figure}

\begin{samepage}
We consider one door assembly formed by two symmetric leaves.  We first
describe its sharp-interface geometry.  The channel height is $H_c=0.5$, the
door is centred at $x_h=0.15$, and its geometry is determined by
\begin{equation}
 \boldsymbol h_-=(x_h,r_d),\qquad
 \boldsymbol h_+=(x_h,H_c-r_d),\qquad
 L_d=\frac{H_c}{2}-2r_d=0.2,\qquad
 r_d=0.025.
 \label{eq:flapping-door-sharp-parameters}
\end{equation}
Here $\boldsymbol h_-$ and $\boldsymbol h_+$ are the lower
and upper hinge centres, $L_d$ is the centreline length of each
leaf, and $r_d$ is its radius.  Each leaf is the capsule formed by a
rectangle of length $L_d$ and width $2r_d$, closed by two
semicircles of radius $r_d$.  Initially, the lower centreline joins
$\boldsymbol h_-$ to
$\boldsymbol h_-+(0,L_d)$, and the upper centreline joins
$\boldsymbol h_+$ to
$\boldsymbol h_+-(0,L_d)$.  Hence the two leaves are
tangent to the channel walls and meet at the channel centre.
Figure~\ref{fig:flapping-door-geometry-sharp} shows this sharp-interface
construction; the dashed diameters separate each rectangle from its two
semicircular caps.
\end{samepage}

We now modify the sharp-interface geometry above into a diffuse-interface
version suitable for the simulation.  The construction follows one simple
principle: at the walls and the channel centre, the complete numerical diffuse layer
of the modified door should occupy exactly the space occupied by the closed
sharp-interface door above.  Therefore, the sharp core used to generate the
diffuse profile is pulled inward by one diffuse half-width
$L_\alpha=3.35\varepsilon$.  More precisely, we set
\begin{equation}
 \begin{aligned}
  w_\varepsilon&=L_\alpha,\\
  \boldsymbol h_-^\varepsilon
    &=\boldsymbol h_-+(0,w_\varepsilon),\\
  \boldsymbol h_+^\varepsilon
    &=\boldsymbol h_+-(0,w_\varepsilon),\\
  L_d^\varepsilon&=L_d-2w_\varepsilon,
  \qquad r_d^\varepsilon=r_d .
 \end{aligned}
 \label{eq:flapping-door-diffuse-geometry}
\end{equation}
The computational sharp core is obtained by using
$\boldsymbol h_\pm^\varepsilon$, $L_d^\varepsilon$, and
$r_d^\varepsilon$ in exactly the same capsule construction as above.
Initially, this core is separated from each wall by $w_\varepsilon$ and its
two tips by $2w_\varepsilon$.  After the diffuse layers are added, their
outer edges reach the walls and the channel centre, respectively, without
leaving a resolved channel of saturated $\alpha=1$ fluid, as illustrated in
Figure~\ref{fig:flapping-door-geometry-diffuse}.

We next describe the door motion.  In the sharp-interface geometry, the
wall-side semicircle centres $\boldsymbol h_-$ and
$\boldsymbol h_+$, marked by the blue points in
Figure~\ref{fig:flapping-door-geometry}, are the fixed rotation centres.  If
$\theta$ is the opening angle, the centres of the two moving semicircles
follow circular arcs of radius $L_d$:
\begin{equation}
 \begin{aligned}
 \boldsymbol t_-(\theta)
  &=\boldsymbol h_-
    +L_d(\sin\theta,\cos\theta),\\
 \boldsymbol t_+(\theta)
  &=\boldsymbol h_+
    +L_d(\sin\theta,-\cos\theta).
 \end{aligned}
 \label{eq:flapping-door-sharp-motion}
\end{equation}
The lower leaf therefore rotates clockwise and the upper leaf
counter-clockwise, so both open downstream while retaining their capsule
shape.  The computational sharp core follows the same rotations, with
\begin{equation}
 \boldsymbol t_-^\varepsilon(\theta)
  =\boldsymbol h_-^\varepsilon
   +L_d^\varepsilon(\sin\theta,\cos\theta),\qquad
 \boldsymbol t_+^\varepsilon(\theta)
  =\boldsymbol h_+^\varepsilon
   +L_d^\varepsilon(\sin\theta,-\cos\theta).
 \label{eq:flapping-door-diffuse-motion}
\end{equation}
Let $d_{\rm door}(\bx,t)$ be the signed Euclidean distance to the boundary of
the union of these two moving core capsules, taken negative inside the door
and positive outside.  The diffuse door is
\begin{equation}
 \alpha(\bx,t)=\alpha_{\min}+(1-\alpha_{\min})
 \mathcal H_\varepsilon\bigl(d_{\rm door}(\bx,t)\bigr).
 \label{eq:flapping-door-alpha}
\end{equation}
As $\varepsilon\to0$,
$\boldsymbol h_\pm^\varepsilon\to\boldsymbol h_\pm$ and
$L_d^\varepsilon\to L_d$, so the original
sharp-interface geometry and motion are recovered.

This assembly is the one-coordinate constrained case of
\ref{app:multiple-rigid-bodies}, with $q_1=\theta$: its unit shape field
rotates the lower and upper leaves about $\boldsymbol h_-^\varepsilon$ and
$\boldsymbol h_+^\varepsilon$ with opposite signs.  The corresponding
generalized load $Q_{h,1}$ in~\eqref{eq:multi-generalized-load-h} is denoted by
$T_h$.  The door equation is
\begin{equation}
 \dot\theta=\omega,
 \qquad
 J_d\dot\omega
 =T_h-\frac{k_\theta}{\theta_\times^2}\theta^3
       -c_\theta\omega,
 \label{eq:flapping-door-motion}
\end{equation}
where the combined hinge inertia is $J_d=2\rho_bJ_{\rm leaf}$ and the polar
moment of one $\varepsilon$-shortened capsule about its hinge-side cap centre is
\begin{equation}
 J_{\rm leaf}
 =\frac{2r_d(L_d^\varepsilon)^3}{3}
  +2r_d^3L_d^\varepsilon
  +\frac{\pi r_d^4}{2}
  +\frac{\pi r_d^2(L_d^\varepsilon)^2}{2}.
 \label{eq:flapping-door-inertia}
\end{equation}
The damping and cubic restoring torques prevent the leaves from striking the
channel walls.  We use
\begin{equation}
 \rho_b=5.0,
 \qquad J_d=1.5993\times10^{-3},
 \qquad k_\theta=0.1,
 \qquad c_\theta=1.2\times10^{-3},
 \qquad \theta_\times=\frac{\pi}{3},
 \label{eq:flapping-door-structural-parameters}
\end{equation}
with $\theta(0)=\omega(0)=0$.

The calculations use a uniform $1120\times400$ mesh, $N=2$, $M=6$,
$\varepsilon/h=1$, $\alpha_{\min}=10^{-3}$, and CFL number $0.4$.  The
OE operator uses $s=2$ and $C=10^{-3}$, and the Zhang--Shu limiter is
enabled.  The calculation is evolved to $T=0.35$.  The restart procedure
rejects seven steps, each of which is repeated with a halved time step.

\begin{figure}[!htb]
\centering
\includegraphics[width=0.52\textwidth]{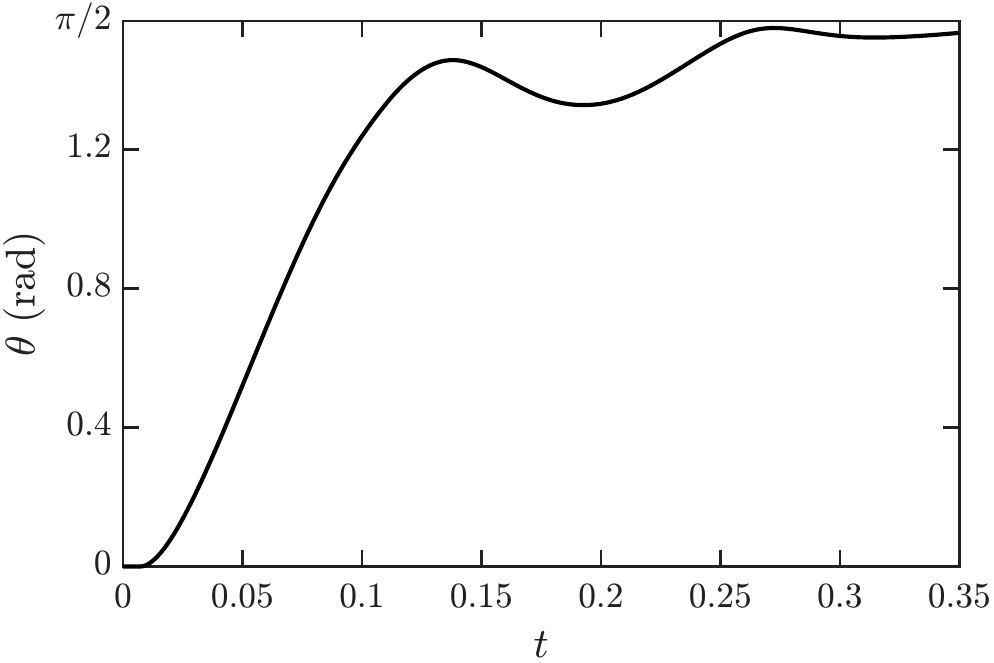}
\caption{\textbf{\textit{Shock-driven flapping door.}} Time evolution of
the common opening angle of the two leaves.}
\label{fig:flapping-door-rotation-history}
\end{figure}

\minorheading{Results and discussion}
Figure~\ref{fig:flapping-door-rotation-history} shows the opening-angle
history.  The shock first accelerates the leaves rapidly, after which the
aerodynamic loading and nonlinear hinge resistance produce a visible rebound.
The subsequent oscillation is damped and the door remains below the fully open
position throughout the calculation.

\begin{figure}[!p]
\centering
\captionsetup[subfigure]{skip=0pt}
\begin{subfigure}[t]{0.70\textwidth}
\centering
\includegraphics[width=\linewidth]{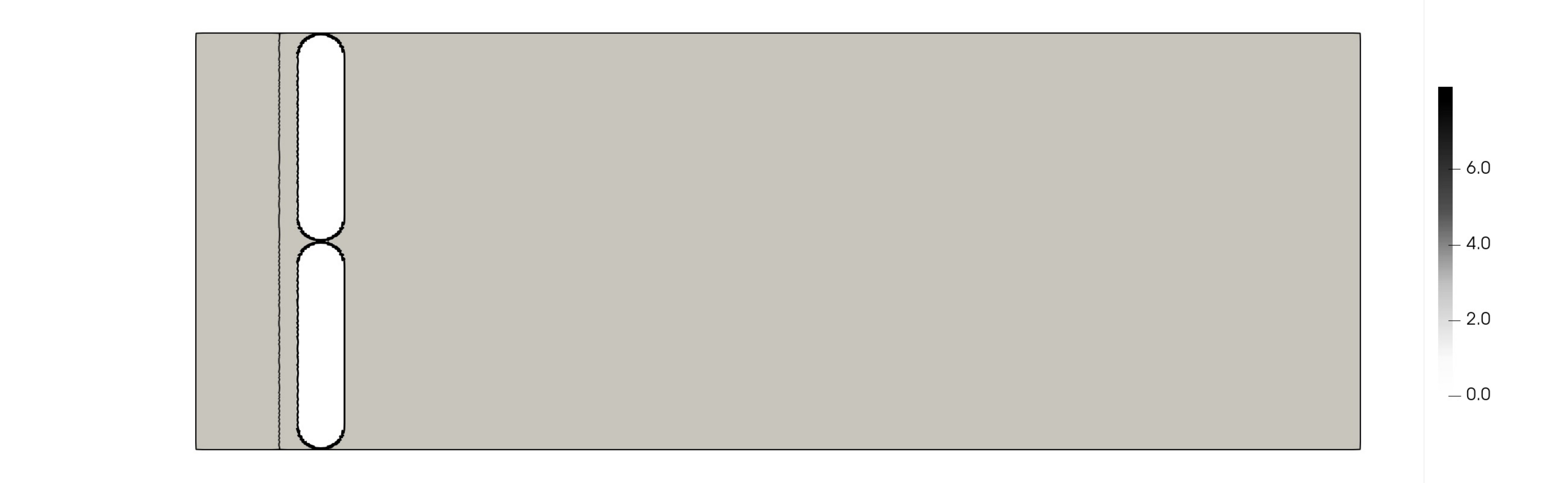}
\caption{$t=0$.}
\label{fig:flapping-door-schlieren-t000}
\end{subfigure}\par\nointerlineskip
\begin{subfigure}[t]{0.70\textwidth}
\centering
\includegraphics[width=\linewidth]{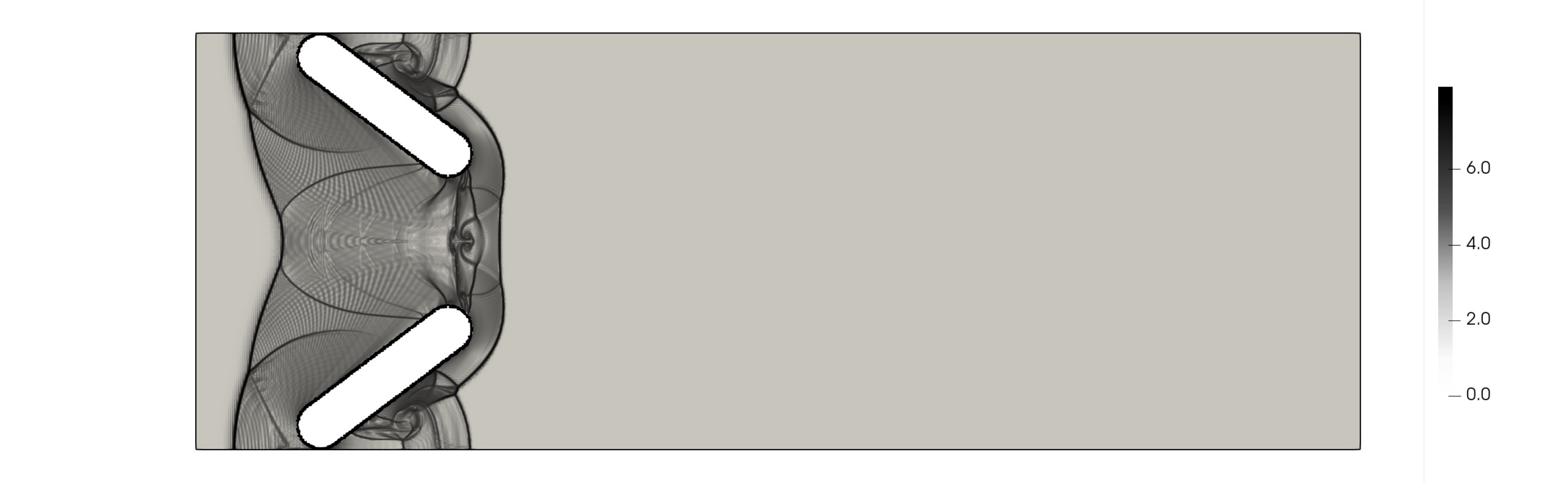}
\caption{$t=0.075$.}
\label{fig:flapping-door-schlieren-t0075}
\end{subfigure}\par\nointerlineskip
\begin{subfigure}[t]{0.70\textwidth}
\centering
\includegraphics[width=\linewidth]{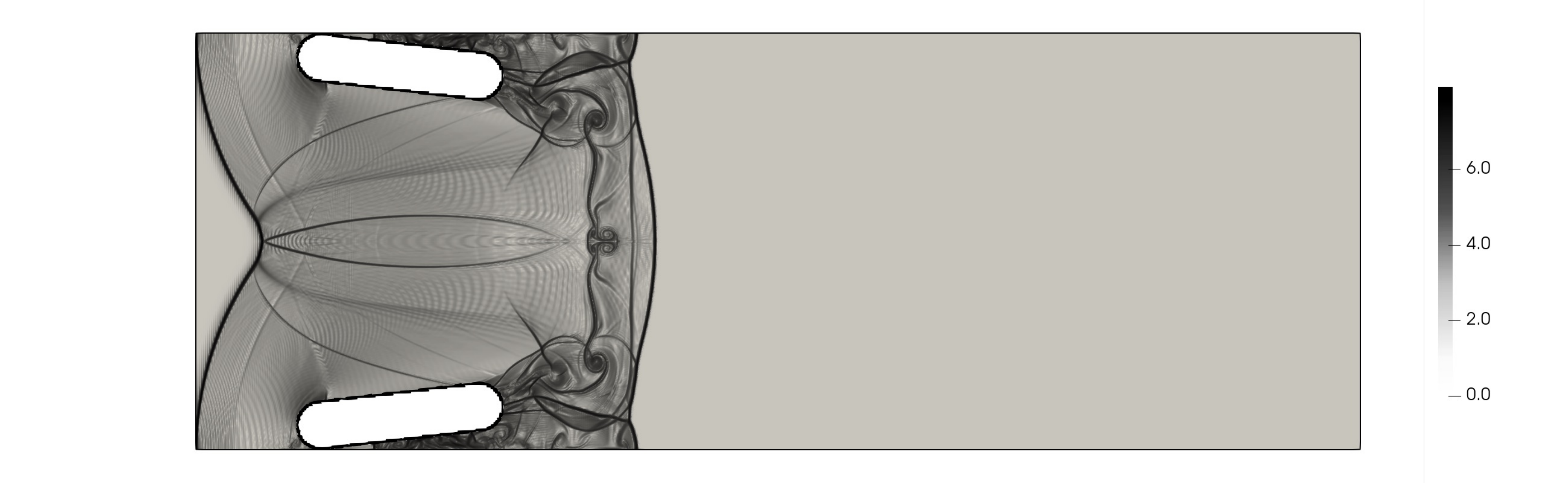}
\caption{$t=0.135$.}
\label{fig:flapping-door-schlieren-t0135}
\end{subfigure}\par\nointerlineskip
\begin{subfigure}[t]{0.70\textwidth}
\centering
\includegraphics[width=\linewidth]{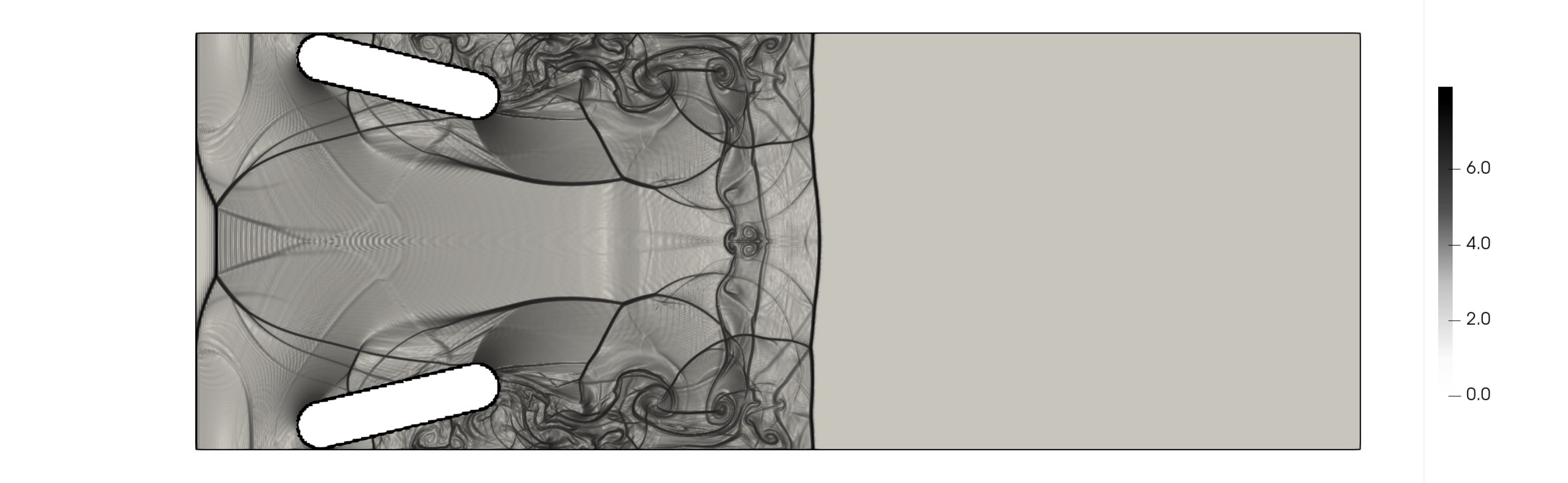}
\caption{$t=0.195$.}
\label{fig:flapping-door-schlieren-t0195}
\end{subfigure}\par\nointerlineskip
\begin{subfigure}[t]{0.70\textwidth}
\centering
\includegraphics[width=\linewidth]{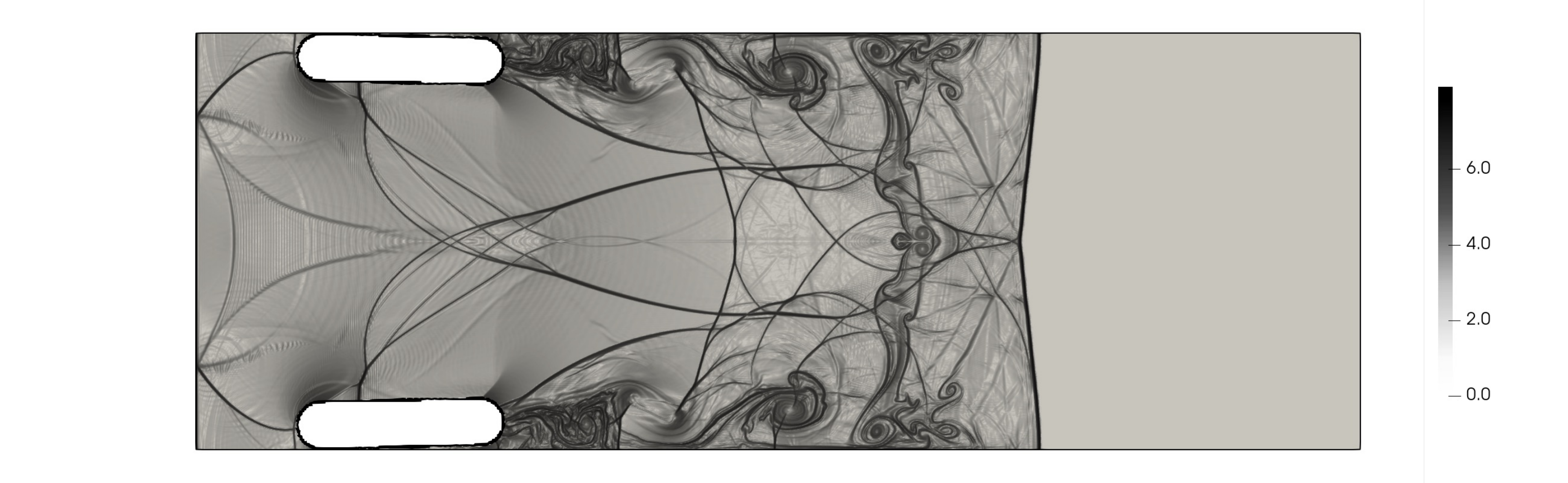}
\caption{$t=0.270$.}
\label{fig:flapping-door-schlieren-t0270}
\end{subfigure}\par\nointerlineskip
\begin{subfigure}[t]{0.70\textwidth}
\centering
\includegraphics[width=\linewidth]{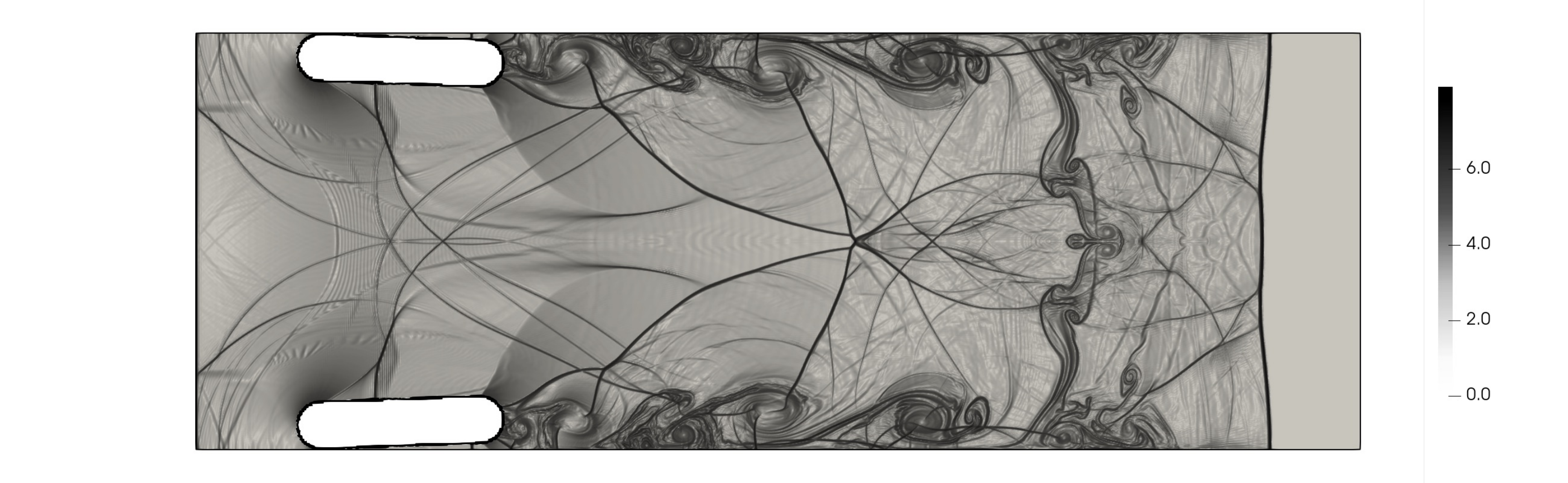}
\caption{$t=0.350$.}
\label{fig:flapping-door-schlieren-t0350}
\end{subfigure}
\caption{\textbf{\textit{Shock-driven flapping door.}} Pure-fluid density
Schlieren fields during the opening and rebound of the door.}
\label{fig:flapping-door-schlieren}
\end{figure}

Figure~\ref{fig:flapping-door-schlieren} presents six pure-fluid density
Schlieren snapshots of the opening, rebound, and downstream wake.

\clearpage

% =====================================================================
\section{Concluding remarks}
\label{sec:conclusion}

We have presented a new diffuse-interface formulation for two-way coupling
between compressible inviscid flow and moving rigid bodies.  Its central
ingredient is the analytic reconstruction of the volume fraction from the
instantaneous rigid configuration.  The complete problem can therefore be
solved on a fixed Cartesian mesh using one hyperbolic fluid system over the
entire domain together with finite-dimensional rigid-body equations, while
the rigid shape and prescribed interface thickness remain unaffected by
numerical diffusion.  The interface thickness $\varepsilon$ and residual
volume fraction $\alpha_{\min}$ enter as two independent modelling parameters.

The weighted equations were discretized by a high-order nodal DGSEM using
higher-order quadrature for the weighted moments throughout the mesh and
element-dependent SBP quadrature for the residuals.  Compatible SBP volume and boundary operators
were used for the geometric pressure source, and the same pressure functional
defined the equal-and-opposite rigid loading.  The resulting method conserves
$\alpha$-weighted fluid mass and coupled linear momentum, conserves coupled
energy semi-discretely, is positivity preserving and
exactly well balanced for the uniform stationary state, and provides
quantitative control of the free-stream error.  The $\alpha$-weighted OE and
Zhang--Shu limiters improve robustness while preserving the evolved weighted
cell moments.

The numerical experiments examined the principal modelling and discretization
errors.  The interface-resolution study supported the conservative baseline
$\varepsilon/h\ge0.5$ and $M-N\ge4$ for $N=2,3$ and the present profile; the
smooth moving-cylinder test demonstrated high-order spatial accuracy; and the
acoustic-scattering test showed modelling-convergence rates between two and
three in $\varepsilon$ and approximately one in $\alpha_{\min}$.  The uniform
stationary state was preserved to roundoff, while the translating free-stream
error reached a resolution-dependent numerical floor.  The shock-driven
cylinder, cylinder lift-off, and flapping-door calculations demonstrated
robust two-way coupling under strong shocks, large rigid motion, and
constrained rotation, with quantitative cylinder histories compared against
published sharp-interface data.

Future work will address a compatible entropy-stable discretization, viscous
flow, deformable solids, contact and collision between multiple solids, and a
more complete analysis of PDE-level model convergence.

% =====================================================================

\appendix

\section{Evaluation of the signed-distance functions}
\label{app:signed-distance-evaluation}

For the single rigid body $B(t)$, the signed Euclidean distance used in
\eqref{eq:alpha-def} is
\begin{equation}
 d(\bx,t)=
 \begin{cases}
  -\displaystyle\min_{\by\in\partial B(t)}\|\bx-\by\|,
       & \bx\in B(t),\\[1mm]
  \displaystyle\min_{\by\in\partial B(t)}\|\bx-\by\|,
       & \bx\notin B(t).
 \end{cases}
 \label{eq:signed-distance-definition}
\end{equation}
If $\bx\notin\partial B(t)$ and the closest boundary point
$\boldsymbol\pi(\bx,t)$ is unique, then
\begin{equation}
 \nabla d(\bx,t)
 =\sigma(\bx,t)
 \frac{\bx-\boldsymbol\pi(\bx,t)}
      {\|\bx-\boldsymbol\pi(\bx,t)\|},
 \qquad
 \sigma=
 \begin{cases}-1,&\bx\in B(t),\\1,&\bx\notin B(t).
 \end{cases}
 \label{eq:signed-distance-gradient}
\end{equation}
The required distances and gradients are evaluated directly at the geometric
probes and quadrature points, without solving an auxiliary level-set or
Eikonal equation.  For the geometries used here:

\begin{itemize}
 \item \textbf{Circle.}
 For a circle of radius $R_b$ and centre $\bX(t)$,
 \begin{equation}
  d(\bx,t)=\|\bx-\bX(t)\|-R_b,
  \qquad
  \nabla d=\frac{\bx-\bX(t)}{\|\bx-\bX(t)\|}.
  \label{eq:circle-signed-distance}
 \end{equation}

\begin{comment}
 \item \textbf{Ellipse.}
 Let $\by=\bR(t)^\top(\bx-\bX(t))$ and let $a$ and $b$ be the
 body-frame semi-axes.  By symmetry, set
 $\boldsymbol p=(|y_1|,|y_2|)^\top$ and parameterize the first-quadrant boundary by
 $\boldsymbol q(\varphi)=(a\cos\varphi,b\sin\varphi)^\top$,
 $0\le\varphi\le\pi/2$.  The diffuse half-width is chosen below the
 geometric reach of the ellipse, so the closest point is unique throughout
 the active layer.  It satisfies
 \begin{equation}
  (b^2-a^2)\sin\varphi\cos\varphi
  +a p_1\sin\varphi-b p_2\cos\varphi=0.
  \label{eq:ellipse-closest-point}
 \end{equation}
 The scalar equation is solved by a Newton iteration,
 after which the coordinate signs are restored.  With
 \begin{equation*}
  \sigma=
  \begin{cases}
   -1,&y_1^2/a^2+y_2^2/b^2<1,\\
    1,&y_1^2/a^2+y_2^2/b^2\ge1,
  \end{cases}
 \end{equation*}
 the distance and body-frame gradient are
 \begin{equation}
  d=\sigma\|\by-\boldsymbol q\|,
  \qquad
  \nabla_{\by}d=\sigma
  \frac{\by-\boldsymbol q}{\|\by-\boldsymbol q\|},
  \qquad
  \nabla_{\bx}d=\bR(t)\nabla_{\by}d.
  \label{eq:ellipse-signed-distance}
 \end{equation}
 On the boundary, the normalized vector
 $(q_1/a^2,q_2/b^2)^\top$ supplies the outward normal.
 The implicit ellipse function above determines only the sign; it is not
 used as a substitute for the Euclidean distance.
\end{comment}

 \item \textbf{Hinged door.}
 Each door leaf is a capsule of radius $r_d$ whose centreline joins the fixed
 hinge $\boldsymbol h$ to the moving tip $\boldsymbol t(\theta)$.  Define
 \begin{equation}
  \tau(\bx)=\operatorname{clip}\!\left(
  \frac{(\bx-\boldsymbol h)\cdot
  (\boldsymbol t-\boldsymbol h)}
  {\|\boldsymbol t-\boldsymbol h\|^2},0,1\right),
  \qquad
  \bc(\bx)=\boldsymbol h+
  \tau(\bx)(\boldsymbol t-\boldsymbol h).
  \label{eq:door-centreline-projection}
 \end{equation}
 Its signed distance and gradient are
 \begin{equation}
  d_{\rm leaf}(\bx,t)=\|\bx-\bc(\bx)\|-r_d,
  \qquad
  \nabla d_{\rm leaf}
  =\frac{\bx-\bc(\bx)}{\|\bx-\bc(\bx)\|}.
  \label{eq:door-signed-distance}
 \end{equation}
 For the symmetric two-leaf door in Section~\ref{sec:flapping-doors}, the
 lower and upper tips are those in
 \eqref{eq:flapping-door-diffuse-motion}, and
 $d_{\rm door}=\min(d_-,d_+)$.  The same formulas are applied to the
 computational sharp-core parameters defined in
 \eqref{eq:flapping-door-diffuse-geometry}.
\end{itemize}

At medial-axis points the closest boundary point is not unique and the
signed distance is only Lipschitz continuous.  These sets have zero measure;
the gradient identities are therefore understood almost everywhere, as in
Remark~\ref{rem:regularity}.

\section{Extension to multiple rigid bodies}
\label{app:multiple-rigid-bodies}

The single-body formulation extends to a finite collection of rigid bodies
provided that they do not collide or overlap on the time interval of
interest.  Let $B_{r,0}$ be the reference shape of body $r$,
$r=1,\ldots,N_b$, and write
\begin{equation}
 B_r(t)=\bX_r(t)+\bR_r(t)B_{r,0},
 \qquad
 d_r(\bx,t)=d_{r,0}\!\left(
 \bR_r(t)^\top(\bx-\bX_r(t))\right).
 \label{eq:multi-component-geometry}
\end{equation}
We assume $\overline{B_r(t)}\cap\overline{B_s(t)}=\varnothing$ for
$r\ne s$.  Their union, signed distance, and single volume fraction are
\begin{equation}
 B(t)=\bigcup_{r=1}^{N_b}B_r(t),
 \qquad
 d(\bx,t)=\min_{1\le r\le N_b}d_r(\bx,t),
 \qquad
 \alpha(\bx,t)=\alpha_{\min}+(1-\alpha_{\min})
 \mathcal H_\varepsilon(d(\bx,t)).
 \label{eq:multi-alpha}
\end{equation}
Thus the number of bodies does not increase the number of volume-fraction
fields.  The union distance is Lipschitz and is differentiable almost
everywhere; equal-distance sets between two components are interpreted in
this sense.  We further require that no mesh element meet the active diffuse
layers of two distinct bodies.  Every interface element is then associated
with a unique body, and the corresponding unit shape-velocity fields are
affine on that element, as required by the well-balancedness proof of
Section~\ref{sec:properties}.

Let $\boldsymbol q=(q_1,\ldots,q_m)^\top$ collect either all independent
rigid degrees of freedom or a reduced set satisfying prescribed kinematic
constraints.  If
$\boldsymbol\chi_r(\widehat\bx;\boldsymbol q)$ maps a material point of body
$r$ to its current position, define its unit shape-velocity field by
\begin{equation}
 \bw_{j,r}\bigl(\boldsymbol\chi_r(\widehat\bx;\boldsymbol q);
                  \boldsymbol q\bigr)
 :=\frac{\partial\boldsymbol\chi_r}{\partial q_j}
     (\widehat\bx;\boldsymbol q).
 \label{eq:multi-shape-velocity}
\end{equation}
At a point whose closest boundary belongs to body $r$, set
$\bw_j=\bw_{j,r}$.  Then, almost everywhere,
\begin{equation}
 \frac{\partial\alpha}{\partial q_j}
 =-\bw_j\cdot\nabla\alpha,
 \qquad
 \partial_t\alpha
 =\sum_{j=1}^m\dot q_j\frac{\partial\alpha}{\partial q_j}.
 \label{eq:multi-alpha-chain-rule}
\end{equation}
Locally in each active layer, $\vs=\sum_j\dot q_j\bw_j$ and
$\partial_t\alpha+\vs\cdot\nabla\alpha=0$.

The fluid equations retain the mass and momentum equations in
\eqref{eq:fluid}, while it is convenient to write the energy source directly
through the analytic geometry rate:
\begin{equation}
\begin{aligned}
 \partial_t(\alpha\rho)+\nabla\cdot(\alpha\rho\bu)&=0,\\
 \partial_t(\alpha\bmm)
 +\nabla\cdot(\alpha\bmm\otimes\bu+\alpha p\bId)
 &=p\nabla\alpha,\\
 \partial_t(\alpha\mathcal E)
 +\nabla\cdot\bigl(\alpha(\mathcal E+p)\bu\bigr)
 &=-p\,\partial_t\alpha.
\end{aligned}
\label{eq:multi-fluid}
\end{equation}
Equation~\eqref{eq:multi-alpha-chain-rule} shows that the last source is
$p\vs\cdot\nabla\alpha$ locally and therefore recovers~\eqref{eq:fluid} for
one body.

The pressure load conjugate to $q_j$ is
\begin{equation}
 Q_{f,j}
 :=\int_\Omega p\,\frac{\partial\alpha}{\partial q_j}\dd\bx
 =-\int_\Omega p\,\bw_j\cdot\nabla\alpha\dd\bx,
 \qquad j=1,\ldots,m .
 \label{eq:multi-generalized-load}
\end{equation}
For independent bodies in two dimensions, one may take
$\boldsymbol q=(\bX_1,\theta_1,\ldots,\bX_{N_b},\theta_{N_b})$; the entries of
$\boldsymbol Q_f$ are then their individual forces and torques.  Constraints
are incorporated by expressing these configurations through fewer
coordinates.  With rigid kinetic energy
$K_b(\boldsymbol q,\dot{\boldsymbol q})$, the mechanical equations may be
written as
\begin{equation}
 \frac{\dd}{\dd t}\frac{\partial K_b}{\partial\dot q_j}
 -\frac{\partial K_b}{\partial q_j}
 =Q_{f,j}+Q_{{\rm ext},j},
 \qquad j=1,\ldots,m,
 \label{eq:multi-rigid-dynamics}
\end{equation}
which recovers one Newton--Euler system per body when all coordinates are
independent.  Hinge springs, dampers, gravity, and other applied loads enter
through $Q_{{\rm ext},j}$.  Ideal constraint reactions do no work on the
reduced coordinates and therefore do not appear explicitly.  From
\eqref{eq:multi-alpha-chain-rule} and
\eqref{eq:multi-generalized-load},
\begin{equation}
 -\int_\Omega p\,\partial_t\alpha\dd\bx
 =-\sum_{j=1}^m\dot q_jQ_{f,j},
 \label{eq:multi-power-duality}
\end{equation}
so the fluid geometric source and rigid pressure loading exchange equal and
opposite power.

The DG extension uses the same geometric functional as the single-body
scheme.  Define
\begin{equation}
 Q_{h,j}:=-\sum_{K\in\mathcal T_h}\mathscr L_K(\bw_j;1),
 \qquad
 \mathbf R_{K,\mathcal E}^{\rm src}
 :=\sum_{j=1}^m\dot q_j\boldsymbol\ell_K(\bw_j).
 \label{eq:multi-generalized-load-h}
\end{equation}
Linearity of~\eqref{eq:Gw} gives the discrete counterpart of
\eqref{eq:multi-power-duality}.  Moreover, Lemma~\ref{lem:bulk-source-vanishing}
applies to every $\bw_j$, and the positivity and stationary well-balanced
arguments extend body by body.  With independent free bodies and no external
loads, the conservation theorem holds after replacing $m_b\bV$ and
$K_{\rm rb}$ by the sums of the individual rigid momenta and kinetic energies;
imposed supports and applied loads contribute the corresponding external
terms.  A common translating free stream is covered when all bodies share the
same translational velocity and none rotates.

\section{Sharp reference for the acoustic-cylinder test}
\label{app:acoustic-sharp-reference}

We summarize the reference used in
Section~\ref{sec:acoustic-modelling-convergence}.  Let the origin of polar
coordinates \((r,\vartheta)\) be the cylinder centre and set
\(D=X_{b,1}-x_c\).  Under the Fourier convention
\begin{equation}
 f(x)=\frac{1}{2\pi}\int_{-\infty}^{\infty}
 \widehat f(k)e^{\mathrm i kx}\,\dd k,
 \label{eq:acoustic-fourier-convention}
\end{equation}
the transform of the dimensional pulse profile
\(g((x-x_c)/\sigma)\) in~\eqref{eq:acoustic-ricker-pressure} is
\begin{equation}
 \widehat g_\sigma(k)
 =\frac{\sqrt{\pi}}{2}\sigma^3k^2
   \exp\!\left[-\frac{(k\sigma)^2}{4}\right].
 \label{eq:ricker-fourier-transform}
\end{equation}
For \(k>0\), define
\begin{equation}
 \Psi_k(r,\vartheta)
 =e^{\mathrm i kr\cos\vartheta}
 -\sum_{n=0}^{\infty}\eta_n\mathrm i^n
 \frac{J_n'(kR)}{H_n^{(1)\prime}(kR)}
 H_n^{(1)}(kr)\cos(n\vartheta),
 \qquad
 \eta_0=1,\quad \eta_n=2\;(n\ge1).
 \label{eq:acoustic-cylinder-transfer-function}
\end{equation}
The first term is the incident plane-wave component and the sum is its
outgoing scattered field.  The coefficient of each outgoing Hankel mode is
obtained by imposing \(\partial_r\Psi_k(R,\vartheta)=0\).  The time-domain
sharp pressure is then
\begin{equation}
 p^\sharp(r,\vartheta,t)-p_0
 =\frac{A}{\pi}\operatorname{Re}
 \int_0^\infty \widehat g_\sigma(k)
 e^{\mathrm i k(D-c_0t)}\Psi_k(r,\vartheta)\,\dd k.
 \label{eq:acoustic-sharp-pressure-series}
\end{equation}
This representation satisfies the linear acoustic equations in the exterior,
the sound-hard condition on the circle, and the outgoing radiation condition.
The corresponding density is
\begin{equation}
 \rho^\sharp=\rho_0+\frac{p^\sharp-p_0}{c_0^2}.
 \label{eq:acoustic-sharp-density}
\end{equation}

The sharp resultant is evaluated directly from the boundary pressure,
\begin{equation}
 F_x^\sharp(t)
 =-R\int_0^{2\pi}p^\sharp(R,\vartheta,t)
 \cos\vartheta\,\dd\vartheta,
 \qquad F_y^\sharp(t)=0.
 \label{eq:acoustic-sharp-force}
\end{equation}
Orthogonality leaves only the \(n=1\) mode in
\eqref{eq:acoustic-sharp-force}.  Consequently the force history is obtained
from the same one-dimensional \(k\)-quadrature as
\eqref{eq:acoustic-sharp-pressure-series}, without numerical differentiation
or surface interpolation.

\section{Rigid-interface sweep restriction}
\label{app:rigid-sweep}

For a material point on the rigid boundary,
$\bx_\Gamma=\bX+\bR\br$ with $\|\br\|\le R_{\max}$, rigid kinematics gives
\[
 \|\dot\bx_\Gamma\|\le
 \|\bV\|+|\omega|R_{\max}=V_\Gamma .
\]
In two dimensions, the corresponding stage-local acceleration estimate is
\[
 \|\ddot\bx_\Gamma\|\lesssim
 \|\dot{\bV}\|+|\dot\omega|R_{\max}
 +|\omega|^2R_{\max}=A_\Gamma .
\]
Freezing these estimates over one step bounds the swept distance by
$V_\Gamma\Delta t+\tfrac12A_\Gamma\Delta t^2$.  Requiring this quantity to
be no larger than $L_\Gamma=\nu_{\rm rb}h_\Gamma$ and solving the quadratic
inequality gives~\eqref{eq:rigid-sweep-bound}.  This restriction prevents the
analytic interface from crossing several cells before the geometry and
element classification are updated.  It is a geometric-resolution safeguard,
not a positivity condition or a stability theorem.

\section{Proof of the positivity theorem}
\label{app:pp-proof}

We use the following standard Lax--Friedrichs admissibility lemma
\cite{ZhangShu2010,Zhang2017NS,YangFuAMR2026} without proof.

\begin{lemma}[Lax--Friedrichs admissibility]
\label{lem:lf-admissibility}
Let $\bU\in\mathcal G$, let $\bn$ be a unit vector, and let
$\lambda\ge |\bu\cdot\bn|+a$, where $a$ is the sound speed.  Then
\begin{equation}
 \bU\pm\frac{\Feul(\bU)\cdot\bn}{\lambda}\in\mathcal G.
 \label{eq:lf-admissibility}
\end{equation}
Consequently, if $\bU^-,\bU^+\in\mathcal G$ and $\lambda$ bounds both
one-sided wave speeds, the local LF flux satisfies
\begin{equation}
 \bU^- -\frac{\Feul^*(\bU^-,\bU^+;\bn)}{\lambda}
 =\frac12\left(\bU^--\frac{\Feul(\bU^-)\cdot\bn}{\lambda}\right)
 +\frac12\left(\bU^+-\frac{\Feul(\bU^+)\cdot\bn}{\lambda}\right)
 \in\mathcal G .
 \label{eq:lf-flux-admissibility}
\end{equation}
\end{lemma}

\begin{proof}[Proof of Theorem~\ref{thm:pp}]
Taking the test function equal to one in the semi-discrete scheme eliminates
the volume term and gives the Forward--Euler update
\begin{equation}
 \bZ_K^{\rm FE}
 =\bZ_K+\Delta t\left(
 \sum_{f\subset\partial K}\bR_{K,f}^{\rm face}+\bS_K\right).
 \label{eq:appendix-fe-average-update}
\end{equation}
The key is to rewrite~\eqref{eq:appendix-fe-average-update} as a convex
combination of separately admissible updates.  Set
\[
 c_f=\frac{\Delta t}{\tau_{K,f}},\qquad
 c_{\rm src}=\frac{\Delta t}{\tau_{K,{\rm src}}},\qquad
 c_{\rm rem}=1-\sum_{f\subset\partial K}c_f-c_{\rm src}.
\]
Then
\begin{equation}
 \bZ_K^{\rm FE}=c_{\rm rem}\bZ_K
 +\sum_{f\subset\partial K}c_f
 \left(\bZ_K+\tau_{K,f}\bR_{K,f}^{\rm face}\right)
 +c_{\rm src}
 \left(\bZ_K+\tau_{K,{\rm src}}\bS_K\right).
 \label{eq:appendix-full-convex-combination}
\end{equation}
If $\tau_{K,{\rm src}}=+\infty$, it may be replaced in this decomposition by
any sufficiently large finite value, since the isolated source update is then
admissible for every finite step.

Positive GLL quadrature and the assumed pointwise admissibility give
$\bZ_K\in\mathcal G$.  Moreover, the standard GLL/LF decomposition based on
Lemma~\ref{lem:lf-admissibility} yields
\begin{equation}
 \bZ_K+\tau_{K,f}\bR_{K,f}^{\rm face}
 \in\overline{\mathcal G}
 \qquad\text{for every }f\subset\partial K;
 \label{eq:appendix-face-admissible}
\end{equation}
see~\cite{ZhangShu2010,Zhang2017NS,YangFuAMR2026} for detailed proofs.  On a
transition face of a bulk element, $\alpha=\alpha_K$ and the trace of
$\bU_h$ has degree at most $N$ in the tangential coordinate.  Hence both the
$(N+1)$- and $(M+1)$-point GLL face rules integrate the endpoint layer
exactly.  For example, on a vertical face it can be written equivalently as
\begin{equation}
 J_K\varpi_0^{(N)}\alpha_K
 \sum_{s=0}^{N}\varpi_s^{(N)}
 \bU_h(\bx_{f,s}^{(N)})
 =J_K\varpi_0^{(N)}\alpha_K
 \sum_{r=0}^{M}\varpi_r^{(M)}
 \bU_h^-(\widehat\bx_{f,r}^{(M)}).
 \label{eq:transition-face-positive-rewrite}
\end{equation}
Here $\bx_{f,s}^{(N)}$ and $\widehat\bx_{f,r}^{(M)}$ denote the native and
shared GLL face points, respectively.  Thus the endpoint layer is a positive
combination at the shared face points,
with
$\mu_{K,f,r}=J_K\varpi_0^{(N)}\varpi_r^{(M)}\alpha_K>0$,
and the LF argument is unchanged.  The horizontal-face case is identical.

It remains only to verify the geometric-source update.  Since
$\bS_K=(0,\bg_K,q_K)^\top$ leaves density unchanged, direct expansion gives
\begin{equation}
 \mathscr I(\bZ_K+\tau\bS_K)
 =\mathscr I_K+\eta_K^{\rm src}\tau
  -\zeta_K^{\rm src}\tau^2.
 \label{eq:appendix-source-quadratic}
\end{equation}
By the definition of $\tau_{K,{\rm src}}$ in~\eqref{eq:tauS},
\begin{equation}
 \bZ_K+\tau\bS_K\in\mathcal G,
 \qquad 0\le\tau<\tau_{K,{\rm src}}.
 \label{eq:appendix-source-admissible}
\end{equation}
For finite $\tau_{K,{\rm src}}$, the endpoint belongs to
$\overline{\mathcal G}$ by continuity.

Finally, $\Delta t<\tau_K^{\rm PP}$ implies that all coefficients in
\eqref{eq:appendix-full-convex-combination} are non-negative, sum to one,
and satisfy $c_{\rm rem}>0$.  Convexity, together with the positive weight of the
strictly admissible state $\bZ_K$, gives
$\bZ_K^{\rm FE}\in\mathcal G$.  Since
$\mathcal Q_K^{(M)}(\alpha^{\rm FE})>0$ and $\mathcal G$ is positively
homogeneous, division by this scalar proves the result.
\end{proof}

\section{Elementwise construction of the Zhang--Shu factor}
\label{app:theta-selection}

This appendix records the construction used in the implementation.  Let
$\varepsilon_{\rm PP}>0$ be the common density and pressure floor and define
\begin{equation}
 \mathcal G_{\varepsilon_{\rm PP}}
 :=\{\bU:\rho(\bU)\ge\varepsilon_{\rm PP},\quad
              p(\bU)\ge\varepsilon_{\rm PP}\}.
 \label{eq:floor-admissible-set}
\end{equation}
Here $\mathcal G_{\varepsilon_{\rm PP}}\subset\mathcal G$ supplies the
implemented positive floor, whereas Theorem~\ref{thm:pp} uses the strict
cone.  The
checking set $\mathcal X_K^{\rm PP}$ depends on the element and its faces:
\begin{itemize}
 \item a non-transition bulk element uses its native $(N+1)^2$ GLL nodes;
 \item a transition bulk element, as defined in
 Section~\ref{sec:element-classification}, additionally uses a face-adapted
 tensor checking grid.  For an interface-adjacent vertical face, the native
 $(N+1)$ GLL points in the normal direction are paired with the shared
 $(M+1)$ face points in the tangential direction, giving an
 $(N+1)\times(M+1)$ grid.  A horizontal face analogously gives an
 $(M+1)\times(N+1)$ grid;
 \item an interface element uses the native grid together with the full
 $(M+1)^2$ geometry grid.
\end{itemize}
The mixed tensor grids do not change the volume-residual quadrature; they are
checked only so that the limiter covers every state entering the
face-adapted positivity decompositions.

Before limiting, the weighted average
$\overline{\bU}_{\alpha,K}$ is recovered from the advanced moment by
\eqref{eq:pp-weighted-average}.  If this average does not belong to
$\mathcal G_{\varepsilon_{\rm PP}}$, the current time step is rejected.
Otherwise, after evaluating $\bU_h$ on $\mathcal X_K^{\rm PP}$, define
\begin{equation}
 \rho_K^{\min}:=\min_{\bx\in\mathcal X_K^{\rm PP}}\rho_h(\bx),
 \qquad
 \theta_{\rho,K}:=
 \begin{cases}
  1,&\rho_K^{\min}\ge\varepsilon_{\rm PP},\\[1mm]
  \displaystyle
  \min\!\left\{1,
  \frac{\overline\rho_{\alpha,K}-\varepsilon_{\rm PP}}
       {\overline\rho_{\alpha,K}-\rho_K^{\min}}\right\},
  &\rho_K^{\min}<\varepsilon_{\rm PP}.
 \end{cases}
 \label{eq:appendix-theta-rho}
\end{equation}
At every checking point set
\begin{equation}
 \bU_{\rho}(\bx)
 =\overline{\bU}_{\alpha,K}
 +\theta_{\rho,K}
  \bigl(\bU_h(\bx)-\overline{\bU}_{\alpha,K}\bigr).
 \label{eq:appendix-density-limited-state}
\end{equation}
If $p(\bU_{\rho}(\bx))\ge\varepsilon_{\rm PP}$, let
$\theta_p(\bx)=1$.  Otherwise, let $\theta_p(\bx)$ be the largest admissible
factor in $[0,1]$; it is the relevant boundary root of
\begin{equation}
 p\!\left(\overline{\bU}_{\alpha,K}
 +\vartheta\bigl(\bU_{\rho}(\bx)-\overline{\bU}_{\alpha,K}\bigr)\right)
 =\varepsilon_{\rm PP}.
 \label{eq:appendix-pressure-root}
\end{equation}
Write
$\overline{\bU}_{\alpha,K}=(\bar\rho,\bar m_x,\bar m_y,\bar E)^\top$
and
$\Delta\bU=\bU_{\rho}(\bx)-\overline{\bU}_{\alpha,K}
=(\Delta\rho,\Delta m_x,\Delta m_y,\Delta E)^\top$.
For the ideal-gas law, multiplying~\eqref{eq:appendix-pressure-root} by the
positive density gives the quadratic
\begin{equation}
 a\vartheta^2+b\vartheta+c=0,
 \label{eq:appendix-pressure-quadratic}
\end{equation}
where
\begin{align*}
 a&=2\Delta\rho\Delta E-(\Delta m_x)^2-(\Delta m_y)^2,\\
 b&=2\!\left[\bar\rho\Delta E
 +\Delta\rho\!\left(\bar E-
 \frac{\varepsilon_{\rm PP}}{\gamma-1}\right)
 -\bar m_x\Delta m_x-\bar m_y\Delta m_y\right],\\
 c&=2\bar\rho\!\left(\bar E-
 \frac{\varepsilon_{\rm PP}}{\gamma-1}\right)
 -\bar m_x^2-\bar m_y^2.
\end{align*}
The relevant root is evaluated by a stable quadratic formula, with bisection
as a fallback and a small shift toward zero for roundoff safety.  The element
pressure factor and the final factor are
\begin{equation}
 \theta_{p,K}:=\min_{\bx\in\mathcal X_K^{\rm PP}}\theta_p(\bx),
 \qquad
 \theta_K:=\theta_{\rho,K}\theta_{p,K}.
 \label{eq:appendix-theta-final}
\end{equation}
The same $\theta_K$ is applied to every Euler component and every degree of
freedom through~\eqref{eq:zs-weighted}.  Consequently,
$\mathcal Q_K^{(M)}(\alpha\bU_h)$ is unchanged, while all states in
$\mathcal X_K^{\rm PP}$ satisfy the prescribed density and pressure floors.

% =====================================================================
\section*{Acknowledgements}
The numerical implementation is based on the MFEM finite element library.

\section*{Declaration of generative AI and AI-assisted technologies in the
manuscript preparation process}

During the preparation of this work, the authors used ChatGPT (OpenAI) and
Codex (OpenAI) to improve the language and readability of the manuscript and
to assist with software development, respectively.  After using these tools,
the authors reviewed and edited the content as needed and take full
responsibility for the content of the published article.

% ---------- references (inlined; generated with abbrvnat) ----------

\end{document}